\documentclass[11pt]{article}

\usepackage{geometry}
\usepackage[english]{babel}
\usepackage[T1]{fontenc} 
\usepackage{microtype}
\usepackage{indentfirst}

\usepackage{mathtools}   
\usepackage{amssymb}     
\usepackage{amsthm}
\usepackage{mathrsfs}

\usepackage{enumitem}
\usepackage{csquotes}

\usepackage{graphicx}
\graphicspath{{./images/}}
\usepackage{tikz}
\usepackage{tikz-cd}

\usepackage[hidelinks]{hyperref}
\usepackage[nameinlink]{cleveref}

\theoremstyle{plain}

\newtheorem{theorem}{Theorem}[section]
\newtheorem{proposition}[theorem]{Proposition}
\newtheorem{lemma}[theorem]{Lemma}
\newtheorem{corollary}[theorem]{Corollary}
\newtheorem{definition}[theorem]{Definition}
\newtheorem{conjecture}[theorem]{Conjecture}

\theoremstyle{definition}

\newtheorem{example}[theorem]{Example}
\newtheorem{question}[theorem]{Question}
\newtheorem{remark}[theorem]{Remark}

\newcommand{\triplenorm}[1]{%
  \mathopen{\vert\mkern-1mu\vert\mkern-1mu\vert}
  #1
  \mathclose{\vert\mkern-1mu\vert\mkern-1mu\vert}}

\title{Elementarily bounded groups}
\author{Coralie Debruille}

\begin{document}
\maketitle

\begin{abstract}
    In this paper, we study a particular class of candidates for non-finitely generated elementary extensions of finitely generated groups $G$, defined by growth conditions inside their ultrapowers $G^\mathcal{U}$. We show that they are all elementarily embedded in $G^\mathcal{U}$ if and only if every first-order formula with parameters admits witnesses with linearly bounded word length relative to the word length of the parameters, and we prove that this property holds for torsion-free hyperbolic groups when restricted to positive formulas. In contrast, we construct lacunary and acylindrically hyperbolic groups which do not satisfy this property. We also show that such bounds fail in many groups interpreting arithmetic, even when replacing linear bounds by computable ones. 
\end{abstract}
\tableofcontents
\begin{section}{Introduction}
Around 1945, Tarski asked whether all finitely generated non-abelian free groups had the same first-order theory. This question remained unsolved until Sela \cite{Sela2006DiophantineVI} and Kharlampovich-Myasnikov \cite{KharlampovichMyasnikov2006} gave a positive answer in the 2000s. In particular, Sela \cite{Sela2006DiophantineVI} proved that a finitely generated group is elementarily equivalent to a nonabelian free group of finite rank if and only if it is a hyperbolic tower over the trivial group, and furthermore that if $F$ and $F'$ are nonabelian finite rank free groups, then $F$ is elementarily embedded into $F * F'$. Perin proved a reciprocal result in her thesis \cite{Perin2008} : if a subgroup $H$ of a finite rank free group $F$ is elementarily embedded, then it is a free factor. She also showed that any finitely generated elementary extension of a nonabelian free group of finite rank is a hyperbolic tower over it. We do not know, however, any classification or structural results about non-finitely generated elementary extensions of free groups - although a recent work by Myasnikov and Nikolaev \cite{miasnikov2026nonstandardfreegroups} builds elementary extensions of free groups using nonstandard arithmetic. \\

In the context of models of arithmetic, a cut is an initial segment of a non-standard model of arithmetic. Cuts, and in particular elementarily embedded cuts, are a well-studied class of objects in this context - see for instance \cite{Kaye1991-KAYMOP}. We fix $\mathcal{U}$ a nonprincipal ultrafilter on $\mathbb{N}$ and we define the ultrapower $G^\mathcal{U}$ of a finitely generated group $G$ as the set of all sequences in $G^\mathbb{N}$ where we identify two sequences $(x_n)_{n\in \mathbb{N}}, (y_n)_{n\in \mathbb{N}}$ when $x_n = y_n$ for $\mathcal{U}$-almost all $n$. We identify $G$ with the constant sequences of $G^\mathcal{U}$ and, given a finite generating set $S$ for $G$, we extend the corresponding word length $l$ to a map $l^\mathcal{U} : G^\mathcal{U} \to \mathbb{N}^\mathcal{U}$. We will only use nonzero additively closed cuts of $\mathbb{N}^\mathcal{U}$, not in relation to the arithmetic, but to build analogues to cuts in the ultrapower $G^\mathcal{U}$ of $G$ in the following way : for any finitely generated group $G$, from any nonzero additively closed cut $\Lambda$, we define a subgroup $B(G, \Lambda)$ of $G^\mathcal{U}$ by taking the elements whose image by $l^\mathcal{U}$ is in $\Lambda$. We call $B(G, \Lambda)$ the hull associated to $\Lambda$. Any such cut naturally contains $\mathbb{N}$, hence any hull naturally contains $G$. Łoś's theorem states that $G^\mathcal{U}$ is an elementary extension of $G$: we thus wonder for which finitely generated groups $G$ and cuts $\Lambda$ is $B(G, \Lambda)$ elementarily embedded in $G^\mathcal{U}$. Note that if $B(G, \Lambda)$ is elementarily embedded in $G^\mathcal{U}$, then it is an elementary extension of $G$ by Remark \ref{ElemInter}. \\

For a given nonprincipal ultrafilter $\mathcal{U}$ on $\mathbb{N}$, we define a particular class of cuts of $\mathbb{N}^\mathcal{U}$:

\begin{definition}
    Let $\hat{\lambda} \in \mathbb{N}^\mathcal{U}$ be a scaling factor going to $+ \infty$. The \emph{principal cuts} are the following cuts : $$ O^\mathcal{U}(\hat{\lambda}) = \{ \hat{\mu} \in \mathbb{N}^\mathcal{U} \mid \exists N \in \mathbb{N}, \hat{\mu} \leq N \hat{\lambda}\} \text{ and } o^\mathcal{U}(\hat{\lambda}) = \{ \hat{\mu} \in \mathbb{N}^\mathcal{U} \mid \forall N \in \mathbb{N}, N\hat{\mu} \leq  \hat{\lambda}\}$$
\end{definition}

The principal hulls were first introduced in a talk given by Abderezak Ould Houcine \cite{OuldHoucineTransCouesnon}. The sets $O^\mathcal{U}(\hat{\lambda})$ are particularly interesting because every additively closed cut except for $\mathbb{N}$ is a directed union of such sets. Since an ascending union of elementary extensions of a group $G$ remains an elementary extension, this implies that it is enough to prove that all the $B(G, O^\mathcal{U}(\hat{\lambda}) )$ are elementary extensions of $G$ to prove that all hulls are elementary extensions as well. They also have notable geometric properties : in particular, $B(G, O^\mathcal{U}(\hat{\lambda}) )$ is the set of elements preserving the asymptotic cone of $G$ centered on $e$ with scaling factor $\hat{\lambda}$.\\

We use bold capital letters for tuples of variables and bold lower-case letters for tuples of elements of a group. The Tarski-Vaught test tells us that for any cut $\Lambda$, the group $B(G, \Lambda)$ is elementarily embedded in $G^\mathcal{U}$ if and only if for any first-order formula $\varphi(\mathbf{Y}, \mathbf{W})$ and choice of parameters $\mathbf{w} \in B(G, \Lambda)$, if there exists a witness $\mathbf{y}$ for $\varphi$ in $G^\mathcal{U}$, then there exists a witness of bounded length, in $B(G, \Lambda)$. In this paper, we prove the following analogue to the Tarski-Vaught test :

\begin{proposition}
   \label{char1}
    Let $\mathcal{U}$ be a nonprincipal ultrafilter on $\mathbb{N}$. The following four assertions are equivalent : 
    \begin{enumerate}
        \item for every $\hat{\lambda}$ tending to $+\infty$, $G^\mathcal{U}$ is an elementary extension of $B(G, o^\mathcal{U}(\hat{\lambda}))$ ;
        \item for every $\hat{\lambda}$ tending to $+\infty$, $G^\mathcal{U}$ is an elementary extension of $B(G, O^\mathcal{U}(\hat{\lambda}))$ ;
        \item for every nonzero additive cut $\Lambda$, $G^\mathcal{U}$ is an elementary extension of $B(G, \Lambda)$;
        \item for all formulas $\exists \mathbf{Y} \varphi(\mathbf{Y}, \mathbf{W})$ there exists $N \in \mathbb{N}$ such that if $\mathbf{w} \in G$ is such that $G \models \exists \mathbf{Y}  \varphi(\mathbf{Y}, \mathbf{w})$, then there exists $\mathbf{y} \in G$ with $l(\mathbf{y}) \leq N\max(l(\mathbf{w}),1)$ and $G \models \varphi(\mathbf{y}, \mathbf{w})$.\end{enumerate}
\end{proposition}

This characterization shows that the elementarity of the principal hulls can be traced back to an intrinsic property of the group, which does not depend on the ultrafilter : they are elementarily embedded in $G^\mathcal{U}$ if and only if witnesses of first-order formulas can always be chosen with a word length controlled by the word length of the parameters.

\begin{definition}
            If a finitely generated group $G$ satisfies the assertions of \Cref{char1}, we say that it is elementarily bounded.
\end{definition}

The property of elementary boundedness is of independent interest : if an elementarily bounded group $G$ has solvable word problem, it implies that, given a system of equations, we can solve it algorithmically in finite time ; in particular, given two conjugate elements, there exists a conjugating element of linear length. Furthermore, this proposition still holds when we restrict it to sets of formulas with good stability properties. In particular, when we do this with the set of positive formulas, it gives us a corresponding notion of \emph{positively elementarily bounded groups}. \\

A natural question is whether we can modify our definition of the principal hulls to replace the linear bound on the word length of the witness by more general bounds, such as polynomial or computable bounds, and still obtain an analogue to \Cref{char1}. The answer is yes ; in fact, we can replace the linear functions in both the definition of the principal hulls and the statement of \Cref{char1} by any sequence of functions $\mathcal{F} = (f_s) _{s \in \mathbb{N}}$ from $\mathbb{N}$ to $\mathbb{N}$ under some growth assumptions on $\mathcal{F}$ - in particular, stability under composition (see \Cref{defhierarchies}). We call such a sequence a \emph{suitable hierarchy}, and the notion of elementary boundedness extends to a notion of elementary $\mathcal{F}$-boundedness for any such $\mathcal{F}$. We develop in particular hierarchies $\mathcal{F}_{Comp}$ of computable functions and $\mathcal{F}_{PR}$ of primitive recursive functions which satisfy these assumptions. Furthermore, we also prove that for any finitely generated group $G$ there exists a hierarchy $\mathcal{F}$ such that $G$ is elementarily $\mathcal{F}$-bounded.  \\

The main result of this paper concerns torsion-free hyperbolic groups :

\begin{theorem}
    \label{main}
    Let $G$ be a torsion-free hyperbolic group. Then $G$ is positively elementarily bounded.
\end{theorem}

We use the framework pioneered by Sela in \cite{SelaVII} for the study of the first-order theory of hyperbolic groups, and further developed by Perin in her work on elementary embeddings in \cite{Perin2008}. The main tools used also include Sela's techniques to build formal solutions, and a variant of Merzlyakov's theorem.\\

For the proof of \Cref{main}, we only need the combination of two main technical tools. The first one is a version of Merzlyakov's theorem. It was first proved in the context of free groups in \cite{Merzlyakov1966}, extended by Sela in the context of hyperbolic towers in \cite{Sela2003DiophantingGO}, and by Casals--Ruiz - De la Nuez Gonzalez - Garreta in the context of groups acting on trees in \cite{CasalsRuizGarretaDeLaNuez2021}. The parameter-free version of Merzlyakov's theorem says that there exist uniform solutions for first-order formulas in hyperbolic groups in the following sense : for any non-elementary torsion-free hyperbolic group $G$, and any positive first-order formula $\varphi = \forall \mathbf{X} \exists \mathbf{Y} \space \Sigma(\mathbf{X},\mathbf{Y})$ where $\Sigma(\mathbf{X}, \mathbf{Y})$ is a system of equations, if $G \models \varphi$, there exists a word tuple $\omega(\mathbf{X})$ such that $G \models \forall \mathbf{X} \space\Sigma(\mathbf{X}, \omega(\mathbf{X}))$. This follows from \cite[Proposition 2.1]{SelaVII}. \\

In this paper, we develop a version of this theorem with parameters. It is a special case of Sela's and we give a full proof of it. We define a \emph{logical formal solution} for a positive quantifier-free formula $\Sigma$ to be a system of equations $\theta(\mathbf{V}, \mathbf{W})$ and a word $\mathcal{Y}(\mathbf{X}, \mathbf{V}, \mathbf{W})$ such that $G \models \forall \mathbf{X} \forall \mathbf{V} \forall \mathbf{W} (\theta(\mathbf{V}, \mathbf{W}) \implies \Sigma(\mathbf{X}, \mathcal{Y}(\mathbf{X}, \mathbf{V}, \mathbf{W}), \mathbf{W}))$. For $\mathbf{w} \in G$, if $G \models \exists \mathbf{V} \theta(\mathbf{V}, \mathbf{w})$, we say that the logical formal solution applies to $\mathbf{w}$ ; it implies that $G \models \forall \mathbf{X} \exists \mathbf{Y} \Sigma(\mathbf{X}, \mathbf{Y}, \mathbf{w})$. We prove the following theorem :

\begin{theorem}
\label{main2}
    Fix $\mathcal{U}$ a nonprincipal ultrafilter on $\mathbb{N}$. Let $G$ be a torsion-free non-elementary hyperbolic group, $\varphi(\mathbf{W}) = \forall \mathbf{X} \exists \mathbf{Y} \Sigma(\mathbf{X},\mathbf{Y},\mathbf{W})$ a positive first-order formula where $\Sigma$ is quantifier-free. There exists a finite set $(\theta_j, \mathcal{Y}_j)_{0 \leq j \leq m}$ of logical formal solutions for $\Sigma$ such that for every sequence $\mathbf{w}_n \in G$ such that $G \models \varphi(\mathbf{w}_n)$ for $\mathcal{U}$-almost all $n$, there exists a logical formal solution $(\theta_j, \mathcal{Y}_j)$ which applies to $\mathbf{w}_n$ for $\mathcal{U}$-almost all $n$.
\end{theorem}

This formulation in terms of logical formal solutions is what allows us to show the elimination of quantifiers, by induction. Indeed, if we have for instance a formula $\forall \mathbf{X}_1 \exists \mathbf{Y}_1 \forall \mathbf{X}_2 \exists \mathbf{Y}_2 \Sigma(\mathbf{X}_1, \mathbf{Y}_1, \mathbf{X}_2, \mathbf{Y}_2, \mathbf{W})$ where $\Sigma$ is a system of equations, once we have applied the theorem, we only need to study the following formula : $\forall \mathbf{X}_1 \exists (\mathbf{Y}_1, \mathbf{V}) \bigvee_{j=0}^m \theta_j(\mathbf{X}_1, \mathbf{Y}_1, \mathbf{V}, \mathbf{W})$. The passage to the logical formal solution eliminates a pair of alternating quantifiers. \\

To prove that $G$ is positively elementarily bounded, we then need to control the lengths of the words $\mathcal{Y}(\mathbf{X}, \mathbf{V}, \mathbf{W})$ which only depend on that of $\mathbf {X}, \mathbf{V}, \mathbf{W}$ ; hence it is enough to prove that the $\mathbf{V}$ given by the logical formal solution have a length linearly controlled by $\mathbf{W}$. To do this, we need to introduce $G$-limit groups. Given a torsion-free hyperbolic group $G$ and a nonprincipal ultrafilter $\mathcal{U}$ on $\mathbb{N}$, we say that a finitely generated group $L$ is a \emph{$G$-limit group} if there exists a sequence of morphisms $f_n : L \to G$ such that for all $g \in L \setminus \{1\}$, $f_n(g) \neq 1$ for $\mathcal{U}$-almost all $n$. We call such a sequence a \emph{discriminating sequence}. \\

We will show \Cref{main2} by finding specific $G$-limit groups $L = \langle \mathbf{w}, \mathbf{v} \mid (\omega_i(\mathbf{v}, \mathbf{w}))_{1 \leq i \leq m} \rangle$ and exhibit a tuple of words $\mathcal{Y}(\mathbf{X}, \mathbf{v}, \mathbf{w}) \in L * \langle \mathbf{X} \rangle$ satisfying $\Sigma$ ; then, if we define $\theta(\mathbf{V}, \mathbf{W}) = \bigwedge_{i=1}^m \omega_i(\mathbf{V}, \mathbf{W})$, $(\theta, \mathcal{Y})$ is a logical formal solution. It applies to some sequence $\mathbf{w}_n \in G$ for $\mathcal{U}$-almost all $n$ if and only if there exists $h_n : L \to G$ sending $\mathbf{w}$ to $\mathbf{w}_n$ for $\mathcal{U}$-almost all $n$. Hence we only need to control the word length of a generating set of $h_n(L)$. The second tool that we use to accomplish this is the relative shortening argument. Here is the statement that we use :

\begin{corollary}
    \label{shorteningcorollaryintro}
    Let $L$ be a finitely generated group and $h_n : L \to G$ a sequence of morphisms. Fix a finitely generated subgroup $P \subseteq L$ with finite generating set $S_P$, and $S$ a finite generating set of $L$ containing $S_P$. Then there exists a limit quotient $\pi : L \to Q$ and a discriminating sequence $h'_n : Q \to G$ such that $h'_n \circ \pi (g) = h_n(g)$ for $\mathcal{U}$-almost all $n$ and all $g \in P$. Furthermore, $Q$ is freely indecomposable relative to $\pi(P)$,  and there exists $C \in \mathbb{R}$ such that $l^\mathcal{U}(h'_n(\pi(S))) \leq C \max(l^\mathcal{U}(h'_n(\pi(S_P))), 1)$.
\end{corollary}

 The shortening argument implies that we can assume that the length of $h_n$ on $\mathbf{v}$ is linearly bounded by the length of $\mathbf{w}_n$, after passing to a quotient if necessary. We choose a sequence of values $\mathbf{x}_n \in G$ for $\mathbf{X}$ and extend the $h_n$ to $L * \langle \mathbf{X} \rangle$ by sending $\mathbf{X}$ to $\mathbf{x}_n$. Then, the $h_n$ send $\mathcal{Y}(\mathbf{X}, \mathbf{v}, \mathbf{w})$ to elements satisfying $ \Sigma(\mathbf{x}_n, h_n(\mathcal{Y}(\mathbf{X}, \mathbf{v}, \mathbf{w})), \mathbf{w}_n)$ for $\mathcal{U}$-almost all $n$, and whose lengths are linearly bounded by the lengths of $\mathbf{w}_n$ and $\mathbf{x}_n$. We will extend this line of reasoning to all positive formulas to prove \Cref{main}. \\

We also explore several limits and obstructions to elementary boundedness. We show the existence of groups which are not elementarily bounded. In fact, we prove that, under certain natural hypotheses of regularity, some of these groups are such that no bounded closure $B(G, O_{\mathcal{F}}^\mathcal{U}(\hat{\lambda}))$ is elementarily embedded in $G^\mathcal{U}$; if $G$ satisfies these hypotheses of regularity, we say it admits \emph{regular counterexamples}. In particular, we show the following proposition on groups interpreting arithmetic : 

\begin{proposition}
Let $G$ be a finitely generated group in which arithmetic is interpretable with parameters. Suppose the length $l_n$ of the smallest element interpreting $n \in \mathbb{N}$ is a computable function of $n$. Let $\mathcal{F} = (f_s)_{s\in \mathbb{N}}$ be a hierarchy such that $(s,n) \to f_s(n)$ is computable. Then for all infinite $\hat{\lambda} \in \mathbb{N}^\mathcal{U}$ and all ultrafilter $\mathcal{U}$, $B(G, O^\mathcal{U}_\mathcal{F}(\hat\lambda))$ is not elementarily embedded in $G^\mathcal{U}$. 
\end{proposition}
Note that with the same hypotheses, if we additionally assume that the group $G$ has a solvable word problem and that there exists a computable map $F : \mathbb{N} \to G$ such that $F(n)$ is a representative of $n$, it is not elementarily $\mathcal{F}_{Comp}$-bounded. This gives us many classes of non computably elementarily bounded groups - such as wreath products $\mathbb{Z}^m \wr \mathbb{Z}^n$ \cite{KharlampovichMyasnikovOsin2026}, matrix groups $GL_n(\mathbb{Z})$ and $SL_n(\mathbb{Z})$ \cite{MyasnikovSohrabi2021}, or Baumslag-Solitar groups $BS(1,k)$ \cite{DaniyarovaMyasnikov2026}. \\ 

We also build, using geometric methods from Ol'shanskii \cite{Olshanskii1993Residualing}, a lacunary hyperbolic group $G$ such that $G$ and some principal hulls of $G$ have different first-order theories. The group we obtain is a torsion group with no $2$-torsion such that every element admits precisely one square root ; but we build in this group a sequence of elements whose square roots grow very fast in length, in a way that contradicts the fourth assertion of \Cref{char1}. By taking the free product of this group $G$ with $\mathbb{Z}$, we do not change the torsion, hence we do not add square roots to the elements of this sequence ; so $G * \mathbb{Z}$ remains not elementarily bounded. In particular, this is an example of an acylindrically hyperbolic group which is not elementarily bounded. \\

This paper is organized as follows : we start with some preliminaries on logic, hyperbolic groups, ultrafilters and asymptotic cones. In the third section, we develop a general theory of growth hierarchies, cuts and hulls, which allows us to explore the notion of elementary boundedness in the fourth section. The fifth section is devoted to counterexamples both of model theoretic and geometric nature. The sixth section develops the framework of limit groups and the shortening arguments necessary to prove Merzlyakov's theorem in the seventh section. We finish by a proof of the main theorem.
\end{section}

\begin{section}{Preliminaries}

\subsection{Logic preliminaries}

We work in the language of groups $\mathcal{L} = \{\cdot,^{-1}, 1 \}$, with equality. Here, $\cdot$ is a binary function symbol interpreting the binary group operation, $^{-1}$ is a unary function symbol interpreting inversion and $1$ is a constant interpreted as the identity element. We will use capital letters $X, Y, W$ to denote abstract variables in formulas, and bold capital letters $\mathbf{X}, \mathbf{Y}, \mathbf{W}$ for tuples of variables. More generally, we use bold letters $\mathbf{x}, \mathbf{y}, \mathbf{w}$ to represent tuples of elements. By abuse of notation, given a set $S$, we write $\mathbf{x} \in S$ to mean that every coordinate of $\mathbf{x}$ is in $S$, without explicitly stating the length of $\mathbf{x}$ ; and given any map $f$ and any tuple $\mathbf{x} = (x_1, \dots, x_k)$, we denote by $f(\mathbf{x})$ the tuple $(f(x_1), \dots, f(x_k))$. We refer to \cite{marker2002model} for basic notions of first-order formulas (with parameters), first-order theory and elementary equivalence. Every first-order formula is equivalent to a formula in prenex form. Hence, we will generally only work with fixed prenex representatives. In the context of group theory, we will call an atomic formula an \emph{equation} and a finite conjunction of equations a \emph{system of equations}. \\

Given a first-order formula in prenex form $$\varphi(\mathbf{W}) = \forall \mathbf{X}_1 \exists \mathbf{Y}_1 \dots \forall \mathbf{X}_n \exists \mathbf{Y}_n \Sigma(\mathbf{X}_1, \mathbf{Y}_1,  \dots, \mathbf{X}_n, \mathbf{Y}_n, \mathbf{W})$$ where $\Sigma$ is quantifier-free, for $1 \leq i \leq n$, we define the $2i$-th \emph{truncation} of $\varphi$ : $$\varphi_{2i}(\mathbf{X}_1, \mathbf{Y}_1, \dots, \mathbf{X}_i, \mathbf{Y}_i, \mathbf{W}) = \forall \mathbf{X}_{i+1} \exists \mathbf{Y}_{i+1} \dots \forall \mathbf{X}_n \exists \mathbf{Y}_n \Sigma (\mathbf{X}_1, \mathbf{Y}_1, \dots, \mathbf{X}_n, \mathbf{Y}_n,\mathbf{W})$$
We also define the \emph{formal negation} of $\varphi$ to be the formula 
$$\lnot\varphi(\mathbf{W}) = \exists \mathbf{X}_1 \forall \mathbf{Y}_1 \dots \exists \mathbf{X}_n \forall \mathbf{Y}_n \lnot \Sigma(\mathbf{X}_1, \mathbf{Y}_1,  \dots, \mathbf{X}_n, \mathbf{Y}_n, \mathbf{W}).$$
We will often work in the context of a set of formulas $I$ in prenex form that is closed under taking subformulas. We call such sets \emph{closed sets of formulas}. In particular, we will consider the set of positive formulas, which is the set of formulas in prenex form that do not contain negations.
\begin{definition}
    Let $I$ be any set of first-order formulas. Given two groups $G \leq G'$, we say that $G'$ is an \emph{$I$-elementary extension} of $G$ or that $G$ is $I$-elementarily embedded in $G'$ if, for all formulas $\varphi(\mathbf{W}) \in I$ and all $\mathbf{w} \in G$ of appropriate length, $G \models \varphi(\mathbf{w})$ if and only if $G' \models \varphi(\mathbf{w})$. We denote it by $G \preceq_I G'$. 

In particular, if $I$ is the set of positive formulas, we say that $G'$ is a \emph{positive elementary extension} of $G$, denoted by $G \preceq_+ G'$ ; and if $I$ is the set of all formulas, we simply say that $G'$ is an \emph{elementary extension} of $G$, denoted by $G \preceq G'$.
\end{definition}

Given a closed set of formulas $I$, we define $\lnot I$ to be the set of formal negations of formulas in $I$ and we write $I^\pm = I \cup \lnot I$. Then for two groups $G \leq  G'$, $G \preceq_I G' \iff G \preceq_{I^\pm} G'$. \\

The Tarski-Vaught test admits a natural generalization to closed sets of formulas. The proof given in \cite[Proposition 2.3.5]{marker2002model} easily generalizes to our context. We include a full proof for the sake of completeness.
\begin{proposition}[Tarski-Vaught test] \label{Tarski-Vaught test}
    Let $G \leq G'$ be two groups, $I$ a closed set of formulas. Then $G'$ is an $I$-elementary extension of $G$ if and only if, given any formula $\exists \mathbf{Y} \varphi(\mathbf{Y},\mathbf{W}) \in I^\pm$, and $\mathbf{w} \in G$, whenever there exists $\mathbf{y'} \in G'$ such that $G' \models \varphi(\mathbf{y'},\mathbf{w})$, there exists $\mathbf{y} \in G$ such that $G' \models \varphi(\mathbf{y},\mathbf{w})$.
\end{proposition}
\begin{proof}
      Suppose that $G \preceq_I G'$. Then given any formula $\exists \mathbf{Y} \varphi(\mathbf{Y},\mathbf{W}) \in I^\pm$, and $\mathbf{w} \in G$, if there exists $\mathbf{y'} \in G'$ such that $G' \models \varphi(\mathbf{y'}, \mathbf{w})$, we have $G' \models \exists \mathbf{Y} \varphi(\mathbf{Y}, \mathbf{w})$. This implies $G \models \exists \mathbf{Y}  \varphi(\mathbf{Y} , \mathbf{w} )$ and there exists $\mathbf{y}  \in G$ such that $G \models \varphi(\mathbf{y} ,\mathbf{w} )$. Since $I$ is stable under taking subformulas, so is $I^\pm$, therefore $\varphi(\mathbf{Y} ,\mathbf{W} ) \in I^\pm$ and $G' \models \varphi(\mathbf{y} ,\mathbf{w} )$. \\
    
    Now suppose that the criterion holds. We argue by induction on the complexity of formulas. First note that if $\psi(\mathbf{W} ) \in I^\pm$ is a quantifier-free formula, for every $\mathbf{w}  \in G$, $G \models \psi(\mathbf{w} )$ if and only if $G' \models \psi(\mathbf{w} )$. \\
    
    Let $\psi(\mathbf{W} ) \in I^\pm$ and $\mathbf{w}  \in G$. First, suppose we can write  $\psi(\mathbf{W} ) \equiv \exists \mathbf{Y} \varphi(\mathbf{Y} , \mathbf{W} ) $ such that the complexity of $\varphi$ is strictly less than the complexity of $\psi$ ; then $\varphi(\mathbf{Y} , \mathbf{W} ) \in I^\pm$ since $I$ is stable under taking subformulas. If $G \models \psi(\mathbf{w})$, then there exists $\mathbf{y} \in G$ such that $G \models \varphi(\mathbf{y}, \mathbf{w})$ - hence, by induction hypothesis, $G' \models \varphi(\mathbf{y}, \mathbf{w})$ and $G' \models \psi(\mathbf{w})$. Now suppose that $G' \models \psi(\mathbf{w})$. If there is a $\mathbf{y'}  \in G'$ such that $G' \models \varphi(\mathbf{y'} ,\mathbf{w} )$, by the assumed criterion, there is $\mathbf{y}  \in  G$ such that $G' \models \varphi(\mathbf{y} , \mathbf{w} )$ ; by induction, this implies $G \models \varphi(\mathbf{y} , \mathbf{w} )$ hence $G \models \psi(\mathbf{w})$. Therefore $G' \models \psi(\mathbf{w} )$ if and only if $G \models \psi(\mathbf{w} )$. \\
    
    If instead we can write $\psi(\mathbf{W} ) = \forall \mathbf{X}  \varphi(\mathbf{X} , \mathbf{W} ) $ such that the complexity of $\varphi$ is strictly less than the complexity of $\psi$, then $\lnot \psi(\mathbf{W} ) = \exists \mathbf{X} \lnot\varphi(\mathbf{X}, \mathbf{W})$ is in $I^\pm$ since $I^\pm$ is stable under formal negation. Using the previous reasoning, $G' \models  \lnot \psi(\mathbf{w})$ if and only if $G \models \lnot \psi(\mathbf{w})$, which implies that $G' \models \psi(\mathbf{w} )$ if and only if $G \models \psi(\mathbf{w} )$.
\end{proof}

\begin{remark}
\label{ElemInter}
    Let $G_1 \leq G_2 \leq G_3$ be three groups. It is immediate that if $G_1 \preceq_I G_2$ and $G_2 \preceq_I G_3$, then $G_1 \preceq_I G_3$. Furthermore, if $G_1 \preceq_I G_3$, then $G_2 \preceq_I G_3$ implies $G_1 \preceq_I G_2$ ; indeed, given a formula $\varphi(\mathbf{W})$ and parameters $\mathbf{w} \in G_1$,  $G_1 \models \varphi(\mathbf{w})$ if and only if $G_3 \models \varphi(\mathbf{w})$ if and only if $G_2 \models \varphi(\mathbf{w})$.
\end{remark}

\begin{definition}
    An $I$-elementary chain of groups over a totally ordered set $(J, <)$ is a sequence of groups $(M_i)_{i \in J}$ such that $M_i \preceq_I M_j$ for $i < j$. 
\end{definition}

The following theorem is an easy consequence of the Tarski-Vaught test. The proof given in \cite[Proposition 2.3.11]{marker2002model} once again generalizes to closed sets of formulas :
\begin{proposition}[Tarski-Vaught theorem]\label{Tarski_Vaught Thm}
    Let $I$ be a closed set of formulas, $(J, \leq)$ a totally ordered set. Given an $I$-elementary chain of groups $(M_i)_{i \in J}$ over $J$, the union $M = \cup_{i \in J} M_i$ is a group and it is an $I$-elementary extension of all $M_i$.
\end{proposition}

\begin{proof}
    Let $(M_i)_{i \in J}$ be an $I$-elementary chain and $M = \cup_{i \in J} M_i$. Then $M$ is an ascending union of groups hence it is a group. We prove by induction on the complexity of formulas that, for all first-order formulas $\varphi(\mathbf{W}) \in I^\pm$, for all $i \in J$ and $\mathbf{w} \in M_i$, $M \models \varphi(\mathbf{w}) \iff M_i \models \varphi(\mathbf{w})$. The quantifier-free case is immediate. Assume this is true for all formulas of complexity at most $n$ in $I^\pm$. Then, we take a formula $\exists \mathbf{Y} \psi(\mathbf{Y}, \mathbf{W}) \in I^\pm$ such that $\psi$ has complexity at most $n$, and $\mathbf{w} \in M_i$ such that $M \models \exists \mathbf{Y} \psi(\mathbf{Y}, \mathbf{w})$.  There exists $i' \in J$ and $\mathbf{y} \in M_{i'}$ such that $M \models \psi(\mathbf{y}, \mathbf{w})$. If $i \geq i'$, then $\mathbf{y} \in M_i$. Otherwise, $M_{i'} \models \psi(\mathbf{y}, \mathbf{w})$ by induction hypothesis ; hence, since $M_i \preceq_I M_{i'}$, there exists $\mathbf{y}' \in M_i$ such that $M_i \models \psi(\mathbf{y}', \mathbf{w})$, which implies $M \models \psi(\mathbf{y}', \mathbf{w})$ by induction hypothesis. We conclude by the Tarski-Vaught test on the stable set of formulas in $I^\pm$ of complexity at most $n+1$.
\end{proof}

We define Skolem functions in this context :

\begin{definition}
Let $\varphi(\mathbf{W}) = \forall \mathbf{X}_1 \exists \mathbf{Y}_1 \dots \forall \mathbf{X}_n \exists \mathbf{Y}_n \Sigma(\mathbf{X}_1, \mathbf{Y}_1,  \dots, \mathbf{X}_n, \mathbf{Y}_n, \mathbf{W}) $ be a first-order formula, where $\Sigma$ is quantifier-free. Let $G$ be a group. A \emph{system of Skolem functions} $\mathbf{Sk}$ is a tuple of functions $(Sk_1, \dots, Sk_n)$ with $Sk_i:G^{| \mathbf{X}_1\mid+\dots+\mid \mathbf{X}_i\mid+\mid \mathbf{W}\mid} \to G^{| \mathbf{Y}_i\mid}$ such that $G \models \Sigma(\mathbf{x}_1, Sk_1(\mathbf{x}_1, \mathbf{w}), \dots, \mathbf{x}_n, Sk_n(\mathbf{x}_1, \dots, \mathbf{x}_n, \mathbf{w}), \mathbf{w})$ for all $\mathbf{w} \in G$ such that $G \models \varphi(\mathbf{w})$ and all  $\mathbf{x}_1, \dots, \mathbf{x}_n \in G$.
\end{definition}

Given a group $G$, we say that a subset $E$ of $G^m$ is definable if there exists a first-order formula $\varphi(\mathbf{X}, \mathbf{W})$ and $\mathbf{w} \in G$ such that $E = \{ \mathbf{x}\in G^m \mid G \models \varphi(\mathbf{x}, \mathbf{w}) \}$. The following definition is equivalent to the definition of an interpretation as a definable quotient (see also \cite[Definition 1.3.9]{marker2002model}):

\begin{definition}
    Let $\mathcal{N}$ be a structure in a language $\mathcal{L}$, and let $G$ be a group. An \emph{interpretation} of $\mathcal{N}$ in $G$ consists of a definable set $B \subseteq G^n$, for some $n \geq 1$, and a surjective map $\pi : B \to N$, where $N$ is the domain of $\mathcal{N}$, such that the following sets are definable in $G$:
    \begin{enumerate}
        \item The equivalence relation induced by  $\pi$, $E_\pi = \{ (b,b') \in B^2 \mid \pi(b) = \pi(b') \} ;$
        \item For every $k$-ary relation symbol $R$ of $\mathcal{L}$, the set $R^\pi = \{ \mathbf{b} \in B^k \mid  \mathcal{N} \models R(\pi(\mathbf{b})) \} ;$
        \item For every $k$-ary function symbol $f$ of $\mathcal{L}$, the pullback of its graph $
            \Gamma_f^\pi = \{ (\mathbf{b}, b') \in B^{k+1} \mid f^{\mathcal{N}}(\pi(\mathbf{b})) = \pi(b') \}.$
    \end{enumerate}
    Constants are regarded as $0$-ary function symbols. We say the interpretation is \emph{by equations} if all those sets, including $B$, are definable by systems of equations. 
\end{definition}

\begin{remark} Let $\mathcal{N}$ be a structure with domain $N$, $G$ be a group, and $B \subseteq G^k$. An induction on formulas shows that a surjective map $\pi : B \to N$ is an interpretation if and only if the preimage of every definable set $X \subseteq N^m$ is definable in $G$. \end{remark}
Note that we allow parameters in our definitions of definability and interpretability. In this paper, we will only be concerned with interpretability of arithmetic in groups ; here, by arithmetic, we mean the usual structure $(\mathbb{N}, 0, 1, +, \times)$.

\subsection{Ultrafilters and asymptotic cones}

We define an ultrafilter $\mathcal{U}$ on $\mathbb{N}$ to be a finitely additive nonzero measure on $P(\mathbb{N})$ with values in $\{0, 1 \}$. We say that an ultrafilter on $\mathbb{N}$ is nonprincipal if $\mathcal{U}(A) = 0$ for all finite sets $A \in P(\mathbb{N})$. All the ultrafilters we consider in this paper will be on $\mathbb{N}$. \\

Let $\mathcal{U}$ be a nonprincipal ultrafilter. Given any set $S$, we define the following equivalence relation on $S^\mathbb{N}$ : $(a_k)_{k \in \mathbb{N}} \sim (b_k)_{k \in \mathbb{N}}$ if and only if $\mathcal{U} (\{ k \in \mathbb{N} \mid a_k = b_k \}) = 1$. The ultrapower of $S$ is the set $S^\mathcal{U} = S^\mathbb{N}/\sim$. For $(\lambda_k)_{k \in \mathbb{N}} \in S^\mathbb{N}$, we denote by $\hat{\lambda}$ its class in $S^\mathcal{U}$. We view $S$ as a subset of $S^\mathcal{U}$ (given by the constant sequences). Given a set $E$, any map $\varphi : S \to E$ naturally extends to a map $S^\mathcal{U} \to E^\mathcal{U}$ by sending $\hat{\lambda} = (\lambda_k) \in S^\mathcal{U}$ to $(\varphi(\lambda_k)) \in E^\mathcal{U}$.\\

Let $S = \mathbb{R}$ or $\mathbb{N}$. Given $\hat{\lambda}, \hat{\mu} \in S^\mathcal{U}$, we say that $\hat{\lambda} \leq \hat{\mu}$ if $\mathcal{U}(\{ k \in \mathbb{N} \mid \lambda_k \leq \mu_k\}) = 1$ ; this defines a total order. An element $\hat{\lambda} \in S^\mathcal{U}$ is called an infinite number if for all $N \in \mathbb{N}$,  $N \leq |\hat{\lambda}|$. For any positive $\hat\lambda \in S^\mathcal{U}$ which is not infinite, we define its standard part $st(\hat\lambda) = \inf\{N \in S \mid \lambda_k \leq N \text{ for } \mathcal{U}\text{-almost all }k\}$. Addition and multiplication of $S$ extend naturally to $S^\mathcal{U}$. \\

Let $G$ be a finitely generated group, with a word metric $d$ and the associated length function $l$. The multiplication and inverse functions extend naturally to the ultrapower $G^\mathcal{U}$, which is a group containing $G$ as a subgroup. Similarly, the word metric $d$ extends to a $\mathbb{N}^\mathcal{U}$-metric $d^\mathcal{U} : G^\mathcal{U} \times G^\mathcal{U} \to \mathbb{N}^\mathcal{U}$, and the length function to $l^\mathcal{U} : G^\mathcal{U} \to \mathbb{N}^\mathcal{U}$. The following theorem is classical (we refer to Section 9.5 of \cite{Hodges1993}) : \\

\begin{theorem}[Łoś]
    $G^\mathcal{U}$ is an elementary extension of $G$.
\end{theorem}

Unless specified otherwise, all the group actions $G \curvearrowright (X,d)$ will be by isometries. Given such a group action and a subset $I \subseteq (X,d)$, we denote by $Fix(I)$ its pointwise stabilizer and call it the stabilizer of $I$. \\ 

If $(X, d)$ is a metric space, its ultrapower $X^\mathcal{U}$ has a $\mathbb{R}^\mathcal{U}$-valued distance $d^\mathcal{U}$. Then, if $G$ is a group, a sequence of actions $\alpha_n : G \curvearrowright(X, d)$ induces an action $\hat{\alpha}$ of $G^\mathcal{U}$ (and therefore of $G$ through the constant sequences) on the ultrapower $(X^\mathcal{U}, d^\mathcal{U})$, defined by $\hat\alpha(\hat{g})\hat{x} = (\alpha_n(g_n)x_n)$. To simplify notation, we will often omit $\hat{\alpha}$ and simply write $\hat{g}. \hat{x}$ (or $g. \hat{x}$ if $g \in G$). In particular, if $G$ is finitely generated with Cayley graph $\Gamma$, $G^\mathcal{U}$ acts on $\Gamma^\mathcal{U}$. We define the minimal displacement in the case where $d$ takes values in $\mathbb{N}$.

\begin{definition}
    Let $G$ be a finitely generated group with a sequence of isometric actions $\alpha_n : G \curvearrowright(X, d)$ on a $\mathbb{N}$-valued metric space $(X, d)$. Fix a nonprincipal ultrafilter $\mathcal{U}$. The sequence $\alpha_n$ induces a natural action $\hat{\alpha} : G \curvearrowright (X^\mathcal{U}, d^\mathcal{U})$. \\
\begin{enumerate}
    \item For $g \in G$, we define the \emph{minimal displacement of $g$} for $\hat\alpha$ :$$\left\lVert g \right\rVert^\mathcal{U}_X = \min_{\hat{x} \in X^\mathcal{U}} d^\mathcal{U}(\hat{x}, g.\hat{x}) \in \mathbb{N}^\mathcal{U}$$ \\

\item Fix a generating set $S$ of $G$. The \emph{minimal displacement of the group $G$} relative to $S$ for $\hat\alpha$ is :$$\left\lVert G \right\rVert^\mathcal{U}_{X} = \min_{\hat{x} \in X^\mathcal{U}} \max_{ s \in S} d^\mathcal{U}(\hat{x}, s.\hat{x}) \in \mathbb{N}^\mathcal{U}$$
\end{enumerate}

\end{definition}

\begin{remark}
    The minima in the definition of the minimal displacement are attained. Indeed, if we take $g \in G$, we can always take $x_n$ which minimizes $d(x_n, \alpha_n(g)x_n)$ and the corresponding point $\hat{x}$ realizes the minimal displacement ; similarly, if we let $S$ be a finite generating set, it is enough to take $x_n$ which minimizes $\max_{s\in S} d(x, \alpha_n(s)x)$ and $\hat{x}$ realizes the minimal displacement. We call such a $\hat{x}$ a \emph{minimally displaced point} for $\hat{\alpha}$ relative to $S$.
\end{remark}

We now define the asymptotic cones of a metric space. We refer to \cite{VANDENDRIES1984349} and \cite[Chapter 10]{DrutuKapovich} for a more general treatment of asymptotic cones. Take a basepoint $\hat{o} \in X^\mathcal{U}$ and an infinite number $\hat\lambda \in (\mathbb{R}^+)^\mathcal{U}$. Define $d_1^\mathcal{U}(\hat{x}, \hat{y}) = d^\mathcal{U}(\hat{x}, \hat{y})/\hat\lambda \in \mathbb{R}^\mathcal{U}$ for all $\hat{x}, \hat{y} \in X^\mathcal{U}$. We set :$$ X^\mathcal{U}(\hat{o}, \hat{\lambda}) = \{ \hat{x} \in  X^\mathcal{U} \mid \exists m \in \mathbb{R}, d_1^\mathcal{U}(\hat{o},\hat{x}) \leq m \}$$
    We define an equivalence relation on this space by $\hat{x} \simeq \hat{y}$ if and only if $st(d_1^\mathcal{U}(\hat{x},\hat{y})) = 0$ and quotient out $X^\mathcal{U}(\hat{o}, \hat{\lambda})$ by this relation. Then $d^\mathcal{U}_1$ induces a distance $d = \text{st}(d^\mathcal{U}_1)$ with values in $\mathbb{R}$ on this quotient. Denote by $(Con^\mathcal{U}(\hat{o}, \hat{\lambda}),d)$ the space we obtain by this process. It is called an asymptotic cone of $X$.\\

In particular, given a generating set $S$, we let $(X,d)$ be the Cayley graph of $G$ relative to $S$ and we call the asymptotic cones of $(X, d)$ the asymptotic cones of $G$, denoted by $(Con_G^\mathcal{U}(\hat{o}, \hat{\lambda}),d)$.  Then an element $\hat{g}=(g_n) \in G^\mathcal{U}$ acts on $(Con_G^\mathcal{U}(\hat{o}, \hat{\lambda}),d)$ if and only if $d^\mathcal{U}(\hat{g}.\hat{o}, \hat{o}) \leq N\hat{\lambda}$ for some $N \in \mathbb{N}$. \\

    Suppose that $G$ is a finitely generated group with a finite generating set $S$ and a sequence of actions $\alpha_n : G \curvearrowright(X, d)$ on a metric space such that $d$ takes values in $\mathbb{N}$. Assume that $\left\lVert G \right\rVert^\mathcal{U}_{X}$ is infinite. Then if we take $\hat{o}$ a minimally displaced point and $\hat\lambda \in \mathbb{N}^\mathcal{U}$ an infinite number such that $  \left\lVert G \right\rVert^\mathcal{U}_{X} \leq N\hat{\lambda}$ for some $N \in \mathbb{N}$, $G$ acts on $(Con^\mathcal{U}(\hat{o}, \hat{\lambda}),d)$. If $\hat\lambda = \left\lVert G \right\rVert^\mathcal{U}_{X}$, this action has no global fixed point : if it fixed a point $\hat{x}$, we would have $st(d^\mathcal{U}(\hat{x}, s\hat{x})/\hat\lambda )=  0 $ for all $s \in S$, which is impossible by the definition of the minimal displacement. \\
    
  A geodesic metric space $(X, d)$ is said to be a \emph{real tree} if there exists a unique injective continuous path between two distinct points. We say that an action of a group on a real tree is superstable if for all nondegenerate segments $J \subseteq I$ such that $Fix(I) \neq \{1\}$, $Fix(J) = Fix(I)$. 
  
\subsection{Preliminaries on hyperbolic groups}

Throughout this subsection, we fix a nonprincipal ultrafilter $\mathcal{U}$ and a finitely generated group $G$, with $S = \{ s_1, \dots, s_m\}$ a finite generating set. We let $d$ be the word metric on $G$ induced by $S$ and $l$ the corresponding word length. If $\mathbf{g}=(g_1, \dots, g_r) \in G$ is a tuple, we let $l(\mathbf{g}) = \max (l(g_1), \dots, l(g_r))$. \\

We denote the Cayley graph of $G$ by $(X,d)$. We call $tl(g) = \min_{x \in X}d(x, g.x)$ the \emph{translation length} of an element $g \in G$ . We say that a geodesic triangle $\Delta \subseteq X$ is $\delta$-slim if every side is contained in the union of the $\delta$-neighborhoods of the two other sides. We say that $(X,d)$ is $\delta$-hyperbolic if every triangle of $X$ is $\delta$-slim. If $(X,d)$ is $\delta$-hyperbolic for some $\delta$, we say that $G$ is \emph{hyperbolic} and we call $\delta$ a hyperbolicity constant of $G$. We say that a hyperbolic group $G$ is \emph{elementary} if it is virtually cyclic. The following proposition is a standard consequence of hyperbolicity - see \cite{Gromov1987} for a proof.
\begin{proposition}
        If $G$ is a hyperbolic group, its asymptotic cones $(Con_G^\mathcal{U}(\hat{o}, \hat{\lambda}),d)$ are real trees.
\end{proposition}
  We will later use the following proposition from \cite[Lemma 3.14]{Perin2008} on the translation length in torsion-free hyperbolic groups.
\begin{proposition}\label{powertrlength}
    Let $G$ be a torsion-free hyperbolic group, $S$ a finite generating set of $G$. Then for any $R > 0$, there exists a constant $M_R$ such that the translation length of $g^{M_R}$ is at least $R$ for all $g \in G \setminus \{1\}$.
\end{proposition}
We now define the stable norm of an element $g \in G$. The following is also in \cite[Chapter 10, Section 6]{CoornaertDelzantPapadopoulos1990}.
\begin{definition}
     Let $G$ be a finitely generated group, $S$ a finite generating set of $G$, and $(X,d)$ its Cayley graph. Let $g \in G$ and $x \in X$. Then, the quantity $$\triplenorm{g} =\lim _{n \to + \infty} \frac{d(g^n.x,x)}{n}$$
        always exists and is independent of $x$. We call it the \emph{stable norm} of $g$.
\end{definition}  Note that for $g \in G$ and $n \in \mathbb{Z}$, $\triplenorm{g^n} = |n| \triplenorm{g}$.
\begin{remark}
   \label{embedstablenorm}
    Let $h : G \to G'$ be a morphism which is a quasi-isometric embedding between two hyperbolic groups. Then, there exists $A, B \in \mathbb{N}$ such that for $g \in G$, $ A^{-1}l_G(g)-B \leq l_{G'}(h(g))$. By applying this to $g^n$ and taking the limit, we obtain $\triplenorm{g}_{G} \leq A \triplenorm{h(g)}_{G'}$.
\end{remark}
Another standard proposition from \cite[Chapter 10, Section 6]{CoornaertDelzantPapadopoulos1990} allows us to compare the stable norm and the translation length.

\begin{proposition}
    \label{stablenormtranslationlength}

    Let $G$ be a torsion-free hyperbolic group, $\delta$ a hyperbolicity constant for $G$, and $g \in G$. Then :

    $$\triplenorm{g} \leq tl(g) \leq \triplenorm{g} + 16 \delta$$
\end{proposition}

We will regularly use two particular algebraic properties of torsion-free hyperbolic groups : they are equationally noetherian and CSA. 

\begin{definition}
    A group $G$ is said to be \emph{equationally noetherian} if, for any tuple of variables $\mathbf{X} = (X_1, \dots, X_n)$ and every infinite system of equations $\Sigma(\mathbf{X})$ with coefficients in $G$, there exists a finite subsystem $\Sigma_0(\mathbf{X})$ having the same set of solutions in $G$. In other words, $\{\mathbf{g} \in G \mid \Sigma(\mathbf{g})\} = \{\mathbf{g} \in G\mid \Sigma_0(\mathbf{g}) \}$.
\end{definition}
 The following theorem is a classical result of Sela (see \cite[Theorem 1.22]{SelaVII} ) :
\begin{proposition}[Sela]\label{Hypeqnoeth}
    Torsion-free hyperbolic groups are equationally noetherian.
\end{proposition}

We will often use the following proposition when dealing with equationally noetherian groups.

\begin{proposition}
   \label{eqnoethquot}
    Let $G$ be an equationally noetherian group, $L$ a finitely generated group, $S$ a finite generating set of $L$, and $\pi : L \to Q$ a quotient of $L$. There exists a finite system of equations $\Sigma(\mathbf{X}) = (\bigwedge_{i =1}^m \omega_i(\mathbf{X})=1)$ such that $\omega_i(S) \in \ker(\pi)$ for all $1 \leq i \leq m$ and, for every morphism $h : L \to G$, $h$ factors through $Q$ if and only if $h(S)$ satisfies $\Sigma(h(S))$.
\end{proposition}

\begin{proof}
Let $S = \{ s_1, \dots, s_k\}$ and $\mathbf{X} = (X_1, \dots, X_k)$. Then, there exists a morphism $f : \langle \mathbf{X} \rangle \to L$ sending $X_i$ to $s_i$. Consider $(\omega_i(\mathbf{X}))_{i \in \mathbb{N}}$ an enumeration of $f^{-1}(\ker(\pi))$ as words in the free group $\langle \mathbf{X} \rangle$. We look at the system of equations $\Sigma'(\mathbf{X}) := (\bigwedge_{i \in \mathbb{N}} \omega_i(\mathbf{X})=1)$ ; since $G$ is equationally noetherian, there exists a finite subsystem $\Sigma(\mathbf{X}) := (\bigwedge_{i =1}^m \omega_i(\mathbf{X})=1)$ equivalent to $\Sigma'$. Then a morphism $h$ defined on $L$ factors through the quotient if and only if $\omega_1(S), \dots, \omega_m(S) \in \ker(h)$ - which is equivalent to $\Sigma(h(S))$.
\end{proof}

\begin{definition}
    We say that a group $G$ is CSA if for any maximal abelian subgroup $A$, every $g \in G$ such that $A \cap A^g \neq \{1\}$ is in $A$.
\end{definition}
\begin{remark}
    \label{remarkCSA}
    If $G$ is a torsion-free CSA group, then its ultrapower $G^\mathcal{U}$ and any of its subgroups are torsion-free CSA. Indeed, being torsion-free CSA is axiomatizable by universal sentences, hence these properties are preserved under taking ultrapowers and subgroups.
\end{remark}
It is well known that torsion-free hyperbolic groups are CSA (see for instance \cite{GrovesWilton2018}). In particular, we will need the following proposition for the shortening argument. It is a consequence of \cite[Proposition 9]{MyasnikovRemeslennikov}.
\begin{proposition}
    \label{solvsubCSA}
    Let $G$ be a torsion-free CSA group. Then every finitely generated virtually solvable subgroup $H$ of $G$ is free abelian.
\end{proposition}

\subsection{Transverse coverings and actions on $\mathbb{R}$-trees}

To prove Merzlyakov's theorem in any torsion-free hyperbolic group $G$, we will make a $G$-limit group $L$ act on an asymptotic cone of $G$. Then, we will need to study the action of $L$ on a real tree. This subsection is the technical bridge that will allow us to convert this action to an action on a simplicial tree. We refer to \cite{AIF_2008__58_1_159_0} and \cite{SerreTrees} for background on actions on real trees and simplicial trees respectively. Recall that an action of a group $G$ on a real tree $T$ is said to be \emph{minimal} if there are no proper $G$-invariant subtrees of $T$.

\begin{definition}
    Let $L$ be a finitely generated group acting on a real tree $T$. A \emph{transverse covering} of $T$ for this action is a $L$-invariant family of nondegenerate subtrees $\mathcal{T} = (T_v)_{v \in V_1}$ such that :
    \begin{enumerate}
        \item Every $T_v$ is a closed subtree of $T$ ;
        \item Every arc of $T$ is covered by a finite subfamily of $\mathcal{T}$ ;
        \item For $v_1 \neq v_2$, $T_{v_1} \cap T_{v_2}$ is at most a point.
    \end{enumerate}
\end{definition}
The point of transverse coverings is that they are associated to simplicial trees.

\begin{definition}
        Let $L$ be a finitely generated group acting on a real tree $T$, and $\mathcal{T} = (T_v)_{v \in V_1}$ a transverse covering for this action. The \emph{skeleton} of $\mathcal{T}$ is the simplicial tree defined by the vertex set $V = V_0 \cup V_1$ where $V_0$ is the set of all points $x \in T$ lying in the intersection of two distinct $T_v \in \mathcal{T}$, and $V_1$ is the index set of $\mathcal{T}$, and by the set of all edges $(x,v)$ such that $x \in V_0, v \in V_1$ and $x \in T_v$. 
\end{definition}
The following proposition follows from Lemma 1.5 from \cite{AIF_2008__58_1_159_0}.
\begin{proposition}
  \label{transverseimpliesskeleton}
    Let $L$ be a finitely generated group acting on a real tree $T$, and $\mathcal{T} = (T_v)_{v \in V_1}$ a transverse covering for this action. Then $L$ acts on the skeleton $T'$ of $\mathcal{T}$, such that the vertex stabilizer of a vertex $x \in V_0$ for this action is $Stab_{L}(x)$ for the action of $L$ on $T$, the stabilizer of a vertex $v \in V_1$ is the $Stab_L(T_v)$ and the stabilizer of an edge $(x, v)$ is $Stab_L(x) \cap Stab_L(T_v)$. Furthermore, if the action of $L$ on $T$ is minimal, then its action on $T'$ is minimal too.
\end{proposition}

According to Bass-Serre theory, this action of $L$ on a simplicial tree gives us a splitting of $L$ as a graph of groups : we will use this proposition to show that a limit quotient of $\Gamma_\Sigma$ can be split as a free product, hence obtaining an algebraic formal solution. \\

Let $L$ be a finitely generated group acting on a real tree $T$. To obtain the existence of a transverse covering, we will need to bound the number of branch points. A \emph{branch point} is a point $p \in T$ such that $T \setminus \{ p\}$ has at least $3$ connected components. A work in preparation by Guirardel and Levitt proves the following theorem :

\begin{theorem}
\label{GuiLev}
    Let $L$ be a finitely generated group acting on a real tree $T$ with a superstable, minimal action and finitely generated arc stabilizers. Then there is a finite number of orbits of pairs (branch points, direction at that point).
\end{theorem}

\end{section}

\begin{section}{Additive cuts and hulls in ultrapowers}

Fix $\mathcal{U}$ a nonprincipal ultrafilter. Let $G$ be a finitely generated group, $S$ a finite generating set and $l$ the corresponding length function. The goal of this section is to define subgroups of $G^\mathcal{U}$ containing $G$ which are natural candidates for being elementarily embedded in $G^\mathcal{U}$. We will build them by considering subsets $\Lambda \subseteq \mathbb{N}^\mathcal{U}$, and looking at the set of elements $\hat{g} \in G^\mathcal{U}$ such that $l^\mathcal{U}(\hat{g}) \in \Lambda$. For this process to produce groups, we will restrict ourselves to \emph{additive cuts} of $\mathbb{N}^\mathcal{U}$:

\begin{definition}
    Let $\Lambda$ be a nontrivial subset of $\mathbb{N}^\mathcal{U}$. We say that $\Lambda$ is an \emph{additive cut} if it satisfies the following properties : 
    \begin{enumerate}
    \item nonzero : $\Lambda \neq \{ 0 \}$ ;
    \item downward closure : if $\hat{\lambda} \in \Lambda$, $\hat{\mu} \in \mathbb{N}^{\mathcal{U}}$ such that $\hat{\mu} \leq \hat{\lambda}$ , $\hat{\mu} \in \Lambda$ ;
    \item closure under addition : for all $\hat{\lambda}$, $\hat{\mu} \in \Lambda$, $\hat{\lambda} + \hat{\mu} \in \Lambda$.
\end{enumerate}
More generally, if $\Lambda$ is a nontrivial downward closed set of $\mathbb{N}^\mathcal{U}$, we say that it is a \emph{cut}.
\end{definition}
Note that an additive cut $\Lambda$ always contains all $\mathbb{N}$ : it contains a nonzero element $\hat{\mu} \geq 1$ which implies that $1 \in \Lambda$, hence $\mathbb{N} \subseteq \Lambda$ since $\Lambda$ is closed under addition. 

\begin{definition}
    Let $G$ be a finitely generated group, $S$ a finite generating set and $l$ the corresponding length function. Let $\Lambda \subseteq \mathbb{N}^\mathcal{U}$ be an additive cut. We define $B(G,\Lambda) = \{ \hat{g} \in G^\mathcal{U} \mid l^\mathcal{U}(\hat{g}) \in \Lambda \}$. We call it the \emph{hull} of $G$ associated with $\Lambda$.
\end{definition}
The fact that every additive cut $\Lambda$ contains $\mathbb{N}$ implies that every hull $B(G, \Lambda)$ contains $G$. Then, given an additive cut $\Lambda$, $B(G, \Lambda)$ is a subgroup of $G^\mathcal{U}$ : by the triangle inequality if $\hat{g}, \hat{h} \in B(G, \Lambda)$, then $l^\mathcal{U}(\hat{g}\hat{h}) \leq l^\mathcal{U}(\hat{g}) +l^\mathcal{U}(\hat{h}) \in \Lambda$, and $l^\mathcal{U}(\hat{g}^{-1}) = l^\mathcal{U}(\hat{g}) \in \Lambda$. \\

Furthermore, the hulls $B(G, \Lambda)$ do not depend on the choice of the generating set $S$ : if we take another generating set $S'$, and we denote by $l_{S'}$ the associated length function, there exists $C \in \mathbb{N}\setminus\{0\}$ such that $l^\mathcal{U} \leq C l^\mathcal{U}_{S'}$ and $l^\mathcal{U}_{S'} \leq Cl^\mathcal{U}$. Hence, given an additive cut $\Lambda$ and $\hat{g} \in G^\mathcal{U}$, $l^\mathcal{U}(\hat{g}) \in \Lambda$ if and only if $l_{S'}^\mathcal{U}(\hat{g}) \in \Lambda$ since $\Lambda$ is downward closed and closed under addition. \\

These groups are not always elementarily embedded in $G^\mathcal{U}$, as we will show later in Section 5. Hence we still need to look at specific subclasses of additive cuts and hulls. For this purpose, we will impose additional stability conditions, such as stability under particular sets of functions. For any countable set $\mathcal{C}$ of functions from $\mathbb{N}$ to $\mathbb{N}$, we say that an additive cut $\Lambda$ is \emph{$\mathcal{C}$}-stable if for all $\hat{\lambda} \in \Lambda$  and $\rho \in \mathcal{C}$, $\rho(\hat{\lambda}) \in \Lambda$. In the following subsection, we show that this notion of $\mathcal{C}$-stability only depends on how fast the functions in $\mathcal{C}$ grow, hence we can restrict ourselves to specific kinds of growth hierarchies $\mathcal{F} = (\rho_s)_{s \in \mathbb{N}}$ satisfying some closure properties. We start by defining these hierarchies.

\subsection{Growth hierarchies}

\begin{definition}
 \label{defhierarchies}
    Let $\mathcal{F} =(\rho_s)_{s \in \mathbb{N}}$ be a sequence of functions from $\mathbb{N}$ to $\mathbb{N}$. We say that it is a \emph{growth sequence} if $\rho_s(k) \leq \rho_{s'}(k')$ for all $s, s', k, k' \in \mathbb{N}$ such that $s \leq s', k \leq k'$. We say that it is a \emph{suitable growth hierarchy}, or simply \emph{suitable hierarchy}, if it is a growth sequence and it satisfies the following conditions :
    \begin{enumerate}
    \item There exists $s \in \mathbb{N}$ such that $\rho_s(k) \geq (k+1)$ for all $k$.
        \item For all $s \in \mathbb{N}$, there exists $s' \in  \mathbb{N}$ such that, for all $k\in \mathbb{N}$, $\rho_s(2k) \leq \rho_{s'}(k)$.
        \item For all $s \in \mathbb{N}$, there exists $s' \in  \mathbb{N}$ such that for all $k \in \mathbb{N}$, $2\rho_s(k) \leq \rho_{s'}(k)$.
        \item For all $s,s' \in \mathbb{N}$ there exists $t \in \mathbb{N}$ such that for all $k \in \mathbb{N}$, $\rho_s \circ \rho_{s'}(k) \leq \rho_t(k)$ .

    \end{enumerate}
\end{definition}

\begin{example}
\label{exsuitable}
    \begin{enumerate}
        \item The linear functions $\mathcal{F}_{Lin} = (\rho_s)_{s \in \mathbb{N}}$ defined by $\rho_s(0) = s$ and $\rho_s(k) = sk$ for $k > 0$ form a suitable growth hierarchy.
        \item The power functions $\mathcal{F}_{Pol} = (\rho_s)_{s \in \mathbb{N}}$ defined by $\rho_s(0) = \rho_s(1) = s$ and $\rho_s(k) = k^s$ for $k > 1$ form a suitable growth hierarchy.
        \end{enumerate}
\end{example}

\begin{remark}
    Any additive cut $\Lambda$ is a $\mathcal{F}_{Lin}$-stable cut, since stability under addition is enough to show that if $\hat{\lambda} \in \Lambda$ then $s\hat{\lambda} \in \Lambda$ for all $s \in \mathbb{N}$. Conversely, if $\mathcal{F} = (\rho_s)_{s \in \mathbb{N}}$ is a suitable hierarchy and a nonzero cut $\Lambda$ is $\mathcal{F}$-stable, then it is an additive cut : there exists $s \in \mathbb{N}$ such that $\rho_s(k) \geq 2(k+1)$, so if we take $\hat\lambda \leq \hat\mu \in \Lambda$, $\rho_s(\hat\mu) \geq 2(\hat\mu + 1) \geq \hat \lambda + \hat \mu $ hence $\hat\lambda + \hat \mu \in \Lambda$ since $\Lambda$ is downward closed.
\end{remark}

The following proposition shows that we do not lose any generality by restricting ourselves to suitable hierarchies instead of arbitrary countable sets of functions.

\begin{proposition}
   \label{hierfunceq}
    Let $\mathcal{C}$ be a countable set of functions from $\mathbb{N}$ to $\mathbb{N}$. Then there exists a suitable growth hierarchy $\mathcal{F}$ such that for every ultrafilter $\mathcal{U}$, any additive cut $\Lambda$ is $\mathcal{C}$-stable if and only if it is $\mathcal{F}$-stable.
\end{proposition}
\begin{proof}
    Let $\mathcal{U}$ be a nonprincipal ultrafilter and $\Lambda \subseteq \mathbb{N}^\mathcal{U}$ be a nontrivial downward closed subset stable under addition. First, note that $\Lambda$ is nontrivial, hence it contains a nonzero element ; since it is downward closed, it contains $1$, hence it is stable under the successor map $\sigma : k \to k+1$ and under the map $\beta_2 : k \to 2k$ (since it is closed under addition). Therefore we can assume without loss of generality that $\mathcal{C}$ contains $\sigma$ and $\beta_2$. \\
    
    Then, we show that we may reduce to the case where $\mathcal{C}$ is a set of nondecreasing functions. For every function $\alpha : \mathbb{N} \to \mathbb{N}$, define $\tilde{\alpha} : k \to \max_{0 \leq i \leq k} \alpha(i)$. Then $\Lambda$ is stable under $\alpha$ if and only if it is stable under $\tilde{\alpha}$. Indeed, since $\Lambda$ is downward closed and $\alpha(k) \leq \tilde{\alpha}(k)$ for all $k \in \mathbb{N}$, if $\Lambda$ is stable under $\tilde{\alpha}$ it is stable under $\alpha$. Conversely, suppose that $\Lambda$ is stable under $\alpha$ and consider $\hat{\lambda} = (\lambda_k)_{k \in \mathbb{N}} \in \Lambda$. Then for all $k \in \mathbb{N}$ there exists $\mu_k \leq \lambda_k$ such that $\alpha(\mu_k) = \tilde{\alpha}(\lambda_k)$. Since $\Lambda$ is downward closed, $\hat{\mu} \in \Lambda$ ; hence $\alpha^\mathcal{U}(\hat{\mu}) = \tilde{\alpha}^\mathcal{U}(\hat\lambda) \in \Lambda$. Hence we replace $\mathcal{C}$ by $\tilde{\mathcal{C}} = \{ \tilde{\alpha} \mid \alpha \in \mathcal{C}\}$. \\

    Next, we note that $\Lambda$ is $\tilde{\mathcal{C}}$-stable if and only if it is stable under its closure under composition, denoted by $\bar{\mathcal{C}}$. Since $\mathcal{C}$ is countable, $\bar{\mathcal{C}}$ is countable too. Let $(\alpha_i)_{i \in \mathbb{N}}$ be an enumeration of $\bar{\mathcal{C}}$ ; we will construct a suitable hierarchy from this enumeration. \\
    
Define $\rho_s : k \to \max_{0 \leq i \leq s}(\alpha_i(k))$ and let $\mathcal{F} = (\rho_s)_{s \in \mathbb{N}}$. Then for any $\hat{\lambda} \in \mathbb{N}^\mathcal{U}$ and each $s \in \mathbb{N}$, there exists an index $ i \leq s$ such that $\rho_s^\mathcal{U}(\hat\lambda) = \alpha_i^\mathcal{U}(\hat\lambda)$, hence if $\Lambda$ is stable under $\mathcal{C}$ it is stable under $\mathcal{F}$ ; but every function $\alpha \in \mathcal{C}$ is bounded by $\rho_s$ for $s$ large enough, hence if it is stable under $\mathcal{F}$ it is stable under $\mathcal{C}$. It remains to prove that $\mathcal{F}$ is a suitable hierarchy. \\
    
    It is a growth hierarchy because we built it from $\bar{\mathcal{C}}$ which only contains nondecreasing functions. Then, since $\bar{\mathcal{C}}$ contains $\sigma$, for $s$ large enough we have $\rho_s(k) \geq k+1$ for all $k$. Furthermore, for all $s, s', k \in \mathbb{N}$, $\rho_s \circ \rho_{s'}(k) = \max_{\substack{ i \leq s \\j \leq s'}} \alpha_i \circ \alpha _j (k)$, hence it is enough to take $t$ such that $\rho_t$ is larger than all the relevant $\alpha_i \circ \alpha_j$ to obtain $\rho_t(k) \geq \rho_s \circ \rho_{s'}(k)$ for all $k$. Finally, since $\bar{\mathcal{C}}$ contains $\beta_2$, the same reasoning shows that, for all $s \in \mathbb{N}$, there exists $t \in \mathbb{N}$ such that $\rho_t(k) \geq \rho_s(2k)$ and $\rho_t(k) \geq 2\rho_s(k)$ for all $k$. Note that the definition of $\mathcal{F}$ does not depend on $\mathcal{U}$, hence the same suitable hierarchy $\mathcal{F}$ works for all $\mathcal{U}$.
\end{proof}
The following examples detail how we similarly obtain suitable hierarchies for the sets of computable and primitive recursive functions.
\begin{example}
\begin{enumerate}
        \item Let $(\rho_s)_{s \in \mathbb{N}}$ be an enumeration of all nondecreasing computable functions, and define $\tilde{\rho}_s(k) = \max\{\rho_0(k), \dots, \rho_s(k)\}$. Then $(\tilde{\rho}_s)_{s \in \mathbb{N}}$ is a growth sequence, and if $g$ is a nondecreasing computable function there exists $s \in \mathbb{N}$ such that $g \leq \tilde{\rho}_s$. Given $s, s'  \in \mathbb{N}$, the functions $k \mapsto 2\tilde{\rho}_s(k)$, $k \mapsto \tilde{\rho}_s(2k)$ and $k \mapsto \tilde{\rho}_s \circ \tilde{\rho}_{s'}(k)$ are nondecreasing computable, so they are bounded by some $\tilde{\rho}_t$, hence the hierarchy $\mathcal{F}_{Comp} = (\tilde{\rho}_s)_{ s\in \mathbb{N}}$ is suitable.
            \item We define a hierarchy for primitive recursive functions using the extended Grzegorczyk hierarchy. We define $F_0(k) = k+1$ and $F_{s+1}(k) = F_s^{k+1}(k)$ ; and we let $\rho_s(k) = F_s(k+1)$. Then the $\rho_s$ are obviously primitive recursive and according to \cite[Section 2.2]{Schmitz} every primitive recursive map is eventually bounded by some $\rho_s$. Then $(\rho_s)_{s \in \mathbb{N}}$ is a growth sequence, $\rho_0(k) \geq k$, and given $s, s'  \in \mathbb{N}$, the functions $k \mapsto 2\rho_s(k)$, $k \mapsto \rho_s(2k)$ and $k \mapsto \rho_s \circ \rho_{s'}(k)$ are primitive recursive, hence they are eventually bounded by some $\rho_t$. Finally, note that $\rho_s(k)$ goes to infinity for all $k$ when $s$ goes to infinity, so every function which is eventually bounded by some $\rho_s$ is bounded by some $\rho_{s'}$ ; this proves that $(\rho_s)_{s \in \mathbb{N}}$ is a suitable hierarchy. We call it $\mathcal{F}_{PR}$.
\end{enumerate}
\end{example}

\subsection{Principal $\mathcal{F}$-stable cuts}

We will now define two particular classes of $\mathcal{F}$-stable cuts which will play a particular role in the structure of $\mathcal{F}$-stable cuts : we will show that they are respectively the largest which doesn't contain an infinite number $\hat{\lambda} \in \mathbb{N}^\mathcal{U}$, and the smallest $\mathcal{F}$-stable cuts containing an infinite number $\hat{\lambda} \in \mathbb{N}^\mathcal{U}$.

\begin{definition}
    Let $\mathcal{U}$ be a nonprincipal ultrafilter, $\mathcal{F} =(\rho_s)$ a suitable hierarchy, and $\hat{\lambda} \in \mathbb{N}^\mathcal{U}$ an infinite number. We define the following sets :
        \begin{enumerate}
        \item  $ o^\mathcal{U}_{\mathcal{F}}(\hat{\lambda}) = \{ \hat{\mu} \in \mathbb{N}^\mathcal{U} \mid \forall s\in \mathbb{N},\rho_s(\hat{\mu}) \leq \hat{\lambda} \}$ ;
        \item $ O^\mathcal{U}_{\mathcal{F}}(\hat{\lambda}) = \{ \hat{\mu} \in \mathbb{N}^\mathcal{U} \mid \exists s\in \mathbb{N},\hat{\mu} \leq \rho_s(\hat{\lambda}) \}$.
        \end{enumerate}
\end{definition}

\begin{example}
\label{exampleoO}
    Take $\mathcal{F}_{Lin} = (\rho_s)_{s \in \mathbb{N}}$ and $\hat{\lambda} = (\lambda_k)$ an infinite number. Then $\hat{\mu} \in o^\mathcal{U}_{\mathcal{F}}(\hat{\lambda})$ if for all $s \in \mathbb{N}$, for $\mathcal{U}$-almost all $k$, $s\mu_k \leq \lambda_k$, which is equivalent to $\lim_\mathcal{U} \mu_k/\lambda_k = 0$. Similarly, $\hat{\mu} \in O^\mathcal{U}_{\mathcal{F}}(\hat{\lambda})$ if there exists $s \in \mathbb{N}$ such that for $\mathcal{U}$-almost all $k$, $ \mu_k \leq s\lambda_k$ which is equivalent to $\lim_\mathcal{U} \mu_k/\lambda_k < + \infty$. This is similar to the usual Landau notation, hence we write $o^\mathcal{U}(\hat{\lambda})$ and $O^\mathcal{U}(\hat{\lambda})$  instead of $o^\mathcal{U}_{\mathcal{F}_{Lin}}(\hat{\lambda})$ and $O^\mathcal{U}_{\mathcal{F}_{Lin}}(\hat{\lambda})$.
\end{example}

\begin{proposition} \label{oOsubmonoids}
 Let $\mathcal{U}$ be a nonprincipal ultrafilter, $\mathcal{F} =(\rho_s)$ a suitable hierarchy, and $\hat{\lambda}$ an infinite number. Then $o^\mathcal{U}_{\mathcal{F}}(\hat{\lambda})$ and $O^\mathcal{U}_{\mathcal{F}}(\hat{\lambda})$ are $\mathcal{F}$-stable cuts. We call them the \emph{principal $\mathcal{F}$-stable cuts} associated to $\hat\lambda$. 
\end{proposition}

\begin{proof}
We prove that those sets contain $\mathbb{N}$, hence they are nonzero. Let $a \in \mathbb{N}$ and $\hat{a}$ the constant sequence $a_n = a$. Then for all $s \in \mathbb{N}$, $\rho_s(a_n) = \rho_s(a) \leq \hat{\lambda}$ hence $\hat{a} \in o^\mathcal{U}_{\mathcal{F}}(\hat{\lambda})$. Additionally, there exists $s$ such that $\rho_s(\hat{\lambda}) \geq \hat\lambda \geq \hat{a}$ hence $\hat{a} \in O^\mathcal{U}_{\mathcal{F}}(\hat{\lambda})$.\\

Let $\hat{\mu} \in o^\mathcal{U}_{\mathcal{F}}(\hat{\lambda})$ and $\hat{\nu} \in \mathbb{N}^\mathcal{U}$. Assume that $\hat{\nu} \leq \rho_s(\hat{\mu})$ for some $s$, and let us prove that $\hat{\nu} \in o^\mathcal{U}_\mathcal{F}(\hat\lambda)$. This is enough to prove that $o^\mathcal{U}_\mathcal{F}(\hat\lambda)$ is a $\mathcal{F}$-stable cut. Let $s' \in \mathbb{N}$, since $\mathcal{F}$ is suitable, there exists $t \in \mathbb{N}$ such that $\rho_{s'} \circ \rho_{s}(k) \leq \rho_t(k)$ for all $k$. Then we have $\rho_{s'}(\hat{\nu}) \leq \rho_{s'} \circ \rho_{s} (\hat{\mu}) \leq \rho_t(\hat{\mu}) \leq \hat{\lambda}$, which proves $\hat{\nu} \in o^\mathcal{U}_{\mathcal{F}}(\hat{\lambda})$. \\

We now do the same for $O^\mathcal{U}_{\mathcal{F}}(\hat{\lambda})$. Suppose that $\hat{\mu} \in O^\mathcal{U}_{\mathcal{F}}(\hat{\lambda})$ and $\hat{\nu} \leq \rho_s(\hat{\mu})$. Let $s' \in \mathbb{N}$ such that $\hat{\mu} \leq \rho_{s'}(\hat{\lambda})$, and $t \in \mathbb{N}$ such that for all $k$, $\rho_s \circ \rho_{s'} (k) \leq \rho_t(k)$. Then $\hat{\nu} \leq \rho_s(\hat{\mu}) \leq \rho_s \circ \rho_{s'} (\hat{\lambda}) \leq \rho_t(\hat{\lambda}) $, so $\hat{\nu} \in O^\mathcal{U}_{\mathcal{F}}(\hat{\lambda})$.
\end{proof}

\begin{proposition}
    \label{smallestbiggest}
    Let $\hat{\lambda} \in \mathbb{N}^\mathcal{U}$ be an infinite number. Then $o^\mathcal{U}_{\mathcal{F}}(\hat{\lambda})$ is the largest $\mathcal{F}$-stable cut which does not contain $\hat{\lambda}$ and $O^\mathcal{U}_{\mathcal{F}}(\hat{\lambda})$ is the smallest $\mathcal{F}$-stable cut which contains $\hat{\lambda}$.
\end{proposition}
\begin{proof}
    Let $\Lambda$ be a $\mathcal{F}$-stable cut which contains $\hat{\mu} \notin o^\mathcal{U}_{\mathcal{F}}(\hat{\lambda})$. Then there exists $s$ such that $\hat{\lambda} \leq \rho_s({\hat{\mu}})$, hence $\hat{\lambda} \in \Lambda$. By contraposition, any $\mathcal{F}$-stable cut which does not contain $\hat{\lambda}$ is a subset of $o^\mathcal{U}_{\mathcal{F}}(\hat{\lambda})$. It remains to show that $\hat{\lambda} \notin o^\mathcal{U}_\mathcal{F}(\hat{\lambda})$. Since $(\rho_s)$ is a suitable hierarchy, there exists $s \in \mathbb{N}$ such that $\rho_s(k) \geq k$ for all $k$ ; and there exists $s'$ such that $\rho_{s'}(k) \geq \rho_s(2k) \geq 2k$, hence $\rho_{s'}(\hat{\lambda}) > \hat{\lambda}$.\\

    Let $\Lambda$ be a $\mathcal{F}$-stable cut containing $\hat{\lambda}$. Then if $\hat{\mu} \in O^\mathcal{U}_{\mathcal{F}}(\hat{\lambda})$, there exists $s$ such that $\hat{\mu} \leq \rho_s(\hat{\lambda})$ hence $\hat{\mu} \in \Lambda$, therefore $O^\mathcal{U}_{\mathcal{F}}(\hat{\lambda}) \subseteq \Lambda$. Since $(\rho_s)$ is suitable, there exists $s \in \mathbb{N}$ such that $\rho_s(k) \geq k$ hence $\rho_s(\hat\lambda) \geq \hat{\lambda}$ and $\hat{\lambda} \in O^\mathcal{U}_{\mathcal{F}}(\hat{\lambda})$.
\end{proof}

The following is an immediate corollary of \Cref{smallestbiggest} : 

\begin{corollary}
\label{structureoO}
    Let $\mathcal{F} = (\rho_s)_{s \in \mathbb{N}}$ be a suitable hierarchy and $\Lambda$ be a $\mathcal{F}$-stable cut different from $\mathbb{N}$. Then $\Lambda = \cup_{\hat{\lambda} \in \Lambda\setminus \mathbb{N}} O^\mathcal{U}_{\mathcal{F}}(\hat{\lambda})$, and $\Lambda = \cap_{\hat\lambda \notin \Lambda} o^\mathcal{U}_\mathcal{F}(\hat\lambda)$.
\end{corollary}

\begin{remark}
    The class of $\mathcal{F}$-stable cuts is stable under (possibly infinite) nonempty unions and intersections, so every union of $O^\mathcal{U}_{\mathcal{F}}(\hat{\lambda})$ (respectively every intersection of $o^\mathcal{U}_\mathcal{F}(\hat\lambda)$) is a $\mathcal{F}$-stable cut. Hence a subset of $\mathbb{N}^\mathcal{U}$ (different from $\mathbb{N}$) is a $\mathcal{F}$-stable cut if and only if it is a union of $O^\mathcal{U}_{\mathcal{F}}(\hat{\lambda})$ (respectively an intersection of $o^\mathcal{U}_\mathcal{F}(\hat\lambda)$). \\
    
    Furthermore, since every $\mathcal{F}$-stable cut is an additive cut, we can write every $\mathcal{F}$-stable cut for any $\mathcal{F}$, and in particular the $O^\mathcal{U}_{\mathcal{F}}(\hat{\lambda})$ and $o^\mathcal{U}_{\mathcal{F}}(\hat{\lambda})$, as directed unions of $O^\mathcal{U}(\hat{\lambda})$ or intersections of $o^\mathcal{U}(\hat{\lambda})$.
\end{remark}

Many elementary properties of principal $\mathcal{F}$-stable cuts follow directly from \Cref{smallestbiggest}.
\begin{corollary}
\label{oOproperties}
    Let $\mathcal{F} =(\rho_s)$ be a suitable hierarchy, $\mathcal{U}$ an ultrafilter and $\hat{\lambda}$ an infinite number. Then :
    \begin{enumerate}
        \item $o^\mathcal{U}_{\mathcal{F}}(\hat{\lambda}) \subseteq O^\mathcal{U}_{\mathcal{F}}(\hat{\lambda})$.
        \item For every $\hat{\mu} \geq \hat{\lambda} \in \mathbb{N}^\mathcal{U}$ , we have $ o^\mathcal{U}_{\mathcal{F}}(\hat{\lambda}) \subseteq o^\mathcal{U}_{\mathcal{F}}(\hat{\mu})$ and $ O^\mathcal{U}_{\mathcal{F}}(\hat{\lambda}) \subseteq O^\mathcal{U}_{\mathcal{F}}(\hat{\mu})$.
        \item Let $\hat{\mu}$ be an infinite number such that  $\hat{\lambda} \in o^\mathcal{U}_{\mathcal{F}}(\hat{\mu})$. Then $O^\mathcal{U}_{\mathcal{F}}(\hat{\lambda}) \subseteq o^\mathcal{U}_{\mathcal{F}}(\hat{\mu})$.
        \item For every $\hat{\mu} \geq \hat{\lambda} \in \mathbb{N}^\mathcal{U}$, $\hat{\mu} \notin o^\mathcal{U}_{\mathcal{F}}(\hat{\lambda})$, and $\hat{\lambda} \in O^\mathcal{U}_{\mathcal{F}}(\hat{\mu})$.
    \end{enumerate}
\end{corollary}
\begin{proof}
   First note that, since $\mathcal{F}$-stable cuts are initial segments, given two $\mathcal{F}$-stable cuts $\Lambda, \Lambda'$, either $\Lambda \subseteq \Lambda'$ or $\Lambda' \subseteq \Lambda$.
    \begin{enumerate}
        \item We have $\hat{\lambda} \in O^\mathcal{U}_{\mathcal{F}}(\hat{\lambda})$ but $\hat{\lambda} \notin o^\mathcal{U}_{\mathcal{F}}(\hat{\lambda})$ hence $O^\mathcal{U}_{\mathcal{F}}(\hat{\lambda}) \not\subseteq o^\mathcal{U}_{\mathcal{F}}(\hat{\lambda})$ therefore $o^\mathcal{U}_{\mathcal{F}}(\hat{\lambda}) \subseteq O^\mathcal{U}_{\mathcal{F}}(\hat{\lambda})$.
        \item Let $\hat{\mu} \geq \hat{\lambda}$ be two infinite numbers. According to the previous point, $\hat{\mu} \notin o^\mathcal{U}_{\mathcal{F}}(\hat{\lambda})$ and $\hat{\lambda} \in O^\mathcal{U}_{\mathcal{F}}(\hat{\mu})$. We then apply \Cref{smallestbiggest} ; since $o^\mathcal{U}_{\mathcal{F}}(\hat{\mu})$ is the largest $\mathcal{F}$-stable cut not containing $\hat{\mu}$, we have $ o^\mathcal{U}_{\mathcal{F}}(\hat{\lambda}) \subseteq o^\mathcal{U}_{\mathcal{F}}(\hat{\mu})$, and since $ O^\mathcal{U}_{\mathcal{F}}(\hat{\lambda})$ is the smallest cut containing $\hat\lambda$, we have $ O^\mathcal{U}_{\mathcal{F}}(\hat{\lambda}) \subseteq O^\mathcal{U}_{\mathcal{F}}(\hat{\mu})$. 
        \item This is an immediate consequence of Proposition \ref{smallestbiggest}, which states that $O^\mathcal{U}_{\mathcal{F}}(\hat{\lambda})$ is the smallest $\mathcal{F}$-stable cut containing $\hat{\lambda}$. 
        \item  $O^\mathcal{U}_{\mathcal{F}}(\hat{\lambda})$ includes $\hat{\lambda}$ and it is downward closed, hence if $\hat{\lambda} \geq \hat{\mu}$, $\hat{\mu} \in O^\mathcal{U}_{\mathcal{F}}(\hat{\lambda})$. On the other hand, if  $\hat{\lambda} \leq \hat{\mu} $, since $o^\mathcal{U}_{\mathcal{F}}(\hat{\lambda})$ doesn't contain $\hat{\lambda}$, it doesn't contain $\hat{\mu}$ either.
    \end{enumerate}
\end{proof}

\begin{example}
    Take $\hat{\lambda}$ an infinite number, and look at $O^\mathcal{U}_{\mathcal{F}_{Pol}}(\hat{\lambda})$. Take $\hat{\mu} \in O^\mathcal{U}_{\mathcal{F}_{Pol}}(\hat{\lambda})$ ; then there exists $s \in \mathbb{N}$ such that $\hat{\mu} \leq \hat{\lambda}^s$, so $\hat{\mu} \in O^\mathcal{U}(\hat{\lambda}^s)$. Hence $O^\mathcal{U}_{\mathcal{F}_{Pol}}(\hat{\lambda}) = \cup_{s \in \mathbb{N}\setminus\{0\}} O^\mathcal{U}(\hat{\lambda}^s)$.
\end{example}
Finally, from any suitable hierarchy $\mathcal{F}$, we can define its diagonal map $\rho_{diag}$ which sometimes allows us to detect whether an element belongs to the principal cuts associated to some infinite $\hat{\lambda}$ by comparison with $\rho_{diag}(\hat\lambda)$.
\begin{proposition}
  \label{propdiag}
    Let $\mathcal{F} = (\rho_s)_{s \in \mathbb{N}}$ be a suitable hierarchy. Define the diagonal map $\rho_{diag}(\hat{\lambda}) = (\rho_m(\lambda_m))$ for $\hat\lambda \in \mathbb{N}^\mathcal{U}$. Let $\hat{\lambda}, \hat{\mu} \in \mathbb{N}^\mathcal{U}$ be two infinite numbers. Then, if $\hat{\mu} \geq \rho_{diag}(\hat{\lambda})$, $\hat{\mu} \notin O^\mathcal{U}_{\mathcal{F}}(\hat{\lambda})$ ; and if $\hat{\lambda} \geq \rho_{diag}(\hat{\mu})$, $\hat{\mu} \in o^\mathcal{U}_{\mathcal{F}}(\hat{\lambda})$. 
\end{proposition}
\begin{proof}
Let $\hat{\mu} \in \mathbb{N}^\mathcal{U}$ such that $\hat{\mu} \geq \rho_{diag}(\hat{\lambda})$. Since $\mathcal{F}$ is a suitable hierarchy, if we take $k \in \mathbb{N}$, either $\rho_k(\hat{\lambda}) = 0$ and there exists $k'$ such that $\rho'_k(\hat\lambda) \geq \hat\lambda + 1 > 0 = \rho_k(\hat\lambda)$, or $\rho_k(\hat\lambda) \neq 0$ and there exists $k'$ such that $\rho_{k'}(\hat{\lambda}) \geq 2\rho_k(\hat{\lambda}) > \rho_k(\hat{\lambda})$. Then $\rho_k(\lambda_n) < \rho_{k'}(\lambda_n) \leq \rho_n(\lambda_n)$ for $\mathcal{U}$-almost all $n$, so $\rho_k(\hat{\lambda}) < \rho_{diag}(\hat{\lambda}) \leq \hat{\mu}$, therefore $\hat{\mu} \notin O^\mathcal{U}_{\mathcal{F}}(\hat{\lambda})$. By the same reasoning, if we suppose $\hat{\lambda} \geq \rho_{diag}(\hat{\mu})$, we have $\rho_k(\hat{\mu}) \leq \rho_{diag}(\hat{\mu}) \leq \hat\lambda$ for all $k$ hence $\hat{\mu} \in o^\mathcal{U}_{\mathcal{F}}(\hat{\lambda})$.
\end{proof}

\subsection{$\mathcal{F}$-hulls}

For this subsection, we fix a nonprincipal ultrafilter $\mathcal{U}$ and a finitely generated group $G$, with $S$ a finite generating set. The goal of this subsection is to introduce the hulls associated with $\mathcal{F}$-stable cuts and, more particularly, principal $\mathcal{F}$-stable cuts.

\begin{definition}
    Let $\mathcal{F}$ be a suitable hierarchy, and $\Lambda$ be an additive cut in $\mathbb{N}^\mathcal{U}$. When $\Lambda$ is a $\mathcal{F}$-stable cut, we say that the corresponding hull $B(G, \Lambda)$ is a \emph{$\mathcal{F}$-hull}.
\end{definition}

We define the principal hulls to be the groups $B(G, \Lambda)$ where $\Lambda$ is a principal cut. They will be the main object of study throughout this paper.

\begin{definition}
    Let $\mathcal{U}$ be a nonprincipal ultrafilter. The \emph{$O^\mathcal{U}_{\mathcal{F}}$-principal hulls} of $G$ are the subgroups of $G^\mathcal{U}$ defined by :
    \\ $$B(G, O^\mathcal{U}_{\mathcal{F}}(\hat{\lambda})) = \{ \hat{g} \in G^\mathcal{U} \mid l^\mathcal{U}(\hat{g}) \in O^\mathcal{U}_{\mathcal{F}}(\hat{\lambda}) \} \text{ with } \hat{\lambda} \in \mathbb{N}^\mathcal{U} \text{ an infinite number.}$$ \\
    The \emph{$o^\mathcal{U}_{\mathcal{F}}$-principal hulls} of $G$ are the subgroups of $G^\mathcal{U}$ defined by :
    \\ $$B(G, o^\mathcal{U}_{\mathcal{F}}(\hat{\lambda})) = \{ \hat{g} \in G^\mathcal{U} \mid l^\mathcal{U}(\hat{g}) \in o^\mathcal{U}_{\mathcal{F}}(\hat{\lambda}) \} \text{ with } \hat{\lambda} \in \mathbb{N}^\mathcal{U} \text{ an infinite number.}$$ \\
    We say that $B$ is a $(\mathcal{F}, \mathcal{U})$-principal hull of $G$ if it is a $O^\mathcal{U}_{\mathcal{F}}$- or a $o^\mathcal{U}_{\mathcal{F}}$-principal hull.
\end{definition}

\begin{remark}
         If we choose a basepoint $\hat{o}$ as the identity element of $G^\mathcal{U}$, the asymptotic cones $(Con_G^\mathcal{U}(\hat{o}, \hat{\lambda}), d)$ can be obtained by quotienting $B(G, O^\mathcal{U}(\hat{\lambda}))$ by $B(G, o^\mathcal{U}(\hat{\lambda}))$. In fact, the principal hull $B(G, O^\mathcal{U}(\hat{\lambda}))$ is precisely the set of elements of $G^\mathcal{U}$ which preserve $X^\mathcal{U}(\hat{o},\hat{\lambda})$ and therefore act on the asymptotic cone $Con_G^\mathcal{U}(\hat{o}, \hat{\lambda})$. \end{remark}

\begin{remark}
    If $\Lambda \subset \Lambda'$ are two $\mathcal{F}$-stable cuts, $B(G, \Lambda) \subseteq B(G, \Lambda')$.
\end{remark}

The following corollary is a direct consequence of \Cref{oOproperties} and the preceding remark.
\begin{corollary}
\label{BCincl}
    Let $\mathcal{F} =(\rho_s)$ be a suitable hierarchy, $\mathcal{U}$ an ultrafilter and $\hat{\lambda}$ an infinite number. Then :
    \begin{enumerate}
        \item $B(G, o^\mathcal{U}_{\mathcal{F}}(\hat{\lambda})) \subseteq B(G, O^\mathcal{U}_{\mathcal{F}}(\hat{\lambda}))$ ;
        \item Let $\hat{\mu}$ be an infinite number such that $\hat{\mu} \leq \hat{\lambda}$. Then $B(G, o^\mathcal{U}_{\mathcal{F}}(\hat{\mu})) \subseteq B(G, o^\mathcal{U}_{\mathcal{F}}(\hat{\lambda}))$ and $B(G, O^\mathcal{U}_{\mathcal{F}}(\hat{\mu})) \subseteq B(G, O^\mathcal{U}_{\mathcal{F}}(\hat{\lambda}))$ ;
        \item Let $\hat{\mu}$ be an infinite number such that $\hat{\lambda} \in o^\mathcal{U}_{\mathcal{F}}(\hat{\mu})$. Then $B(G, O^\mathcal{U}_{\mathcal{F}}(\hat{\lambda})) \subseteq B(G, o^\mathcal{U}_{\mathcal{F}}(\hat{\mu}))$.
        \item Let $\hat{g} \in G^\mathcal{U}$. Then if $l^\mathcal{U}(\hat{g}) \geq \hat\lambda$, $\hat{g} \notin B(G, o^\mathcal{U}_{\mathcal{F}}(\hat{\lambda}))$, and if $\hat{\lambda} \geq l^\mathcal{U}(\hat{g})$, $\hat{g} \in B(G, O^\mathcal{U}_{\mathcal{F}}(\hat{\lambda}))$.
    \end{enumerate}
\end{corollary}

\begin{remark}\label{structureGC}
    If $\Lambda = \cup_{i \in I}\Lambda_i$ where the $\Lambda_i$ are $\mathcal{F}$-stable cuts, $\Lambda$ is a $\mathcal{F}$-stable cut and $B(G, \Lambda) = \cup_{i \in I} B(G,\Lambda_i)$ (where $\cup_{i \in I} B(G,\Lambda_i)$ is a directed union). In particular, for any $\mathcal{F}$-stable cut $\Lambda$ different from $\mathbb{N}$, \Cref{structureoO} gives us $B(G, \Lambda) = \bigcup_{\hat{\lambda} \in \Lambda\setminus\mathbb{N}} B(G, O^\mathcal{U}_{\mathcal{F}}(\hat{\lambda}))$.
\end{remark}

\begin{example}
As in Example \ref{exampleoO}, when we do not specify the suitable hierarchy $\mathcal{F}$, it means that we are looking at the linear functions $\mathcal{F}_{Lin}$. When specification is needed, we will call the associated $B(G, O^\mathcal{U}(\hat{\lambda}))$ and $B(G, o^\mathcal{U}(\hat{\lambda}))$ principal linear hulls.
\end{example}
  
\subsection{Equivalence and domination of hierarchies}

The natural examples of hierarchies that we have developed encode different rates of growth. In this subsection, we introduce natural relations of equivalence and domination on the class of suitable hierarchies, and we study what they entail when it comes to additive cuts and hulls.

\begin{definition} Let $\mathcal{F} = (\rho_s), \mathcal{F'} = (\rho'_s)$ be two suitable hierarchies. We say that $\mathcal{F}$ dominates $\mathcal{F}'$ if for all $s \in \mathbb{N}$ there exists $t \in \mathbb{N}$ such that $\rho'_s(k) \leq \rho_t(k)$ for all $k$ large enough. We say that $\mathcal{F}$ and $\mathcal{F}'$ are equivalent if they dominate each other. We say that $\mathcal{F}$ strictly dominates $\mathcal{F}'$ if $\mathcal{F}$ dominates $\mathcal{F}'$ and they are not equivalent. \end{definition}
Clearly, domination induces an ordering on the set of equivalence classes of suitable hierarchies.

\begin{lemma}
Every suitable hierarchy $\mathcal{F}$ dominates $\mathcal{F}_{Lin}$.
\end{lemma}

\begin{proof}
    Let $\mathcal{F} = (\rho_s)$ be a suitable hierarchy. Then there exists $s \in \mathbb{N}$ such that $\rho_s(k) \geq k$ for $k$ large enough. Let $C \in \mathbb{N}$ ; there exists $N$ such that $C \leq 2^N$. There exists $s'$ such that $\rho_{s'}(k) \geq 2\rho_s(k) \geq 2k$  for $k$ large enough. After iterating $N$ times, we find $t$ such that $\rho_t(k) \geq 2^Nk$ for $k$ large enough.
\end{proof}

\begin{remark}
    $\mathcal{F}_{Comp}$ strictly dominates $\mathcal{F}_{PR}$, which in turn strictly dominates $\mathcal{F}_{Pol}$, which in turn strictly dominates $\mathcal{F}_{Lin}$.
\end{remark}

\begin{proposition}\label{equivandcut}
    Let $\mathcal{F}$ and $\mathcal{F}'$ be two suitable hierarchies, $\mathcal{U}$ an ultrafilter and $\hat{\lambda}$ an infinite number. Then :
    \begin{enumerate}
        \item If $\mathcal{F}'$ dominates $\mathcal{F}$, then any $\mathcal{F}'$-stable cut is a $\mathcal{F}$-stable cut. Moreover, $o^\mathcal{U}_\mathcal{F'}(\hat{\lambda}) \subseteq o^\mathcal{U}_\mathcal{F}(\hat{\lambda})$ and $O^\mathcal{U}_\mathcal{F}(\hat{\lambda}) \subseteq O^\mathcal{U}_\mathcal{F'}(\hat{\lambda})$.
        \item If they are equivalent, their corresponding cuts are the same.  Let $\mathcal{F}'$ be a suitable hierarchy equivalent to $\mathcal{F}$. Then $o^\mathcal{U}_\mathcal{F}(\hat{\lambda}) = o^\mathcal{U}_\mathcal{F'}(\hat{\lambda}) $ and $O^\mathcal{U}_\mathcal{F}(\hat{\lambda}) = O^\mathcal{U}_\mathcal{F'}(\hat{\lambda})$.
        \end{enumerate}
\end{proposition}

\begin{proof}
    First, let $\Lambda$ be a $\mathcal{F}'$-stable cut. Then it is an additive cut ; we will show that it is $\mathcal{F}$-stable. Let $\hat\lambda \in \Lambda$ and $s \in \mathbb{N}$. If $\hat\lambda \in \mathbb{N}$, then $\rho_s(\hat\lambda) \in \mathbb{N}$ too, so we can assume that $\hat{\lambda}$ is an infinite number. Then, there exists $t \in \mathbb{N}$ such that $\rho_s(k) \leq \rho'_t(k)$ for $k$ large enough ; hence $\rho_s(\hat\lambda) \leq \rho'_t(\hat\lambda)$ and $\mathcal{F}'$-stability of $\Lambda$, $\rho_s(\hat\lambda) \in \Lambda$. Then, the inclusions  $o^\mathcal{U}_\mathcal{F'}(\hat{\lambda}) \subseteq o^\mathcal{U}_\mathcal{F}(\hat{\lambda})$ and $O^\mathcal{U}_\mathcal{F}(\hat{\lambda}) \subseteq O^\mathcal{U}_\mathcal{F'}(\hat{\lambda})$ are a direct consequence of \Cref{smallestbiggest}. The second assertion is immediately derived from the first one.
\end{proof}

The following corollary is a direct consequence of the previous proposition.

\begin{corollary}
    Let $\mathcal{F} =(\rho_s)$ be a suitable hierarchy, $\mathcal{U}$ an ultrafilter and $\hat{\lambda}$ an infinite number. Then :
    \begin{enumerate}
        \item If $\mathcal{F}$ and $\mathcal{F}'$ are two equivalent suitable hierarchies, $B(G, O^\mathcal{U}_{\mathcal{F}}(\hat{\lambda})) = B(G, O^\mathcal{U}_{\mathcal{F'}}(\hat{\lambda}))$ and $B(G, o^\mathcal{U}_{\mathcal{F}}(\hat{\lambda})) = B(G, o^\mathcal{U}_{\mathcal{F'}}(\hat{\lambda}))$ ;
        \item If $\mathcal{F}$ dominates $\mathcal{F}'$, $B(G, O^\mathcal{U}_{\mathcal{F'}}(\hat{\lambda})) \subseteq B(G, O^\mathcal{U}_{\mathcal{F}}(\hat{\lambda}))$ and $B(G, o^\mathcal{U}_{\mathcal{F}}(\hat{\lambda})) \subseteq B(G, o^\mathcal{U}_{\mathcal{F'}}(\hat{\lambda}))$.
    \end{enumerate}
\end{corollary}

\end{section}

\begin{section}{Elementary boundedness and bounded solutions}

  Recall that Łoś's theorem states that $G^\mathcal{U}$ is always an elementary extension of $G$. A natural question is whether Łoś's theorem extends to $\mathcal{F}$-hulls : for which $G$ and $\Lambda$ is $B(G, \Lambda)$ elementarily embedded in $G^\mathcal{U}$ ?  If $G$ is such that every $\mathcal{F}$-hull is elementarily embedded in $G^\mathcal{U}$, we say that it is \emph{elementarily $\mathcal{F}$-bounded}. \\

Let $\mathcal{F}$ be a suitable hierarchy, and $\Lambda$ be a $\mathcal{F}$-stable cut. The Tarski-Vaught criterion states that $B(G, \Lambda)$ is elementarily embedded in $G^\mathcal{U}$ if and only if for every first-order formula $\varphi(\mathbf{Y}, \mathbf{W})$, and $\hat{\mathbf{w}} \in B(G, \Lambda)$ such that $G^\mathcal{U} \models \exists \mathbf{Y} \varphi(\mathbf{Y}, \hat{\mathbf{w}})$, we find $\hat{\mathbf{y}} \in B(G, \Lambda)$ such that $G^\mathcal{U} \models \varphi(\hat{\mathbf{y}}, \hat{\mathbf{w}})$. For this to be true, it is enough to find a solution $\hat{\mathbf{y}}$ such that $l^\mathcal{U}(\hat{\mathbf{y}}) \leq \rho_s(l^\mathcal{U}(\hat{\mathbf{w}}))$ for some $s \in \mathbb{N}$, since $\Lambda$ is a $\mathcal{F}$-stable cut ; or equivalently, to the existence of solutions $\mathbf{y}_n \in G$ for $\mathbf{w}_n$ such that $l(\mathbf{y}_n) \leq \rho_s(l(\mathbf{w}_n))$ for $\mathcal{U}$-almost all $n$. Given a formula $\varphi(\mathbf{Y}, \mathbf{W})$, if there exists a $s \in \mathbb{N}$ such that for every parameter $\mathbf{w}$ admitting a solution for $\varphi$, we find a solution bounded by $\rho_s(l(\mathbf{w}))$, we say that $\varphi$ admits \emph{uniformly $\mathcal{F}$-bounded solutions}. The main result of this section proves the equivalence between elementary boundedness and the existence of uniformly $\mathcal{F}$-bounded solutions for all $\varphi$. In particular, whether $G$ is elementarily bounded does not depend on the choice of the ultrafilter. \\

This characterization and the structural results of the previous section allow us to reduce elementary $\mathcal{F}$-boundedness to the elementarity of either $o$- or $O$-principal hulls. We start, in the next subsection, by showing that it is enough to consider $O$-principal $\mathcal{F}$-hulls.
  
\subsection{Elementary boundedness}

\begin{definition}
      Let $\mathcal{F}$ be a suitable hierarchy and $I$ be a closed set of formulas. We say that a group $G$ is \emph{$I$-elementarily $\mathcal{F}$-bounded} for a nonprincipal ultrafilter $\mathcal{U}$ if every $\mathcal{F}$-hull in $G^\mathcal{U}$ is $I$-elementarily embedded in $G^\mathcal{U}$. \\
      If $I$ is the set of all formulas over groups, we simply say that $G$ is \emph{elementarily $\mathcal{F}$-bounded}. If $I$ is the set of positive formulas, we say that it is \emph{positively elementarily $\mathcal{F}$-bounded}.\end{definition}      \begin{example}
        If $\mathcal{F} = \mathcal{F}_{Lin}$, we say that $G$ is $I$-elementarily bounded. If $\mathcal{F} = \mathcal{F}_{Pol}$ (respectively $\mathcal{F}_{PR}, \mathcal{F}_{Comp}$), we say that $G$ is $I$-elementarily polynomially bounded (respectively PR-bounded, computably bounded). \end{example}
\begin{remark}
   Let $\mathcal{F}$ and $\mathcal{F}'$ be two suitable hierarchies, $I$ a closed set of formulas. Proposition \ref{equivandcut} implies that if $\mathcal{F}$ dominates $\mathcal{F}'$, if a group $G$ is $I$-elementarily $\mathcal{F}'$-bounded for an ultrafilter $\mathcal{U}$, it is $I$-elementarily $\mathcal{F}$-bounded for the same ultrafilter $\mathcal{U}$. In particular, for a given $\mathcal{U}$, elementary boundedness implies elementary polynomial boundedness, which in turn implies elementary PR-boundedness, which in turn implies elementary computable boundedness.
\end{remark}
The next proposition shows that if every $O$-principal $\mathcal{F}$-hull is elementarily embedded into $G^\mathcal{U}$, then they form an elementary chain. We then use the Tarski-Vaught theorem on elementary chains and \Cref{structureGC} to show that this implies the elementary $\mathcal{F}$-boundedness of $G$.
\begin{lemma}
\label{BoundedChain}
    Let $\mathcal{F}$ be a suitable hierarchy and $I$ be a closed set of formulas. Then $B(G, O^\mathcal{U}_{\mathcal{F}}(\hat{\lambda})) \preceq_I G^\mathcal{U}$ for every infinite number $\hat\lambda$  if and only if  $B(G, O^\mathcal{U}_{\mathcal{F}}(\hat{\lambda})) \preceq_I B(G, O^\mathcal{U}_{\mathcal{F}}(\hat{\mu}))$ for all infinite numbers $\hat{\lambda} \leq \hat{\mu}$. Similarly, $B(G, o^\mathcal{U}_{\mathcal{F}}(\hat{\lambda})) \preceq_I G^\mathcal{U}$ for every infinite number $\hat\lambda$  if and only if $B(G, o^\mathcal{U}_{\mathcal{F}}(\hat{\lambda})) \preceq_I B(G, o^\mathcal{U}_{\mathcal{F}}(\hat{\mu}))$ for all infinite numbers $\hat{\lambda} \leq \hat{\mu}$.
\end{lemma}

\begin{proof}
We deduce from Remark \ref{ElemInter} that if $B(G, O^\mathcal{U}_{\mathcal{F}}(\hat{\lambda})) \preceq_I G^\mathcal{U}$ (respectively $B(G, o^\mathcal{U}_{\mathcal{F}}(\hat{\lambda})) \preceq_I G^\mathcal{U}$) for every infinite number $\hat\lambda$, any inclusion between two $O$-principal (respectively $o$-principal) $\mathcal{F}$-hulls is an $I$-elementary embedding. We know from Corollary \ref{BCincl}.2 that  $B(G, O^\mathcal{U}_{\mathcal{F}}(\hat{\lambda})) \subseteq B(G, O^\mathcal{U}_{\mathcal{F}}(\hat{\mu}))$ and $B(G, o^\mathcal{U}_{\mathcal{F}}(\hat{\lambda})) \subseteq B(G, o^\mathcal{U}_{\mathcal{F}}(\hat{\mu}))$ for all infinite numbers $\hat{\lambda} \leq \hat{\mu}$.\\

Conversely, if the $O^\mathcal{U}_{\mathcal{F}}$-principal hulls (respectively the $o^\mathcal{U}_{\mathcal{F}}$-principal hulls) form an $I$-elementary chain, they are all $I$-elementarily embedded in their union $G^\mathcal{U}$ which implies that $B(G, O^\mathcal{U}_{\mathcal{F}}(\hat{\lambda})) \preceq_I G^\mathcal{U}$ (respectively $B(G, o^\mathcal{U}_{\mathcal{F}}(\hat{\lambda})) \preceq_I G^\mathcal{U}$) by the Tarski-Vaught theorem.
\end{proof}
    
\begin{proposition}\label{ConvexElem}
    Let $\mathcal{F}$ be a suitable hierarchy and $I$ be a closed set of formulas. Assume that for some nonprincipal ultrafilter $\mathcal{U}$, for every infinite number $\hat\lambda$, $B(G, O^\mathcal{U}_{\mathcal{F}}(\hat{\lambda})) \preceq_I G^\mathcal{U}$. Then $G$ is $I$-elementarily $\mathcal{F}$-bounded for $\mathcal{U}$.
\end{proposition}
\begin{proof}
    If $\Lambda = \mathbb{N}$, $B(G, \Lambda) = G \preceq_I G^\mathcal{U}$ by Łoś's theorem. Otherwise, by Remark \ref{structureGC}, $B(G, \Lambda)$ is a directed union of $B(G, O^\mathcal{U}_{\mathcal{F}}(\hat{\lambda}))$, which form an $I$-elementary chain according to \Cref{BoundedChain}. We conclude by the Tarski-Vaught theorem on elementary chains.
\end{proof}

\subsection{Uniformly bounded solutions}

We fix a finitely generated group $G$ and a finite generating system $S$. We now formally introduce uniformly $\mathcal{F}$-bounded solutions.
\begin{definition}
    Let $\varphi(\mathbf{Y}, \mathbf{W})$ be a first-order formula, $\mathcal{F}$ a suitable hierarchy. We say that $\varphi$ admits uniformly $\mathcal{F}$-bounded solutions in $G$ if there exists $s \in \mathbb{N}$ such that for any $\mathbf{w} \in G$ satisfying $ \exists \mathbf{Y}  \varphi(\mathbf{Y}, \mathbf{w})$ in $G$, there exists $\mathbf{y} \in G$ with $l(\mathbf{y}) \leq \rho_s(l(\mathbf{w}))$ and $G \models \varphi(\mathbf{y}, \mathbf{w})$.
\end{definition}
When considering formulas with alternating quantifiers, this is similar to asking the successive solutions $\mathbf{y}_1, \dots, \mathbf{y}_n$ to be uniformly bounded by the parameter $\mathbf{w}$. Hence we introduce the corresponding notion of $\mathcal{F}$-bounded system of Skolem functions. We refer to \cite{marker2002model} for a general reference on Skolem functions. 
\begin{definition}
    Let $\mathcal{F}$ be a suitable hierarchy. We say that a first-order formula $\varphi(\mathbf{W}) = \forall \mathbf{X}_1 \exists \mathbf{Y}_1 \dots \forall \mathbf{X}_n \exists \mathbf{Y}_n \Sigma(\mathbf{X}_1, \mathbf{Y}_1,  \dots, \mathbf{X}_n, \mathbf{Y}_n, \mathbf{W})$ admits a $\mathcal{F}$-bounded system of Skolem functions in $G$ if there exists $s \in \mathbb{N}$ and a system of Skolem functions $\mathbf{Sk}$ such that for all $\mathbf{w} \in G$, $l(Sk_i(\mathbf{x}_1, \dots, \mathbf{x}_i, \mathbf{w})) \leq \rho_s(l(\mathbf{x}_1, \dots, \mathbf{x}_i, \mathbf{w}))$ for all $\mathbf{x}_1, \dots, \mathbf{x}_n \in G$ and $i \leq n$.
\end{definition}
We prove that these two notions are equivalent when we look at a closed set of formulas $I$.

\begin{proposition}
    \label{4-5eq}
    Let $I$ be a closed set of formulas. Then every formula $\varphi \in I^\pm$ admits a $\mathcal{F}$-bounded system of Skolem functions in $G$ if and only if every formula $\varphi(\mathbf{Y}, \mathbf{W})$ such that $\exists \mathbf{Y} \varphi(\mathbf{Y}, \mathbf{W}) \in I^\pm$ admits uniformly $\mathcal{F}$-bounded solutions in $G$.
\end{proposition}

\begin{proof}
To prove the reciprocal implication, we will first prove the following lemma.
   
\begin{lemma}
    Let  $\varphi(\mathbf{W}) = \forall \mathbf{X}_1 \exists \mathbf{Y}_1 \dots \forall \mathbf{X}_n \exists \mathbf{Y}_n \Sigma(\mathbf{X}_1, \mathbf{Y}_1,  \dots, \mathbf{X}_n, \mathbf{Y}_n, \mathbf{W})$ be a first-order formula, and let $\mathcal{F}$ be a suitable hierarchy. Then, if every truncation $\varphi_{2i}$ for $1 \leq i \leq n$ admits uniformly $\mathcal{F}$-bounded solutions in $G$, $\varphi$ admits a $\mathcal{F}$-bounded system of Skolem functions in $G$.
\end{lemma}

\begin{proof}
    Assume that every truncation $\varphi_{2i}$ for $1 \leq i \leq n$ admits uniformly $\mathcal{F}$-bounded solutions in $G$. Take $\mathbf{w}$ a parameter such that $G \models \varphi(\mathbf{w})$ and $\mathbf{x}_1 \in G$. Then $G \models \exists \mathbf{Y}_1 \varphi_2(\mathbf{x}_1, \mathbf{Y}_1,\mathbf{w})$ so there exists $\mathbf{y}_1 \in G$ such that $G \models \varphi_2(\mathbf{x}_1, \mathbf{y}_1, \mathbf{w})$ and $l(\mathbf{y}_1) \leq \rho_{s_1}(l(\mathbf{x}_1, \mathbf{w}))$ for some $s_1 \in \mathbb{N}$ independent of $\mathbf{w}, \mathbf{x}_1$. We choose such a $\mathbf{y}_1$ and we define $Sk_1(\mathbf{x}_1, \mathbf{w}) = \mathbf{y}_1$. \\
    
    We can now take $\mathbf{w'} = (\mathbf{x}_1, \mathbf{y}_1, \mathbf{w})$ and iterate on $\varphi_2$ which gives us $\mathbf{y}_2$ and an index $s$ such that $G \models \varphi_4(\mathbf{x}_2, \mathbf{y}_2, \mathbf{w}')$ and $l(\mathbf{y}_2) \leq \rho_{s}(l(\mathbf{x}_1, \mathbf{y}_1, \mathbf{x}_2, \mathbf{w})) $. Since $l(\mathbf{y}_1) \leq \rho_{s_1}(l(\mathbf{x}_1, \mathbf{w}))$ and $\mathcal{F}$ is suitable, we find $s_2$ such that $l(\mathbf{y}_2) \leq \rho_{s_2}(l(\mathbf{x}_1, \mathbf{x}_2, \mathbf{w}))$, and we define $Sk_2(\mathbf{x}_1, \mathbf{x}_2, \mathbf{w}) = \mathbf{y}_2$. \\
    
    We iterate until we have defined $Sk_1, \dots, Sk_n$, and we take $s = \max \{ s_1, \dots, s_n \}$. We have defined a system of Skolem functions $\mathbf{Sk}$ such that $l(Sk_i(\mathbf{x}_1, \dots, \mathbf{x}_i, \mathbf{w})) \leq \rho_s(l(\mathbf{x}_1, \dots, \mathbf{x}_i, \mathbf{w}))$ for all $i \leq n$ ; hence $\varphi$ admits a $\mathcal{F}$-bounded system of Skolem functions in $G$.
\end{proof}
 Suppose now that every formula $\exists \mathbf{Y} \varphi(\mathbf{Y}, \mathbf{W}) \in I^\pm$ admits uniformly $\mathcal{F}$-bounded solutions in $G$. We apply the lemma and since $I$ is closed, we obtain that every formula $\varphi \in I^\pm$ admits a $\mathcal{F}$-bounded system of Skolem functions in $G$. \\

    Conversely, suppose that every formula $\varphi \in I^\pm$ admits a $\mathcal{F}$-bounded system of Skolem functions in $G$, and let $\exists \mathbf{Y} \varphi(\mathbf{Y}, \mathbf{W}) \in I^\pm$. Then there exists a Skolem function $Sk_1$ and $s \in \mathbb{N}$ such that, for any $\mathbf{w} \in G$ satisfying $\exists \mathbf{Y} \varphi(\mathbf{Y}, \mathbf{w})$, $G \models \varphi(Sk_1(\mathbf{w}), \mathbf{w})$ and  $l(Sk_1(\mathbf{w})) \leq \rho_s(l(\mathbf{w}))$. This implies that $\varphi$ admits uniformly $\mathcal{F}$-bounded solutions in $G$.
\end{proof}

We now prove the following characterization, which is the main result of this section.

\begin{proposition}
\label{ElemBoundChar}
    Let $\mathcal{U}$ be a nonprincipal ultrafilter. Let $I$ be a closed set of formulas and $\mathcal{F}$ be a suitable hierarchy. The following five assertions are equivalent : 
    \begin{enumerate}
        \item $G$ is $I$-elementarily $\mathcal{F}$-bounded for $\mathcal{U}$ ;
        \item for all infinite numbers $\hat{\lambda}$,  $B(G, O^\mathcal{U}_{\mathcal{F}}(\hat{\lambda})) \preceq_I G^\mathcal{U}$ ;
        \item for all infinite numbers $\hat{\lambda}$, $B(G, o^\mathcal{U}_{\mathcal{F}}(\hat{\lambda})) \preceq_I G^\mathcal{U}$ ;
        \item all formulas $\varphi(\mathbf{Y}, \mathbf{W})$ such that $\exists \mathbf{Y} \varphi(\mathbf{Y}, \mathbf{W}) \in I^{\pm}$ admit uniformly $\mathcal{F}$-bounded solutions in $G$ ;
        \item all formulas $\varphi(\mathbf{W})\in I^\pm$ admit a $\mathcal{F}$-bounded system of Skolem functions in $G$. \end{enumerate}
    Whether $G$ satisfies these assertions does not depend on the choice of the ultrafilter.
\end{proposition}

\begin{proof} We have already proved in \Cref{ConvexElem} that Assertions 1 and 2 are equivalent, and in \Cref{4-5eq} that Assertions 4 and 5 are equivalent. Furthermore, by definition Assertion 1 implies Assertion 3 (since the $o$-principal $\mathcal{F}$ cuts are $\mathcal{F}$-stable cuts). \\

Suppose that Assertion 4 holds. We will prove Assertion 1 using the Tarski-Vaught test. Let $\Lambda$ be a $\mathcal{F}$-stable cut, $\varphi(\mathbf{Y},\mathbf{W}) $ a formula in $I^\pm$ and $\hat{\mathbf{w}} \in B(G, \Lambda)$ such that $G^\mathcal{U} \models \exists \mathbf{Y} \varphi(\mathbf{Y},\hat{\mathbf{w}})$. By Łoś's theorem, $G \models \exists \mathbf{Y} \varphi(\mathbf{Y}, \mathbf{w}_n)$ for $\mathcal{U}$-almost all $n$.  By assumption, we can find $\mathbf{y}_{n} \in G$ such that $G \models \varphi(\mathbf{y}_{n},\mathbf{w}_n)$ for $\mathcal{U}$-almost all $n$ and $l(\mathbf{y}_{n}) \leq \rho_s(l(\mathbf{w}_{n}))$ for some $s$. Since $\hat{\mathbf{w}} \in B(G, \Lambda)$, if we let $\hat{\mathbf{y}} = (\mathbf{y}_n)_{n \in \mathbb{N}}$, we also have $\hat{\mathbf{y}} \in B(G, \Lambda)$ by $\mathcal{F}$-stability and downward closure of $\Lambda$, and $G^\mathcal{U} \models \varphi(\hat{\mathbf{y}}, \hat{\mathbf{w}})$. We conclude by the Tarski-Vaught test. \\

Conversely, suppose that Assertion 4 does not hold. We will prove that Assertion 3 does not hold either by the Tarski-Vaught test. There exists a formula $\exists \mathbf{Y}\varphi(\mathbf{Y}, \mathbf{W}) \in I^\pm$ such that for all $m \in \mathbb{N}$ we can find $\mathbf{w}_m \in G$ with $G \models \exists \mathbf{Y} \varphi(\mathbf{Y}, \mathbf{w}_m)$ yet if $\mathbf{y} \in G$ is such that $G \models \varphi(\mathbf{y}, \mathbf{w}_m)$ then we have $l(\mathbf{y}) \geq \rho_m(l(\mathbf{w}_m))$. Then, if we define $\hat{\mathbf{w}} = (\mathbf{w}_k)_{k \in \mathbb{N}} \in G^\mathcal{U}$, and we take $\hat{\lambda} = \rho_{diag}(l^\mathcal{U}(\hat{\mathbf{w}})) $, we have $l^\mathcal{U}(\hat{\mathbf{w}}) \in o^\mathcal{U}_{\mathcal{F}} (\hat{\lambda})$ by \Cref{propdiag} yet for all $\hat{\mathbf{y}}$ such that $G^\mathcal{U} \models \varphi( \hat{\mathbf{y}}, \hat{\mathbf{w}})$, $l(\mathbf{y}_m) \geq \rho_m(l(\mathbf{w}_m))$ for $\mathcal{U}$-almost all $m$ therefore $\hat{\mathbf{y}} \notin B(G, o^\mathcal{U}_{\mathcal{F}} (\hat{\lambda}))$ by Proposition \ref{oOproperties}.3. But since $G \models \exists \mathbf{Y} \varphi(\mathbf{Y}, \mathbf{w}_m)$ for all $m$, $G^\mathcal{U} \models \exists \mathbf{Y} \varphi(\mathbf{Y}, \hat{\mathbf{w}})$. Hence $G^\mathcal{U} $ is not an $I$-elementary extension of $B(G,o^\mathcal{U}_{\mathcal{F}} (\hat{\lambda}))$ by the Tarski-Vaught test. 
\end{proof}
\begin{example}
    If a group $G$ is elementarily bounded, it means that for every formula $\varphi(\mathbf{Y}, \mathbf{W})$, we can always bound the length of the solutions $\mathbf{y}$ by a linear function of the length of the parameters $\mathbf{w}$. Similarly, if it is elementarily polynomially bounded (respectively PR-bounded, computably bounded), it means that we can always bound the length of the solutions $\mathbf{y}$ by a polynomial function (respectively a primitive recursive function, a computable function) in the length of the parameters.
\end{example}
Given a group $G$, we say that a formula $\varphi(\mathbf{W})$ is decidable in $G$ if there exists an algorithm which, given a tuple $\mathbf{w} \in G$, outputs the truth value of $\varphi(\mathbf{w})$. The formulation in terms of uniformly bounded solutions shows that computable elementary boundedness implies decidability of any first-order formula in any finitely generated group $G$ with solvable word problem. 
\begin{proposition}
\label{deciding formulas}
    Let $G$ be a finitely generated group with solvable word problem. Assume that $G$ is $I$-elementarily $\mathcal{F}_{Comp}$-bounded. Then any first-order formula $\varphi( \mathbf{W})\in I^\pm$ is decidable in $G$.
\end{proposition}
\begin{proof}
    For a first-order formula $\Sigma(\mathbf{W}) \in I^\pm$, where $\Sigma$ is quantifier-free, this is true since $G$ has solvable word problem. We then prove the proposition by induction on the complexity of formulas, using elementary $\mathcal{F}_{Comp}$-boundedness. Assume that a formula $\varphi(\mathbf{Y}, \mathbf{W}) \in I^{\pm}$ and its negation $\lnot \varphi(\mathbf{Y}, \mathbf{W}) \in I^{\pm}$ are decidable. Then it remains true for $\exists \mathbf{Y} \varphi(\mathbf{Y}, \mathbf{W})$ by elementary $\mathcal{F}_{Comp}$-boundedness : for a given $\mathbf{w} \in G$, if $G \models \exists \mathbf{Y} \varphi(\mathbf{Y}, \mathbf{w})$ then there exists a solution $\mathbf{y}_0 \in G$ and a computable function $\rho$ such that $l(\mathbf{y}_0) \leq \rho (l(\mathbf{w}))$ ; hence we only need to check whether $\varphi(\mathbf{y}, \mathbf{w})$ holds in $G$ for $\mathbf{y}$ in the Cayley ball of radius $\rho (l(\mathbf{w}))$. It also remains true for $\forall \mathbf{Y} \varphi(\mathbf{Y}, \mathbf{W})$ : to evaluate its truth value, it is enough to evaluate the truth value of its negation $\exists \mathbf{Y} \lnot \varphi(\mathbf{Y}, \mathbf{W})$, and we conclude by the same argument. Hence by induction every formula is decidable.
\end{proof}
Note that this proposition does not imply that the theory is decidable, because we do not necessarily have an algorithm which to any formula $\varphi(\mathbf{W})$ associates the computable function $\rho$ bounding the length of its solutions. \\

At the beginning of Section 3, we announced that we needed to study specific classes of additive cuts to obtain elementary extensions for any finitely generated group $G$. We now prove that indeed, for every group $G$, there exists a suitable hierarchy $\mathcal{F}$ such that $G$ is elementarily $\mathcal{F}$-bounded.
\begin{proposition}
    For every finitely generated group $G$, there exists a suitable hierarchy $\mathcal{F}$ such that $G$ is elementarily $\mathcal{F}$-bounded. Furthermore, the set of all equivalence classes of suitable hierarchies $[\mathcal{F}]$ such that $G$ is elementarily $\mathcal{F}$-bounded admits a least element for domination.
\end{proposition}
\begin{proof}
Define $B(k)$ the ball of radius $k$ in the Cayley graph of $G$. Take an enumeration $(\varphi_n)_{n \in \mathbb{N}}$ of first-order prenex form formulas $\varphi(\mathbf{Y},\mathbf{W})$. We define $h_n(k) = \max_{\mathbf{w} \in B(k)} \min (\{l(\mathbf{y}) \mid G \models \varphi_n(\mathbf{y}, \mathbf{w})\})$ (we define the min to be $0$ when there exists no such $\mathbf{y}$). Then by \Cref{hierfunceq}, there exists a hierarchy $\mathcal{F}=(\rho_s)_{s \in \mathbb{N}}$ such that any additive cut $\Lambda$ is stable under the $h_n$ if and only if it is stable under $\mathcal{F}$. \\

We show that this implies that, for every $i \in \mathbb{N}$, there exists $s \in \mathbb{N}$ such that $h_i(k) \leq \rho_s(k)$ for $k$ large enough. Suppose that this is not true ; then there exists $i \in \mathbb{N}$ and a nondecreasing sequence $k_s$ such that $h_i(k_s) > \rho_s(k_s)$ for all $s \in \mathbb{N}$. Then $h_i(\hat{k}) \geq \rho_{diag}(\hat{k})$ hence $h_i(\hat{k}) \notin  O^\mathcal{U}_\mathcal{F}(\hat{k}) $ by \Cref{propdiag} which is a contradiction. Then there are only finitely many $k$ such that $h_i(k) >\rho_s(k)$ ; but $\rho_t(k)$ goes to infinity when $t$ goes to infinity, so we can find a $t$ such that $h_i(k) \leq \rho_t(k)$ for all $k$. Using Assertion 4 of \Cref{ElemBoundChar}, this is enough to prove that $G$ is elementarily $\mathcal{F}$-bounded.\\

To prove the second assertion, consider $\mathcal{F}'=(\rho'_s)_{s \in \mathbb{N}}$ a suitable hierarchy such that $G$ is elementarily $\mathcal{F}'$-bounded. Then, for every $n \in \mathbb{N}$, there exists $s \in \mathbb{N}$ such that $h_n(k) \leq \rho'_s(k)$ for all $k$. This proves that every additive cut $\Lambda$  $\mathcal{F}'$-stable is stable under the $h_n$ by downward closure, hence it is stable under $\mathcal{F}$. The same argument implies that $\mathcal{F}'$ dominates $\mathcal{F}$. 
\end{proof}
We can now associate to every finitely generated group $G$ the least equivalence class $[\mathcal{F}_G]$ such that $G$ is elementarily $\mathcal{F}_G$-bounded. The following question is natural :

\begin{question}
    Does there exist an equivalence class of suitable hierarchies $[\mathcal{F}]$ such that $[\mathcal{F}] \neq [\mathcal{F}_G]$ for all finitely generated groups $G$ ?
\end{question}

\subsection{Weakenings of elementary boundedness}

Recall that by Remark \ref{ElemInter}, for every suitable hierarchy $\mathcal{F}$ and $\mathcal{F}$-stable cut $\Lambda$, $B(G, \Lambda)\preceq G^\mathcal{U} \implies G \preceq B(G,\Lambda)$. Hence if we try to obtain an analogue of Proposition \ref{ElemBoundChar} for the weaker condition $G \preceq B(G, \Lambda)$, it is natural to define a weaker notion of bounded Skolem functions in this context. When studying whether a particular $\varphi(\mathbf{w})$ is satisfied in $G$ if and only if it is satisfied in $B(G, \Lambda)$, the parameter $\mathbf{w}$ is now directly fixed in $G$ instead of belonging to $B(G, \Lambda)$. Therefore, we do not bound by the length of $\mathbf{w}$, and we allow $s$ to depend on $\mathbf{w}$. 

\begin{definition}
    Let $\mathcal{F}$ be a suitable hierarchy. We say that a first-order formula $\varphi(\mathbf{W}) = \forall \mathbf{X}_1 \exists \mathbf{Y}_1 \dots \forall \mathbf{X}_n \exists \mathbf{Y}_n \Sigma(\mathbf{X}_1, \mathbf{Y}_1,  \dots, \mathbf{X}_n, \mathbf{Y}_n, \mathbf{W})$ admits a weakly $\mathcal{F}$-bounded system of Skolem functions in $G$ if there exists a system of Skolem functions $\mathbf{Sk}$ such that for all $\mathbf{w} \in G$, there exists $s \in \mathbb{N}$ such that $l(Sk_i(\mathbf{x}_1, \dots, \mathbf{x}_i, \mathbf{w})) \leq \rho_s(l(\mathbf{x}_1, \dots, \mathbf{x}_i))$ for all $\mathbf{x}_1, \dots, \mathbf{x}_n \in G$ and $i \leq n$.
\end{definition}

However, we cannot apply the Tarski-Vaught test in the same way and the proof of \Cref{ElemBoundChar} fails to extend. Instead, we can obtain the following implications : 

\begin{proposition}
\label{WeakElemBounded}
   Let $\mathcal{F}$ be a suitable hierarchy, $I$ a closed set of formulas, and $\mathcal{U}$ a nonprincipal ultrafilter. Consider the following assertions : 
   \begin{enumerate}
    \item all formulas $\varphi(\mathbf{W})\in I^\pm$ admit a weakly $\mathcal{F}$-bounded system of Skolem functions in $G$ ; 
    \item for all infinite numbers $\hat{\lambda}$, $G \preceq_I B(G, o^\mathcal{U}_{\mathcal{F}}(\hat{\lambda}))$  ;
    \item all $\forall \exists$-formulas $\varphi(\mathbf{W})\in I^\pm$ admit a weakly $\mathcal{F}$-bounded system of Skolem functions in $G$. 
\end{enumerate}
Then 1. implies 2. and 2. implies 3. Furthermore, these implications also hold for $B(G, O^\mathcal{U}_{\mathcal{F}}(\hat{\lambda}))$ instead of $B(G, o^\mathcal{U}_{\mathcal{F}}(\hat{\lambda}))$.
    
\end{proposition}

\begin{proof}
    We first prove that Assertion 1 implies Assertion 2. Assume that Assertion 1 is true. Let $\hat{\lambda}$ be an infinite number. Let $\varphi(\mathbf{W})$ be a formula of complexity $n$ in $I^\pm$ and $\mathbf{w}\in G$ such that $G \models \varphi(\mathbf{w})$. Then there exists $s \in \mathbb{N}$ and a system of Skolem functions $\mathbf{Sk}$ such that $l(Sk_i(\mathbf{x}_1, \dots, \mathbf{x}_i, \mathbf{w})) \leq \rho_s(l(\mathbf{x}_1, \dots, \mathbf{x}_i))$ for all $\mathbf{x}_1, \dots, \mathbf{x}_i \in G$ and $i \leq n$. \\
    
        Let $\hat{\mathbf{x}}_1, \dots, \hat{\mathbf{x}}_n \in B(G, o_{\mathcal{F}}^\mathcal{U}(\hat{\lambda}))$. Since the Skolem function is defined on $G$, it extends to $G^\mathcal{U}$ and is therefore defined on $\hat{\mathbf{x}}_1, \dots, \hat{\mathbf{x}}_n \in B(G, o_{\mathcal{F}}^\mathcal{U}(\hat{\lambda}))$. Since $l^\mathcal{U}(Sk_i(\hat{\mathbf{x}}_1, \dots, \hat{\mathbf{x}}_i, \mathbf{w})) \leq \rho_s(l^\mathcal{U}(\hat{\mathbf{x}}_1, \dots, \hat{\mathbf{x}}_i))$ for all $i$, $Sk_i(\hat{\mathbf{x}}_1, \dots, \hat{\mathbf{x}}_i, \mathbf{w}) \in B(G, o_\mathcal{F}^\mathcal{U}(\hat{\lambda}))$ for all $i$. But by definition of the Skolem functions, $G \models \Sigma(\mathbf{x}_{1,k}, Sk_1(\mathbf{x}_{1,k}, \mathbf{w}), \dots, \mathbf{x}_{n,k}, Sk_n(\mathbf{x}_{1,k}, \dots, \mathbf{x}_{n,k}, \mathbf{w}), \mathbf{w})$ for $\mathcal{U}$-almost all $k$, hence $B(G, o_\mathcal{F}^\mathcal{U}(\hat{\lambda})) \models \Sigma(\hat{\mathbf{x}}_1, Sk_1(\hat{\mathbf{x}_1}, \mathbf{w}), \dots, \hat{\mathbf{x}}_n, Sk_n(\hat{\mathbf{x}_1}, \dots, \hat{\mathbf{x}}_n, \mathbf{w}), \mathbf{w})$. Since this is true for all $\hat{\mathbf{x}}_1, \dots, \hat{\mathbf{x}}_n \in B(G, o_\mathcal{F}^\mathcal{U}(\hat{\lambda}))$, we have proved that $B(G, o_\mathcal{F}^\mathcal{U}(\hat{\lambda})) \models \varphi(\mathbf{w})$. \\

    Let's now prove that Assertion 2 implies Assertion 3 by contradiction. Assume that Assertion 3 is false, giving us a quantifier-free formula $\Sigma(\mathbf{X},\mathbf{Y},Z)$ and an element $\mathbf{w}$ such that $G \models \forall \mathbf{X} \exists \mathbf{Y} \Sigma(\mathbf{X},\mathbf{Y},\mathbf{w})$, but for all $k \in \mathbb{N}$ there is a $\mathbf{x}_k$ such that for all $\mathbf{y} \in G$ if $\Sigma(\mathbf{x}_k, \mathbf{y}, \mathbf{w})$ holds then $l(\mathbf{y}) > \rho_k( l(\mathbf{x}_k))$. Then if we write $\hat{\mathbf{x}}=(\mathbf{x}_k)_{k \in \mathbb{N}} \in G^\mathcal{U}$ and $\hat{\lambda} = \rho_{diag}(l^{\mathcal{U}}(\hat{\mathbf{x}}))$, the element $\hat{\mathbf{x}}$ is in $B(G, o^\mathcal{U}_{\mathcal{F}}(\hat{\lambda}))$ but if $G^\mathcal{U} \models \Sigma(\hat{\mathbf{x}}, \hat{\mathbf{y}}, \mathbf{w})$, $l^\mathcal{U}(\hat{\mathbf{y}}) \geq \hat{\lambda}$ and $\hat{\mathbf{y}} \notin B(G, o^\mathcal{U}_{\mathcal{F}}(\hat{\lambda}))$. Therefore $B(G, o^\mathcal{U}_{\mathcal{F}}(\hat{\lambda}))$ does not satisfy $\forall \mathbf{X} \exists \mathbf{Y} \Sigma(\mathbf{X},\mathbf{Y},\mathbf{w})$, and it is not an $I$-elementary extension of $G$. \\

    The exact same reasoning holds for $B(G, O^\mathcal{U}_{\mathcal{F}}(\hat{\lambda}))$ (by taking $\hat{\lambda} = l^\mathcal{U}(\hat{\mathbf{x}})$ in the second implication). 
\end{proof}

Since we do not have an equivalent statement on the group $G$ for \Cref{ElemBoundChar}, we do not know a priori whether this property depends on the ultrafilter $\mathcal{U}$ or not. However, this is enough to obtain an equivalence in the case of $\forall \exists$ formulas.

\begin{corollary}
    Let $\mathcal{U}$ be a nonprincipal ultrafilter, and let $I$ be the set of all $\forall \exists$-formulas. Then the four following statements are equivalent : \\
    \begin{enumerate}
    \item For all $\mathcal{F}$-stable cuts $\Lambda$, $B(G, \Lambda)$ is an $I$-elementary extension of $G$ ;
    \item For all infinite numbers $\hat{\lambda}$, $B(G, O^\mathcal{U}_{\mathcal{F}}(\hat{\lambda}))$ is an $I$-elementary extension of $G$ ;
    \item For all infinite numbers $\hat{\lambda}$ , $B(G, o^\mathcal{U}_{\mathcal{F}}(\hat{\lambda}))$ is an $I$-elementary extension of $G$ ;
    \item All two-quantifiers formula $\varphi \in I^\pm$ admit a weakly $\mathcal{F}$-bounded system of Skolem functions. \\
    \end{enumerate}
\end{corollary}

Note that, since $G \preceq G^\mathcal{U}$, existential closedness always holds :

\begin{proposition}
A group $G$ is always existentially closed in its  $\mathcal{F}$-hulls.
\end{proposition}

\begin{proof}
    Let $\varphi(\mathbf{X}, \mathbf{Y})$ a quantifier-free formula, $\Lambda$ a $\mathcal{F}$-stable cut. Then given a tuple $\mathbf{x} \in G$ such that $B(G, \Lambda) \models \exists \mathbf{Y}, \varphi(\mathbf{x}, \mathbf{Y})$, if we take $\hat{\mathbf{y}} \in B(G, \Lambda)$ such that $B(G,\Lambda) \models \varphi(\mathbf{x}, \hat{\mathbf{y}})$ then for $\mathcal{U}$-almost all $i$, $G \models \varphi (\mathbf{x}, \mathbf{y}_i)$, hence $G \models \exists \mathbf{Y}, \varphi(\mathbf{x}, \mathbf{Y})$.
\end{proof}

It is easy to adapt Proposition \ref{WeakElemBounded} for elementary equivalence instead of elementary embeddings. We simply need to restrict ourselves to parameter-free formulas.

\begin{proposition}
    \label{WeakThBounded}
    Let $\mathcal{F}$ be a suitable hierarchy, $I$ a closed set of formulas, and $\mathcal{U}$ a nonprincipal ultrafilter. Define the following assertions : 
   \begin{enumerate}
    \item All parameter-free formulas $\varphi \in I^\pm$  admit a weakly $\mathcal{F}$-bounded system of Skolem functions ; 
    \item  For all infinite numbers $\hat{\lambda}$, $Th(G) \cap I^{\pm}= Th(B(G, o^\mathcal{U}_\mathcal{F}(\hat\lambda))) \cap I^\pm$ ;
    \item All parameter-free $\forall \exists$ -formulas $\varphi \in I^\pm$  admit a weakly $\mathcal{F}$-bounded system of Skolem functions. \\
\end{enumerate}
Then 1. implies 2. and 2. implies 3. Furthermore, these implications also hold for $B(G, O^\mathcal{U}_{\mathcal{F}}(\hat{\lambda}))$ instead of $B(G, o^\mathcal{U}_{\mathcal{F}}(\hat{\lambda}))$.
\end{proposition}
The proof is the same as Proposition \ref{WeakElemBounded}. The following question asks whether \Cref{ElemBoundChar} does in fact hold in the contexts of these two propositions.

\begin{question}
    Are Assertions 1 and 2 of \Cref{WeakElemBounded} (respectively \Cref{WeakThBounded}) equivalent ?
\end{question}

\subsection{The case of $\mathbb{Z}^n$}

In this subsection, we directly prove that $\mathbb{Z}^n$ is elementarily bounded using \Cref{ElemBoundChar}. Indeed, the first-order theory of $\mathbb{Z}^n$ is well understood, hence it is a natural first case study for the notion of elementary boundedness. In particular, there exists a standard result of quantifier elimination in this context from the work of Szmielew \cite{Szmielew1955}, allowing us to reduce the search of uniformly bounded solutions to equations and congruences. We refer to \cite{Hodges1993} for a more modern treatment.

\begin{proposition}
    Every first-order formula $\psi(\mathbf{Y}, \mathbf{W})$ is equivalent in $\mathbb{Z}^n$ to a Boolean combination of equations $A\mathbf{Y} + B\mathbf{W} = 0$ and congruence conditions $A\mathbf{Y} + B\mathbf{W} \equiv 0 \pmod{m}$.
\end{proposition}

This proposition allows us to easily prove the elementary boundedness of these groups. For a given $n$, we denote by $l$ the word length for the canonical basis of $\mathbb{Z}^n$.

\begin{proposition}
  \label{Zelembounded}
    For all $n \in \mathbb{N} \setminus \{0\}$, $\mathbb{Z}^n$ is elementarily bounded.
\end{proposition}

\begin{proof}
We fix an integer $n \geq 1$. We will prove that any first-order formula $\psi$ admits uniformly bounded solutions in $\mathbb{Z}^n$, and conclude by \Cref{ElemBoundChar}. We put $\psi$ in disjunctive normal form $\psi(\mathbf{Y}, \mathbf{W}) = \bigvee_{k=1}^p\psi_k(\mathbf{Y}, \mathbf{W})$. Then, it is enough to prove that each $\psi_k$ admits uniformly bounded solutions, and we take the maximum of their bounds for the bound of $\psi$ ; hence we will simply show the existence of uniformly bounded solutions for disjunction-free formulas. We first prove the following lemma which gives a general form for the set of solutions for positive formulas, by applying Smith's normal form.
\begin{lemma}
        Let $\psi(\mathbf{Y}, \mathbf{W})$ be a positive system of equations and congruence conditions. There exists a constant $N \in \mathbb{N}$ and subgroup $H$ of $(\mathbb{Z}^n)^r$ (where $r$ is the arity of $\mathbf{Y}$) such that, for all $\mathbf{w}$ satisfying $\exists \mathbf{Y} \psi(\mathbf{Y}, \mathbf{w})$, there exists $\mathbf{y}_0$ such that the set of $\mathbf{y} \in \mathbb{Z}^n$ satisfying $\psi(\mathbf{y}, \mathbf{w})$ is $\mathbf{y}_0 + H$, and $l(\mathbf{y}_0) \leq N l(\mathbf{w})$.\end{lemma}
\begin{proof}
    We consider $\psi(\mathbf{Y}, \mathbf{W}) = \bigwedge_{i=1}^l (A_i\mathbf{Y} + B_i\mathbf{W} = 0) \land \bigwedge_{j=1}^{l'} (A'_j\mathbf{Y} + B'_j\mathbf{W} \equiv 0 \pmod{m_j})$. Note that the $A_i, B_i, A'_j, B'_j$ are row vectors and we interpret $\mathbf{Y}, \mathbf{W}$ as column vectors. Then, we can interpret the first conjunction as a matrix equation $\tilde{A} \mathbf{Y} + \tilde{B} \mathbf{W} = 0$. Furthermore, for a given $j$, $A'_j\mathbf{Y} + B'_j\mathbf{W} \equiv 0 \pmod{m_j}$ if and only if there exists $\mathbf{z}_j \in \mathbb{Z}^n$ such that $A'_j\mathbf{Y} + B'_j\mathbf{W} = \mathbf{z}_jm_j$ ; hence we can reformulate the second conjunction as an existential matrix formula, $\exists \mathbf{Z} \space A' \mathbf{Y} + B' \mathbf{W} = D' \mathbf{Z} $ where $D' = \text{diag}(m_1, \dots, m_{l'})$. Hence, if $A$ (respectively $B$) is the matrix built by stacking $\tilde{A}$ and $A'$ (respectively $\tilde{B}$ and $B'$) vertically, and $D $ is built by stacking a zero matrix and $D'$, $\psi(\mathbf{Y}, \mathbf{W})$ is equivalent to the matrix formula $\exists \mathbf{Z} \space A \mathbf{Y} + B \mathbf{W} = D \mathbf{Z} $. \\

    We write $M = (-A \mid D)$ and $\mathbf{Y}' = (\mathbf{Y}, \mathbf{Z})$ ; then $ A \mathbf{Y} + B \mathbf{W} = D \mathbf{Z}$ is the same as $M\mathbf{Y'} = B \mathbf{W}$. We use Smith's normal form on $M$, which gives us $M = V_1SV_2$ with $V_1, V_2$ unimodular and $S$ diagonal. Hence $SV_2\mathbf{Y'} = (V_1^{-1}B) \mathbf{W}$. Now let $\mathbf{w} \in \mathbb{Z}^n$ such that $\mathbb{Z}^n \models \exists \mathbf{Y} \psi(\mathbf{Y}, \mathbf{w})$. Then, there exists some $\mathbf{y}'_0$ satisfying $SV_2\mathbf{y}'_0 = (V_1^{-1}B) \mathbf{w}$ and a bound $N$ which only depends on the coefficients of $S, V_1, V_2$ and $B$ such that $\max_i l(y'_{0,i}) \leq N \max_i l(w_i)$. In particular, $\max_i l(y_{0,i}) \leq N \max_i l(w_i)$. Once we have one solution $\mathbf{y'}_0$ to $M\mathbf{Y'} = B \mathbf{W}$, the set of solutions $\mathbf{y'}$ to $M\mathbf{Y'} = B \mathbf{W}$ is $\{\mathbf{y'}_0 + \mathbf{y}' \in \mathbb{Z}^n \mid M\mathbf{y}' = 0 \}$. In particular, the set of $\mathbf{y}$ such that $\exists \mathbf{Z} \space A \mathbf{y} + B \mathbf{w} = D \mathbf{Z}$ has the form $\mathbf{y}_0 + H$ where $H = \{\mathbf{y} \mid \exists \mathbf{z}, A \mathbf{y} = D\mathbf{z} \}$ is a subgroup of $(\mathbb{Z}^n)^r$ independent of $\mathbf{w}$. 
\end{proof}

We now let $\psi(\mathbf{Y}, \mathbf{W}) = \psi_+(\mathbf{Y}, \mathbf{W}) \land \bigwedge_{i=1}^l (A_i\mathbf{Y} + B_i\mathbf{W} \neq 0) \land \bigwedge_{j=1}^{l'} (A'_j\mathbf{Y} + B'_j\mathbf{W} \not\equiv 0 \pmod{m_j})$ where $\psi_+$ is a positive system of equations and congruence conditions. We fix a $\mathbf{w} \in \mathbb{Z}^n$ satisfying $\exists \mathbf{Y} \psi(\mathbf{Y}, \mathbf{w})$ ; then according to the lemma, there exists $\mathbf{y}_0$ such that the set of $\mathbf{y} \in \mathbb{Z}^n$ satisfying $\psi_+(\mathbf{y}, \mathbf{w})$ is $\mathbf{y}_0 + H$, and $l(\mathbf{y}_0) \leq N l(\mathbf{w}) $. We first deal with incongruences : the set of solutions of $\psi_+(\mathbf{Y}, \mathbf{W}) \land \bigwedge_{j=1}^{l'} (A'_j\mathbf{Y} + B'_j\mathbf{W} \not\equiv 0 \pmod{m_j})$ is $\{ \mathbf{y}_0 +\mathbf{y}_P \mid A'_j \mathbf{y}_0 + A'_j \mathbf{y}_P + B'_j \mathbf{w} \not \equiv 0 \pmod{m_j} \text{ for all }1 \leq j \leq l'\} $.  We can take a set $(\mathbf{y}_{H_1}, \dots, \mathbf{y}_{H_k})$ such that all possible values of the $(A'_j \mathbf{y}_P)_{j \leq l'}$ modulo $m_j$ with $\mathbf{y}_P \in H$ are reached for some $\mathbf{y}_{H_i}$ ; then either we find a solution of the form $\mathbf{y}_0 + \mathbf{y}_{H_j}$, and we have $l(\mathbf{y}_0 + \mathbf{y}_{H_j}) \leq N l(\mathbf{w}) + N'$  with $N' = \max_{j \leq k}(l(\mathbf{y}_{H_j}))$, or we don't, and there is no possible $\mathbf{w}$, which is a contradiction. Now, we let $\tilde{\mathbf{y}}_0 = \mathbf{y}_0 + \mathbf{y}_{H_j}$ and $m = \mathrm{lcm}(m_1, \dots, m_{l'})$ ; then our solution set contains $\tilde{\mathbf{y}}_0 + mH$ since adding a multiple of $m$ preserves the congruences, so it is enough to show that we can find a uniformly bounded solution in $\tilde{\mathbf{y}}_0 + mH$.\\

We now deal with the inequations. First note that there is a solution to every $A_i \tilde{\mathbf{y}}_0 + A_i \mathbf{y}_{H} + B_i \mathbf{w} \neq 0$ since $\mathbb{Z}^n \models \exists \mathbf{Y} \psi(\mathbf{Y}, \mathbf{w})$ ; then either $A_i\mathbf{y}_P = 0$ for all $\mathbf{y}_P \in H$, in which case $A_i \tilde{\mathbf{y}}_0 + B_i\mathbf{w} \neq 0$ and adding any $\mathbf{y}_P$ doesn't change anything so we can ignore those inequations ; or there is a $\mathbf{y}_P \in H$ such that $A_i\mathbf{y}_P \neq 0$. Suppose that we have $p$ inequations in this case ; then we consider $\mathbf{y}'_{H_1}, \dots, \mathbf{y}'_{H_p}$ where $\mathbf{y}'_{H_i}$ is an element such that $A_i\mathbf{y}'_{H_i} \neq 0$. There exists a linear combination $\mathbf{y}_1$ of those elements such that $A_i\mathbf{y}_1 \neq 0$ for all relevant $i$ (it is enough to choose the coefficients successively such that the $k$ first inequations are satisfied at step $k$), hence $A_im \mathbf{y}_1\neq0$ too.  But then if we look at $m\mathbf{y}_1, 2m\mathbf{y}_1, \dots, (p+1)m\mathbf{y}_1$, every inequation $A_i\tilde{\mathbf{y}}_0 + A_i \mathbf{y}_{H} + B_i \mathbf{w} \neq 0$ can only be wrong for one of these values so we can just take $\mathbf{y}_P = km\mathbf{y}_1$ for some $k \leq (p+1)$. Finally, by taking $\mathbf{y} = \tilde{\mathbf{y}}_0 + \mathbf{y}_P$ we will have $l(\mathbf{y}) \leq N l(\mathbf{w}) + N' + N''$ where $N''$ is larger than all the possible $l(\mathbf{y}_P)$, hence we find $N_1, N_2 \in \mathbb{N}$ such that $l(\mathbf{y}) \leq N_1$ if $\mathbf{w} = 0$ and $l(\mathbf{y}) \leq N_2 l(\mathbf{w})$ otherwise. We have shown that there exist uniformly bounded solutions for $\psi$.
\end{proof}
\end{section}

\begin{section}{Counterexamples and obstructions}

Let $\mathcal{F}=(\rho_s)$ be a suitable hierarchy. \Cref{ElemBoundChar} implies that, to prove that a group $G$ isn't elementarily $\mathcal{F}$-bounded, it is enough to find a formula $\varphi(\mathbf{Y}, \mathbf{W})$ and a sequence of parameters $\mathbf{w}_n$ such that the length of the smallest solution $\mathbf{y}_n$ grows much faster than $l(\mathbf{w}_n)$. Given such a sequence, if we take $\hat{\lambda} = l^\mathcal{U}(\hat{\mathbf{y}})$, we obtain $B(G, o^\mathcal{U}(\hat\lambda)) \not\preceq G^\mathcal{U}$. \\

But then, if we change the sequence $(\mathbf{w}_n)$ by repeating terms and passing to a subsequence, we preserve the difference in growth between the lengths of the parameters and those of the smallest solutions while changing the infinite number $l^\mathcal{U}(\hat{\mathbf{y}})$. This suggests that such a counterexample creates an obstruction not only at a single scale $\hat{\lambda}$, but at infinitely many scales. In fact, we prove in this section that under some additional condition of regularity on $(\mathbf{w}_n)$, we can see this obstruction at every infinite scale, hence no $B(G, o^\mathcal{U}(\hat\lambda))$ is elementarily embedded in $G^\mathcal{U}$. \\

We will then build specific obstructions that arise from both model-theoretic properties and geometric constructions : we show that many groups which interpret arithmetic aren't elementarily $\mathcal{F}_{Comp}$-bounded, and we build a lacunary hyperbolic group whose first-order theory differs from that of its hulls using a theorem of Ol'shanskii.

\subsection{Regular counterexamples}

Given two sequences $(a_n), (b_n) \in \mathbb{N}^\mathbb{N}$, we write that $(a_n) = o_{\mathcal{F}}(b_n)$ if for all $s \in \mathbb{N}$ there exists $N \in \mathbb{N}$ such that for all $n \geq N$, $\rho_s(a_n) \leq b_n$. We write that $(a_n) = O_{\mathcal{F}}(b_n)$ if there exists $s \in \mathbb{N}$ such that for $n$ large enough, $a_n \leq \rho_s(b_n)$. If $(a_n) = o_{\mathcal{F}}(b_n)$ (respectively $(a_n) = O_{\mathcal{F}}(b_n)$), then $\hat{a} \in o^\mathcal{U}_\mathcal{F}(\hat{b})$ (respectively $\hat{a} \in O^\mathcal{U}_\mathcal{F}(\hat{b})$) for every nonprincipal ultrafilter $\mathcal{U}$.

\begin{definition}
        Let $G$ be a finitely generated group and $\mathcal{F}$ a suitable hierarchy. We say that $(\varphi(\mathbf{Y}, \mathbf{W}), (\mathbf{w}_n)_{n \in \mathbb{N}})$ is a \emph{$\mathcal{F}$-counterexample} for $G$ if $l(\mathbf{w}_n)$ goes to infinity, $G \models \exists \mathbf{Y} \varphi(\mathbf{Y}, \mathbf{w}_n)$ for all $n$ and every $\mathbf{y}_n \in G$ such that $G \models \varphi(\mathbf{y}_n, \mathbf{w}_n)$ satisfies $l(\mathbf{w}_{n}) = o_\mathcal{F}(l(\mathbf{y}_n))$. We say that it is a \emph{regular $\mathcal{F}$-counterexample} if it is a $\mathcal{F}$-counterexample, $l(\mathbf{w}_n)$ is nondecreasing and every $\mathbf{y}_n \in G$ such that $G \models \varphi(\mathbf{y}_n, \mathbf{w}_n)$ satisfies $l(\mathbf{w}_{n+1}) = o_\mathcal{F}(l(\mathbf{y}_n))$.\\

        We say that $(\Sigma(\mathbf{X},\mathbf{Y},\mathbf{W}), \mathbf{w}, \mathbf{x}_n)$ is a \emph{strong $\mathcal{F}$-counterexample} for $G$ if $\Sigma$ is quantifier-free, $l(\mathbf{x}_n)$ goes to infinity, $G \models \forall \mathbf{X} \exists \mathbf{Y} \Sigma(\mathbf{X},\mathbf{Y},\mathbf{w})$ and every $\mathbf{y}_n \in G$ such that $G \models \Sigma(\mathbf{x}_n, \mathbf{y}_n, \mathbf{w})$ satisfies $l(\mathbf{x}_{n}) = o_{\mathcal{F}}(l(\mathbf{y}_n))$. We say that it is a \emph{strong regular $\mathcal{F}$-counterexample} if it is a strong $\mathcal{F}$-counterexample, $l(\mathbf{x}_n)$ is nondecreasing and every $\mathbf{y}_n \in G$ such that $G \models \Sigma(\mathbf{x}_n, \mathbf{y}_n, \mathbf{w})$ satisfies $l(\mathbf{x}_{n+1}) = o_\mathcal{F}(l(\mathbf{y}_n))$.
    \end{definition}
A strong (regular) counterexample gives a (regular) counterexample (by taking $\mathbf{w}_n = (\mathbf{x}_n, \mathbf{w})$), but the opposite isn't true. The following proposition justifies the terminology.
    \begin{proposition}
        Let $G$ be a finitely generated group and $\mathcal{F}$ a suitable hierarchy. 
         \begin{itemize}
             \item Suppose that there exists a $\mathcal{F}$-counterexample for $G$. Then for every nonprincipal ultrafilter $\mathcal{U}$, there exists an infinite number $\hat{\lambda} \in \mathbb{N}^\mathcal{U}$ such that $B(G, o_\mathcal{F}^\mathcal{U}(\hat{\lambda})) \not\preceq G^\mathcal{U}$.
             \item Suppose that there exists a strong $\mathcal{F}$-counterexample for $G$. Then for every nonprincipal ultrafilter $\mathcal{U}$, there exists an infinite number $\hat{\lambda} \in \mathbb{N}^\mathcal{U}$ such that $G \not \preceq B(G, o_\mathcal{F}^\mathcal{U}(\hat{\lambda}))$. \end{itemize}   \end{proposition}
    \begin{proof}
        Suppose that $(\varphi(\mathbf{Y}, \mathbf{W}), (\mathbf{w}_n)_{n \in \mathbb{N}})$ is a counterexample for $G$. We choose $\mathbf{y}_n$ a solution of minimal length for $\exists \mathbf{Y} \varphi(\mathbf{Y}, \mathbf{w}_n)$. Then if we set $\mathcal{U}$ a nonprincipal ultrafilter and $\hat{\lambda} = (l(\mathbf{y}_n)) \in \mathbb{N}^\mathcal{U}$, we have $B(G, o_\mathcal{F}^\mathcal{U}(\hat{\lambda})) \not\preceq G^\mathcal{U}$. Indeed, since $G \models \exists \mathbf{Y} \varphi(\mathbf{Y}, \mathbf{w}_n)$ for all $n$, $G^\mathcal{U} \models \exists \mathbf{Y} \varphi(\mathbf{Y},\hat{\mathbf{w}})$ ; yet $\hat{\mathbf{w}} \in B(G, o_\mathcal{F}^\mathcal{U}(\hat{\lambda}))$ and no solution $\hat{\mathbf{y}}$ is in $B(G, o_\mathcal{F}^\mathcal{U}(\hat{\lambda}))$ so the Tarski-Vaught test implies that $B(G, o_\mathcal{F}^\mathcal{U}(\hat{\lambda})) \not \preceq G^\mathcal{U}$. Similarly, if $(\Sigma(\mathbf{X},\mathbf{Y},\mathbf{W}), \mathbf{w}, \mathbf{x}_n)$ is a strong counterexample for $G$, we have $G \models \forall \mathbf{X} \exists \mathbf{Y} \Sigma(\mathbf{X},\mathbf{Y},\mathbf{w})$ yet $B(G, o_\mathcal{F}^\mathcal{U}(\hat{\lambda})) \not\models \forall \mathbf{X} \exists \mathbf{Y} \Sigma(\mathbf{X}, \mathbf{Y},\mathbf{w})$, hence $G \not \preceq B(G, o_\mathcal{F}^\mathcal{U}(\hat{\lambda}))$. \end{proof}

  Note that we ask that $\Sigma$ is quantifier-free in the definition of a strong $\mathcal{F}$-counterexample. In fact, a strong counterexample is a counterexample to Assertion 3 of \Cref{WeakElemBounded}, which does imply that $G$ is not elementarily embedded in some $B(G, o_\mathcal{F}^\mathcal{U}(\hat{\lambda}))$ ; if we were to extend the definition to all first-order formulas, it would become a counterexample to Assertion 1 of \Cref{WeakElemBounded}, and we do not know if that implies the non-elementarity of $G$ in some $B(G, o_\mathcal{F}^\mathcal{U}(\hat{\lambda}))$.

\begin{remark}
    \label{extendstoI}
    The previous proposition naturally extends to any closed set of formulas $I$. Indeed, if there exists a $\mathcal{F}$-counterexample for $G$ with a formula $\exists \mathbf{Y} \varphi(\mathbf{Y, \mathbf{W})} \in I^\pm$, then $G$ is not $I$-elementarily $\mathcal{F}$-bounded ; in particular, if there exists a positive counterexample for $G$, $G$ is not positively elementarily $\mathcal{F}$-bounded.
\end{remark}
The first counterexamples are a consequence of \Cref{deciding formulas}. 

\begin{example}
    According to \Cref{deciding formulas}, if $G$ has solvable word problem and is positively elementarily computably bounded, the conjugacy problem is decidable. As a consequence, groups with undecidable conjugacy problem provide immediate counterexamples to positive elementary computable boundedness. For example, Miller has given constructions of finitely generated subgroups of $\mathbb{F}_2 \times \mathbb{F}_2$, HNN extensions and free amalgamated products of free groups with unsolvable conjugacy problem in \cite{Miller1971} ; Ventura and Šunić have constructed an automaton, free abelian-by-free group with unsolvable conjugacy problem in \cite{SunicVentura2012}.
\end{example}

The following proposition shows that regularity in the counterexample implies uniformity in $\hat{\lambda}$ and $\mathcal{U} $:    \begin{proposition}\label{Regular Counter}
         Let $G$ be a finitely generated group and $\mathcal{F}$ a suitable hierarchy. 
         \begin{itemize}
             \item Suppose that there exists a regular $\mathcal{F}$-counterexample for $G$. Then for every nonprincipal ultrafilter $\mathcal{U}$, and every infinite number $\hat{\lambda} \in \mathbb{N}^\mathcal{U}$, $B(G, o_\mathcal{F}^\mathcal{U}(\hat{\lambda})) \not\preceq G^\mathcal{U}$.
             \item Suppose that there exists a strong regular $\mathcal{F}$-counterexample for $G$. Then for every nonprincipal ultrafilter $\mathcal{U}$, and every infinite number $\hat{\lambda} \in \mathbb{N}^\mathcal{U}$, $G \not \preceq B(G, o_\mathcal{F}^\mathcal{U}(\hat{\lambda}))$.
         \end{itemize}
    \end{proposition}
  
    \begin{proof}
   Let $\hat{\lambda}$ be an infinite number. We first build a sequence of intervals $[\alpha_n, l(\mathbf{y}_n)] \subseteq [l(\mathbf{w}_n), l(\mathbf{y}_n)]$ which covers all sufficiently large integers ; this will allow us to later reindex the $(\mathbf{w}_n)$ and $(\mathbf{y}_n)$ by taking an interval containing $\lambda_n$. For this, we need the following lemma :
    \begin{lemma}\label{regular overlap sequence}
        Let $(l_n)$ and $(l'_n)$ be two sequences of integers such that $l_n$ is nondecreasing and tends to infinity and $l_{n+1} = o_\mathcal{F}(l'_n)$. Then there exists a sequence $\alpha_n \in \mathbb{N}^\mathbb{N}$ such that $l_n = o_\mathcal{F}(\alpha_n)$, $\alpha_n \leq l'_n$ for $n$ large enough and $\bigcup_{n \in \mathbb{N}} [\alpha_n, l'_n] = [a, +\infty[ $ for some $a \in \mathbb{N}$.
    \end{lemma}

    \begin{proof}
        We show that $\alpha_n = \min\{\lfloor(l'_{n-1} + l_n)/2\rfloor, \lfloor(l'_n + l_n)/2\rfloor, \lfloor(l'_{n+1} + l_n)/2\rfloor \}$ works. First note that $\alpha_n \leq \min(l'_{n-1}, l'_n, l'_{n+1})$ for $n$ large enough because $l_n = o_\mathcal{F}(l'_n)$ and $l_n = o_\mathcal{F}(l'_{n-1})$ and since $l_n$ is nondecreasing, $l_n \leq l_{n+1} = o_{\mathcal{F}}(l'_{n+1})$. Furthermore, for all $s \in \mathbb{N}$, there exists $t \in \mathbb{N}$ such that $2\rho_s(l_n) \leq \rho_t(l_n) \leq l'_{n-1}$ for $n$ large enough. Then, $\rho_s(l_n) \leq l'_{n-1}/2$ for $n$ large enough, and for the same reason $\rho_s(l_n) \leq l'_n/2$ and $\rho_s(l_n) \leq l'_{n+1}/2$ for $n$ large enough, hence $\rho_s(l_n) \leq \alpha_n$ eventually, which proves $l_n = o_\mathcal{F}(\alpha_n)$. Finally since $\max{(\alpha_n,\alpha_{n+1})} \leq \min (l'_n, l'_{n+1})$ for $n$ large enough, the intervals $[\alpha_n, l'_n]$ and $[\alpha_{n+1}, l'_{n+1}]$ overlap for $n$ large enough. Furthermore $l_{n+1} \leq l'_n$ eventually and $l_n$ goes to infinity, hence the union of the intervals $[\alpha_n, l'_n]$ must cover all sufficiently large integers.\end{proof}
        
        Now let $(\varphi(\mathbf{Y}, \mathbf{W}), (\mathbf{w}_n)_{n \in \mathbb{N}})$ be a regular $\mathcal{F}$-counterexample for $G$. We choose $\mathbf{y}_n$ a solution of minimal length for $\exists \mathbf{Y} \varphi(\mathbf{Y}, \mathbf{w}_n)$.  We take some infinite $\hat{\lambda}$, and any nonprincipal ultrafilter $\mathcal{U}$. We have $l(\mathbf{w}_{n+1}) = o_\mathcal{F}(l(\mathbf{y}_n))$ and $l(\mathbf{w}_n)$ is nondecreasing so we can apply Lemma \ref{regular overlap sequence} to $l_n = l(\mathbf{w}_n)$ and $l'_n = l(\mathbf{y}_n)$ which yields a sequence $\alpha_n$ such that $l(\mathbf{w}_n) =o_\mathcal{F}(\alpha_n)$, $\alpha_n \leq l(\mathbf{y}_n)$ and $\bigcup_{n \in \mathbb{N}} [\alpha_n, l(\mathbf{y}_n)] = [a, +\infty[ $ for some $a \in \mathbb{N}$. For $\hat{\lambda}$ an infinite number, we can find $I$ a set of measure $1$ for $\mathcal{U}$ such that for all $n \in I$ there exists $m_n$ with $\alpha_{m_n} \leq \lambda_n \leq l(\mathbf{y}_{m_n})$. \\
        
We can take $m_n$ such that $\lim_\mathcal{U}({m_n}) = +\infty$ ; otherwise $m_n = N$ for $\mathcal{U}$-almost all $n$, hence $\lambda_n \leq l(\mathbf{y}_{N})$ would be $\mathcal{U}$-almost everywhere bounded, which is a contradiction. This implies that $l(\mathbf{w}_{m_n}) \in o^\mathcal{U}_\mathcal{F}(\alpha_{m_n})$. Now we write $\mathbf{w}'_n = \mathbf{w}_{m_n}$ and $ \mathbf{y}'_n=\mathbf{y}_{m_n}$. Since $\alpha_{m_n} \leq \lambda_n$, $l^\mathcal{U}(\hat{\mathbf{w}}') \in o_\mathcal{F}^\mathcal{U}(\hat{\lambda})$ ; however $\hat{\lambda} \leq l^\mathcal{U}(\hat{\mathbf{y}}')$. Finally, we still have $G \models\exists \mathbf{Y} \varphi(\mathbf{Y}, \mathbf{w}'_n)$ for all $n$ and $\mathbf{y}'_n$ is an element of minimal length such that $G \models \varphi(\mathbf{y}'_n, \mathbf{w}'_n)$. Since $\hat{\mathbf{y}}'$ is a solution of minimal length every solution lies outside $B(G, o_\mathcal{F}^\mathcal{U}(\hat{\lambda}))$, hence by the Tarski-Vaught test, $B(G, o_\mathcal{F}^\mathcal{U}(\hat{\lambda})) \not\preceq G^\mathcal{U}$.\\

        Similarly, if $(\Sigma(\mathbf{X},\mathbf{Y},\mathbf{W}), \mathbf{w}, \mathbf{x}_n)$ is a strong regular $\mathcal{F}$-counterexample for $G$, we find a sequence $\alpha_{m_n}$ such that $l(\mathbf{x}_{m_n}) \in o^\mathcal{U}_\mathcal{F}(\alpha_{m_n})$, and $\alpha_{m_n} \leq \lambda_n \leq l(\mathbf{y}_{m_n})$. This proves that $B(G, o_\mathcal{F}^\mathcal{U}(\hat{\lambda})) \not \models \forall \mathbf{X} \exists \mathbf{Y} \Sigma(\mathbf{X}, \mathbf{Y}, \mathbf{w})$ hence it is not an elementary extension of $G$.    \end{proof}

\begin{remark}
    This proof does not change the formula $\varphi$, so it generalizes to any stable set of formulas $I$ as in \Cref{extendstoI}. In particular, if there exists a regular counterexample $(\varphi(\mathbf{Y}, \mathbf{W}), (\mathbf{w}_n)_{n \in \mathbb{N}})$ where $\varphi$ is a positive formula, then $B(G, o^\mathcal{U}_{\mathcal{F}}(\hat\lambda)) \not \preceq_+ G^\mathcal{U}$.
\end{remark}

\begin{remark}The same proof applies if we replace $B(G, o_\mathcal{F}^\mathcal{U}(\hat{\lambda}))$ by $B(G, O_\mathcal{F}^\mathcal{U}(\hat{\lambda}))$ ; $\cup_{n \in \mathbb{N}}[l(\mathbf{w}_n), l(\mathbf{w_{n+1}})]$ eventually covers all $\mathbb{N}$ except for a finite set. Then if we choose minimal length solutions $\mathbf{y}_n$, we have $l(\mathbf{w_{n+1}}) = o_\mathcal{F}(l(\mathbf{y}_n))$ so for all $n$ we find $m_n$ such that $l(\mathbf{w}_{m_n}) \leq \lambda_n \leq l(\mathbf{w}_{m_{n}+1})$ and $\lim_{\mathcal{U}}m_n= +\infty$. Therefore we have $\mathbf{w}_{m_n} \in B(G, O_\mathcal{F}^\mathcal{U}(\hat{\lambda}))$ yet $\mathbf{y}_{m_n} \notin B(G, O_\mathcal{F}^\mathcal{U}(\hat{\lambda}))$. A regular counterexample is an obstruction for both types of principal hulls.
\end{remark}
 
    The following corollary is immediate :
\begin{corollary}
    Let $G$ be a finitely generated group, $\mathcal{F}$ a suitable hierarchy. Let $\Sigma(\mathbf{X},\mathbf{Y})$ be a quantifier-free formula and $(\mathbf{x}_n) \in G^\mathbb{N}$. Define $\Sigma'(\mathbf{X},\mathbf{Y},\mathbf{W}) = \Sigma(\mathbf{X},\mathbf{Y})\land(\mathbf{W}=\mathbf{W})$ and assume that for any $\mathbf{w} \in G$, $(\Sigma'(\mathbf{X},\mathbf{Y},\mathbf{W}), \mathbf{w}, \mathbf{x}_n)$ is a strong regular counterexample for $G$. Then for every infinite number $\hat{\lambda}$ and every nonprincipal ultrafilter $\mathcal{U}$, $Th(G) \neq Th(B(G, o_\mathcal{F}^\mathcal{U}(\hat{\lambda})))$.\end{corollary}
    
\begin{proof}
    The definition of counterexample tells us that $G \models \forall \mathbf{X} \exists \mathbf{Y} \Sigma(\mathbf{X}, \mathbf{Y})$ and Proposition \ref{Regular Counter} implies that $B(G, o_\mathcal{F}^\mathcal{U}(\hat{\lambda})) \not\models  \forall \mathbf{X} \exists \mathbf{Y} \Sigma(\mathbf{X}, \mathbf{Y})$ for every infinite number $\hat{\lambda}$.
\end{proof}

    Most of the counterexamples that we explicitly construct will be regular : since we explicitly construct them, they will not depend on the ultrafilter, and the length condition is easy to satisfy. This means that, in general, it is easier to find groups providing counterexamples such that none of the $\mathcal{F}$-principal hulls are elementarily embedded in $G^\mathcal{U}$ for a fixed $\mathcal{F}$, rather than groups where this depends on $\hat{\lambda}$.
    
    \subsection{Interpretability of arithmetic}

Recall that a subset of $\mathbb{N}$ is recursively enumerable if there exists an algorithm enumerating its members. The following theorem is a classical result linking the first-order theory of $\mathbb{N}$ and its recursively enumerable sets (see for instance \cite[Corollary 3.4]{Kaye1991-KAYMOP}) : 
\begin{theorem}
    Any recursively enumerable subset of $\mathbb{N}^k$ is definable in $(\mathbb{N}, +, \times)$.
\end{theorem}
In this subsection, we will use this theorem to show that under very basic length assumptions on the interpretation, a finitely generated group $G$ interpreting arithmetic will not be elementarily bounded. Define the Heisenberg group $H_3(\mathbb{Z}) = \langle f, g, h \mid [f,g] = h, [f,h] = [h,g] = 1 \rangle$. Mal'cev proved in 1965 that $H_3(\mathbb{Z})$ interprets arithmetic (in \cite{Malcev1965}). We start with the following case study on $H_3(\mathbb{Z})$, to give intuition for how we will use interpretability of arithmetic to exhibit regular counterexamples.

\begin{proposition}
    The Heisenberg group $H_3(\mathbb{Z})$ admits both a strong regular counterexample and a regular counterexample given by a positive existential formula.
\end{proposition}
\begin{proof}
    Recall that $H_3(\mathbb{Z}) = \langle f, g, h \mid [f,g] = h, [f,h] = [h,g] = 1 \rangle$. Malcev's interpretation comes from the bijective map $F : h^m \to m \in \mathbb{Z}$. The set of powers of $h$ is the center of $H_3(\mathbb{Z})$, hence it is definable. The preimage of the addition $\{(x,y,z) \mid x+y=z\}$ is simply $\{(a,b,c) \in Z(H_3(\mathbb{Z}))\mid ab = c \}$. Finally, the preimage of the multiplication is defined by $\{(a,b,c) \in Z(H_3(\mathbb{Z}))\mid\exists u \exists v , [u,f] = [v,g] = 1 \land[u,g]= a \land [f,v]=b \land[u,v] =c\}$. Indeed, any element commuting with $f$ is of the form $f^k h^l$ ; any element commuting with $g$ is of the form $g^mh^n$ ; and we have $[f^k h^l, g] = h^k$, $[f, g^mh^n]=h^m$ and $[f^kh^l, g^mh^n]=h^{km}$. \\

Since $[f^k,g^l] = h^{kl}$, $l(h^n) \sim 4 \sqrt{n} $ for $n \in \mathbb{N}$ and the generating system $S = \{f, g, h \}$ (see \cite{Blachere2003} for more details). Let us look at the polynomial $P(X, Y) = Y - X^2 \in \mathbb{Z}[X, Y]$ ; its set of zeroes is simply $\{ (x,y) \in \mathbb{Z}^2 \mid y = x^2 \}$, and we look at the corresponding formula : $$ \varphi(f, g,Y, W) =\exists U \exists V  \bigl([V,g] = [U,f] = 1 \land[f, V]= W \land [U,g]= W \land[U,V] = Y\bigr) $$
This formula expresses the fact that if $W= h^k$, then there exists a unique $Y$ satisfying the formula, namely $Y=h^{k^2}$. We then take $w_n = h^n$ as the parameters. \\

Now, $\varphi$ is a positive existential formula, and $(\varphi(W_1, W_2,Y, W), (f,g,h^n))$ is a regular counterexample for $H_3(\mathbb{Z})$. Indeed, if we consider $y_n$ a sequence of solutions, by the preceding discussion, we obtain $y_n = h^{n^2}$. Therefore we have $l(y_n) = l(h^{n^2}) \sim 4n$, hence $l(w_{n+1}) \sim 4\sqrt n= o(l(y_n))$. \\

We can use this to obtain a strong regular counterexample, at the cost of the positivity of the formula. Instead of $\varphi$, we consider $\psi(W_1, W_2) = \forall X (\exists Y_1 \varphi(W_1, W_2,Y_1, X) \lor \exists Y_2 [X,Y_2] \neq 1)$. Then $\psi(f, g)$ expresses the fact that for every element of $H_3(\mathbb{Z})$ either it is a power of $h$ or it is not central, hence it is true in $H_3(\mathbb{Z})$.  Since $\psi$ is a $\forall \exists$ formula, if we fix $X_n = h^n$, it induces a strong regular counterexample.
\end{proof}

We now generalize the previous proposition. The idea in the Heisenberg case was to use the preimage of the graph of the square function $(n, n^2)$ to obtain a sequence $(w_n, y_n)$ where $y_n$ grows much faster than $w_n$. Every Turing-decidable set is recursively enumerable, so in particular the graph of a computable function is definable, hence we can generalize this idea and use recursively enumerable sets of the form $(n, F(n))$ where $F$ grows fast to show that any group $G$ interpreting arithmetic will not be elementarily bounded.
\begin{proposition}\label{arithmobstr}
    Let $G$ be a finitely generated group in which arithmetic is interpretable with parameters. Let $\mathcal{F} = (\rho_s)_{s\in \mathbb{N}}$ be a suitable hierarchy such that $(s,n) \to \rho_s(n)$ is computable. Call $S_n$ the subset of $G^m$ interpreting $n \in \mathbb{N}$. Define $L(n) = \min_{\mathbf{g}\in S_n} l(\mathbf{g})$. Suppose that there exist two computable functions $F_1, F_2: \mathbb{N} \to \mathbb{N}$ such that $ F_1(n) \leq L(n) \leq F_2(n)$ and $\lim_{n \to+ \infty} F_1(n) = +\infty$. Then $G$ admits a regular $\mathcal{F}$-counterexample. Furthermore, if the interpretation is by equations, then this regular $\mathcal{F}$-counterexample is strong.
\end{proposition}
    \begin{proof}
    First note that we can take a computable subsequence $m_n$ such that $L(m_n)$ is nondecreasing. Indeed, let $m_0 =0$ and once we have $m_0, \dots, m_{n-1}$ such that $L(m_i) \geq L(m_{i-1})$ for all $i \leq n-1$, we can take the smallest $m_n > m_{n-1}$ such that $F_1(m_n) \geq F_2(m_{n-1})$ since $F_1(n)$ goes to infinity. Since $F_1$ and $F_2$ are computable, $m_n$ is computable too. \\

    Given two computable functions $F_1 \leq F_2$ from $\mathbb{N}$ to $\mathbb{N}$, and an increasing computable sequence $m_n$ such that $\lim_{n \to+ \infty} F_1(m_n) = +\infty$, there exists a computable function $F_3 : \mathbb{N} \to \mathbb{N}$ such that $F_2(m_{n+1}) = o_{ \mathcal{F}}(F_1(F_3(m_{n})))$. For all $k \in \mathbb{N}$ we find $n$ such that $m_{n} \leq k < m_{n+1}$ ; it is enough to define $F_3(k)$ to be the smallest integer $p$ such that $F_1(p) > \rho_s(F_2(m_{n+1}))$ for all $s \leq n$ - it will be computable since the $\rho_s$ and $m_n$ are computable. \\
        
    First take such a $F_3$. Then $M = \{ (n, F_3(n))\mid n \in \mathbb{N}\}$ is recursive hence definable in $\mathbb{N}^2$ since $F_3$ is computable. By assumption there exists an interpretation $\iota : B \subseteq G^{m} \to \mathbb{N}$ of the  arithmetic in $G$. Hence the set $M \subseteq \mathbb{N}^2$ has a preimage in $G^{2m}$ which is definable ; this preimage will be $\{(\mathbf{g},\mathbf{h}) \mid\exists n \in \mathbb{N} \ \mathbf{g} \in S_n, \mathbf{h} \in S_{F_3(n)}\}$. Take $\varphi(\mathbf{X},\mathbf{Y},\mathbf{w})$ the formula defining this set in $G$ (possibly with $\mathbf{w} \in G$ a parameter). We also take $\psi(\mathbf{X}, \mathbf{w}')$ with $\mathbf{w}' \in G$ which defines the set of elements interpreting $\mathbb{N}$ in $G$.  \\
        
    Then, look at the following sentence : $\forall \mathbf{X} \exists \mathbf{Y} \bigl( \varphi(\mathbf{X},\mathbf{Y}, \mathbf{w}) \lor \lnot \psi(\mathbf{X}, \mathbf{w}') \bigr)$. What this expresses is the fact that for every element $\mathbf{x}$ of $G^m$ either it is not used to define an element of $\mathbb{N}$ or it is in some $S_n$ and there exists an element $\mathbf{y} \in S_{F_3(n)}$ such that $G \models \varphi(\mathbf{x}, \mathbf{y})$. Hence $G$ satisfies this sentence. Finally,  if we take $\mathbf{x}_n \in S_{m_n}$ such that $l(\mathbf{x}_n) = L(m_n)$, any solution $\mathbf{y}_n$ will be in $ S_{F_3(m_n)}$ and we will have $l(\mathbf{x}_n) \leq F_2(m_n) $ and $ F_1(F_3(m_n)) \leq l(\mathbf{y}_n)$. Since $F_2(m_{n+1}) = o_{\mathcal{F}} (F_1(F_3(m_n)))$, we have $l(\mathbf{x}_{n+1}) = o_{\mathcal{F}}(l(\mathbf{y}_n))$. Finally $l(\mathbf{x}_n)$ goes to infinity since it is bounded below by $F_1(m_n)$, and we have chosen $m_n$ such that $l(\mathbf{x}_n)$ is nondecreasing, hence $(\varphi(\mathbf{X},\mathbf{Y},\mathbf{W}) \lor \lnot \psi(\mathbf{X}, \mathbf{W}'), (\mathbf{x}_n,\mathbf{w}, \mathbf{w}')) $ is a regular $\mathcal{F}$-counterexample. \\
    
    Now, assume that the interpretation is by equations. Matiyasevich's theorem (\cite{Matijasevi1971DIOPHANTINERO}) states that every recursively enumerable set is definable by Diophantine equations, and in particular, by an existential formula ; hence $\varphi$ is existential and $\psi$ is quantifier-free, hence $\varphi \vee \lnot \psi$ induces, for $X_n = x_n$, a strong regular $\mathcal{F}$-counterexample. \end{proof}
\begin{remark}
   \begin{enumerate}
   \item If the interpretation is quantifier-free and without parameters, then the sentence given in the proof is parameter-free, hence this creates an obstruction in the theory : $Th(G) \neq Th(B(G, o_{\mathcal{F}}^\mathcal{U}(\hat{\lambda})))$.
   \item Matiyasevich's theorem also implies that every recursively enumerable set is definable by a positive formula. If the interpretation of a positive sentence of arithmetic is still positive in $G$, and if we write $\mathbf{w}_n = \mathbf{x}_n$ as defined in the proof, $(\varphi(\mathbf{X},\mathbf{Y},\mathbf{w}), \mathbf{w}_n)$ is a positive regular counterexample. For example, this is the case of $H_3(\mathbb{Z})$.
   \item Any finitely generated group $G$ with a definable subgroup $H$ satisfying the hypotheses of Proposition \ref{arithmobstr} with respect to the word metric induced by the generating set of $G$ is not elementarily bounded. 
   \item In the case of the Heisenberg group, it was enough to take the formula corresponding to $\mathbf{Y} - X^2 = 0$ given by the interpretation, and take $x_n$ an element interpreting $n \in \mathbb{N}$. In fact, this is often the case :  let $G$ be a group interpreting arithmetic, and assume that the interpretation is given by a bijection $f : B \subseteq G \to \mathbb{N}$ such that if $x_n = f^{-1}(n)$, then $l(x_n)$ is nondecreasing and $l(x_{n+1}) = o(l(x_{n^2}))$ - for instance $l(x_n) \sim e^{\alpha n}$ or $l(x_n) \sim n^\alpha$ with $\alpha > 0$. Then the same construction works.
   \end{enumerate}
\end{remark}
This proposition applies to $\mathcal{F}_{PR}$, $\mathcal{F}_{Lin}$ or $\mathcal{F}_{Pol}$, but not to $\mathcal{F}_{Comp}$ (since there exists no computable enumeration of computable functions). We do not know whether there are groups interpreting arithmetic which are elementarily $\mathcal{F}_{Comp}$-bounded. However, we answer this question in the negative if the group $G$ considered has solvable word problem. We say that a function $f : \mathbb{N} \to G$ is computable if there exists an algorithm which, to any $n \in \mathbb{N}$, associates a word over a finite generating set of $G$ representing $f(n)$.
\begin{proposition} \label{arithmobstr2}
     Let $G$ be a finitely generated group in which arithmetic is interpretable with parameters. Assume that there exists a computable function $f : \mathbb{N} \to G$ such that $f(k)$ interprets $k$. If $G$ has a solvable word problem, then it is not elementarily $\mathcal{F}_{Comp}$-bounded.
\end{proposition}
\begin{proof}
    Suppose by contradiction that $G$ has solvable word problem, and that it is elementarily $\mathcal{F}_{Comp}$-bounded. Then, according to \Cref{deciding formulas}, for all first-order formulas $\varphi(\mathbf{W})$ there exists an algorithm (that depends on $\varphi$) that takes a parameter $\mathbf{w} \in G$ as input and decides whether $\varphi(\mathbf{w})$ is true.\\

    By assumption there exists an interpretation $\iota : B \subseteq G^{m} \to \mathbb{N}$ of the  arithmetic in $G$. Let $E$ be a non-recursive recursively enumerable set of $\mathbb{N}^k$. Matiyasevitch's theorem states that it is diophantine : $E = \{ \mathbf{x} \in \mathbb{N}^k \mid \exists \mathbf{Y} \in \mathbb{N}^l,P(\mathbf{x}, \mathbf{Y}) = 0\}$. We fix $F = \{ \mathbf{x} \in \mathbb{N}^k, \mathbf{y} \in \mathbb{N}^l \mid P(\mathbf{x}, \mathbf{y})=0\}$. We define $F' = \iota^{-1}(F)$. Then we can write $F' = \{(\mathbf{x}', \mathbf{y}') \in G \mid \psi(\mathbf{x}', \mathbf{y}', \mathbf{z})\}$ for some first-order formula $\psi$ in the theory of groups, with some parameters $\mathbf{z} \in G$. Now we define $\varphi(\mathbf{W}, \mathbf{z}) = \exists \mathbf{Y}' \psi(\mathbf{W}, \mathbf{Y}', \mathbf{z})$. \\

    We now describe an algorithm that decides $E$ in finite time. Take an integer $k$, and look at $f(k) = \mathbf{w}$ which is a preimage of $k$ by $\iota$ by assumption. There is an algorithm that decides whether $\varphi(\mathbf{w}, \mathbf{z})$ is true. If it is true, there is a $\mathbf{y} \in G$ such that $(\mathbf{w}, \mathbf{y}) \in F'$ and $\mathbf{y}$ is in the domain of $\iota$ ; hence $(k, \iota(\mathbf{y})) \in F$ and $k \in E$. If it is untrue, there is no such $\mathbf{y} \in G$ and $k \notin E$. This is a contradiction, hence $G$ is not elementarily $\mathcal{F}_{Comp}$-bounded.
\end{proof}
Note that \Cref{arithmobstr2} does not imply the existence of a regular counterexample, contrary to \Cref{arithmobstr}. We now give a few examples of applications of Propositions \ref{arithmobstr} and \ref{arithmobstr2} :
\begin{example}
The following groups interpret arithmetic and have solvable word problems : the groups $SL_n(\mathcal{O})$ and $GL_n(\mathcal{O})$ for any ring of integers $\mathcal{O}$ and for $n \geq 3$ (\cite{MyasnikovSohrabi2021}) ; the Baumslag-Solitar groups $BS(1,k)$ (\cite{DaniyarovaMyasnikov2026}) ; the wreath products $\mathbb{Z}^m \wr \mathbb{Z}^n$ for $n > 0, m > 0$ (\cite{KharlampovichMyasnikovOsin2026}) ;
Thompson's group $F$ (\cite{BARDAKOV2007633}), and other groups of piecewise translations of an interval (\cite{AltinelMuranov2009}). Hence they are not elementarily $\mathcal{F}_{Comp}$-bounded, and they admit regular counterexamples for any suitable hierarchy $\mathcal{F} = (\rho_s)_{s\in \mathbb{N}}$ such that $(s,n) \to \rho_s(n)$ is computable.
\end{example}

\subsection{A lacunary hyperbolic counterexample}

In this section, for every torsion-free non-elementary hyperbolic group $G$, we build a lacunary hyperbolic quotient $G_\infty$ of $G$ such that there exists an infinite number $\hat{\lambda} \in \mathbb{N}^\mathcal{U}$ such that $Th(G_\infty) \neq Th(B(G_\infty, O_\mathcal{F}^\mathcal{U}(\hat\lambda)))$ for every nonprincipal ultrafilter $\mathcal{U}$. In particular, from the group $G_\infty$, we will build acylindrically hyperbolic groups which will admit a counterexample for positive elementary $\mathcal{F}$-boundedness :

\begin{corollary}
\label{acylindrical}
    For every suitable hierarchy $\mathcal{F}$, there exists an acylindrically hyperbolic group which is not positively elementarily $\mathcal{F}$-bounded.
\end{corollary}
We will build this counterexample group using the following theorem adapted from \cite[Theorem 3]{Olshanskii1993Residualing}. 
\begin{theorem}[Ol'shanskii]
    Let $G$ be a non-elementary hyperbolic group with no $2$-torsion such that $C_G(g)$ is cyclic for all $g \in G \setminus \{1\}$. Let $C$ be a maximal infinite cyclic subgroup of $G$ and $M$ a finite subset of $G$. Then, there exists an integer $m'$ such that for any $m \geq m'$, there exists a quotient $\pi : G \to G'$ such that : 
    \begin{enumerate}
        \item G' is non-elementary hyperbolic ;
        \item $\pi$ is injective on $M$, and for any $a$ in $M$, $C_{G'}(\pi(a)) = \pi(C_G(a))$ ;
        \item $\pi(C)$ is isomorphic to $C/C^m$ ;
        \item If $g' \in G'$ has finite order, either $g' = \pi(g)$ for some finite order $g \in G$, or $g' = hah^{-1}$ for some $h \in G', a \in \pi(C)$.
        \item $\ker{\pi}$ is torsion-free.
    \end{enumerate}
\end{theorem}

The counterexample we build will be lacunary hyperbolic. We recall the definition of lacunary hyperbolic groups from \cite{OlshanskiiOsinSapir2009} :

\begin{definition}
    A finitely generated group $G$ is lacunary hyperbolic if one of its asymptotic cones $Con^\mathcal{U}(\hat{o}, \hat{\lambda})$ is a real tree.
\end{definition}
Every element in our group $G_\infty$ will have a unique square root, and we will construct a sequence of parameters $g_n$ whose square roots will grow much faster in length than the parameters. To ensure the uniqueness of square roots, we will use the following lemma. 

\begin{lemma}
   \label{unisquare}
    Let $G$ be a group with no $2$-torsion. Let $g \in G$ be a finite order element. Then $g$ has a unique square root that we denote by $\sqrt{g}$.
\end{lemma}
\begin{proof}
   First, since $G$ has no $2$-torsion, $1$ has a unique square root, itself. Now assume that $g \neq 1$. Then $g$ has odd order $n=2m+1$, and $(g^{m+1})^2 = g$ hence $g$ has a square root. Conversely, if $h$ is a square root of $g$, then $h^{2n} = 1$ hence the order of $h$ divides $n$ since $G$ has no $2$-torsion. Hence $h = h^{n+1} = h^{2m+2} = g^{m+1}$, which shows the uniqueness of the square root.
\end{proof}

To iterate Ol'shanskii's theorem, we will need to ensure that our group has no $2$-torsion and cyclic centralizers at every step. We will then need to estimate the length of the square root. The following proposition, a direct consequence of Ol'shanskii's theorem, will ensure that we can do both :

\begin{proposition}
    Let $G$ be a finitely generated group (with $S$ a fixed generating set) such that : \begin{enumerate}
        \item $G$ is non-elementary hyperbolic ;
        \item $G$ has no $2$-torsion ;
        \item for all $g \in G \setminus\{1\}$, $C_G(g)$ is cyclic.
    \end{enumerate} Let $g \in G$ be an element of infinite order which generates $C_G(g)$. Then for $N \in \mathbb{N}$ large enough, there exists a quotient $\pi : G \to G'$ injective on the ball of radius $N$ of the Cayley graph of $G$ such that $G'$ still satisfies Conditions 1-3. \\
    Furthermore, $\pi(g)$ has finite order and its square root $\sqrt{\pi(g)}$ satisfies $l(\sqrt{\pi(g)}) \geq N/2$.
\end{proposition}

\begin{proof}
    Let $C=C_G(g)$ ; it is the maximal cyclic subgroup containing $g$. Since $G$ is hyperbolic, it has finitely many conjugacy classes of maximal finite cyclic subgroups. This follows from Lemma 3.5 of Chapter 9 of \cite{CoornaertDelzantPapadopoulos1990}. For every such class, choose a representative $H$. Take $N \geq l(g)$ large enough such that $M$, the ball of radius $N$ in the Cayley graph, contains every chosen $H$.  We apply Ol'shanskii's theorem for the chosen $C$ and $M$, it gives us an integer $m'$ such that, if we choose $m \geq m'$ an odd prime number such that $g^{-(m-1)/2}$ is not in $M$, there exists a quotient  $\pi : G \to G'$ satisfying the conclusions of the theorem. In particular, the quotient group is non-elementary hyperbolic and $\pi$ is injective on $M$. \\
    
   For any element $x' \in G'$ of finite order, either we have $x' = \pi(x)$ with a finite order $x \in G$ or $x'$ is in a conjugate of $\pi(C)$.  For any element $x \in G$ of finite order, its order is odd hence the order of $\pi(x)$ is odd. Finally, $\pi$ sends $C$ on $C/C^m$ hence $\pi(g)$ has finite order and any element of a conjugate of $\pi(C)$ has odd order, so the second assertion is verified. \\

    For every element $x \in G$ of finite order, a conjugate of $x$ is in $M$ hence $C_{G'}(\pi(x)) = \pi(C_G(x))$ ; so the centralizer remains cyclic. The centralizer of $g$, hence of any element of $C$, is cyclic too for the same reason. Finally, every element of infinite order $y \in G'$ has a virtually cyclic centralizer ; since every element of finite order has a cyclic centralizer, there is no nontrivial element of finite order in $C_{G'}(y)$ ; so $C_{G'}(y)$ is cyclic. Hence the third assertion is verified.\\
    
 The only square root of $\pi(g)$ is $\pi(g^{-(m-1)/2})$ by Lemma \ref{unisquare}. We have $g^{-(m-1)/2} \notin M$ hence $l(g^{-(m-1)/2}) \geq N$. Assume by contradiction that $\pi$ sends $g^{-(m-1)/2}$ on an element of length smaller than $N/2$ ; since $G'$ is a quotient of $G$, we find an element $x$ of length smaller than $N/2$ such that $\pi(x) = \pi(g^{-(m-1)/2})$. This implies $\pi(x^2) = \pi(g)$ ; but $g$ has no square root since it generates its own centralizer, so $g \neq x^2$. Hence this contradicts injectivity of $\pi$ on $M$. Finally, we have $l(\sqrt{\pi(g)}) = l(\pi(g^{-(m-1)/2})) \geq N/2$.
    \end{proof}

\begin{proposition}
    Let $G$ be a non-elementary torsion-free hyperbolic group, $S$ a generating set, $\mathcal{F}$ a suitable hierarchy. Then there exists a sequence of quotients of $G$, $G = G_0 \to_{\pi_1} G_1 \to_{\pi_2} \dots \to_{\pi_n} G_n \to_{\pi_{n+1}} \dots$ and a sequence of elements $g_n \in G$, such that for all $n$, $G_n$ is hyperbolic, $G_n$ has no $2$-torsion, $C_{G_n}(g)$ is cyclic for all $g \in G _n\setminus\{1\}$, the image of any $g \in G$ eventually has finite order for $n$ large enough, and, for $k \geq n$, the image $\bar{g}_n$ of $g_n$ in $G_k$ has finite order and its unique square root $\sqrt{\bar{g}_n}$ has length larger than $ \rho_n(l(\bar{g}_n))$ for all $n \in \mathbb{N}$.
\end{proposition}
 \begin{proof}
Let $C_1, \dots, C_n , \dots$ be an enumeration of all maximal cyclic subgroups of $G$. We suppose that we have built $G_0 \to_{\pi_1} G_1 \to_{\pi_2} \dots \to_{\pi_k} G_k$ a sequence of hyperbolic quotients such that every finite order element has odd order,  and that for all $g \in G_k \setminus \{1\}$, the centralizer $C_{G_k}(g)$ is a cyclic group. We suppose furthermore that we have $g_1, \dots, g_k$ such that for all $n \leq k$, $\pi_k \circ \dots \circ \pi_1 (g_n) = \bar{g}_n$ has finite order and its unique square root $\sqrt{\bar{g}_n}$ satisfies $l(\sqrt{\bar{g}_n}) \geq \rho_n( l(\bar{g}_n))$. \\

Take the smallest $i$ such that the image of $C_i$ in $G_k$ is infinite. Consider $g_ {k+1}$ an element of $G$ whose image generates the maximal cyclic subgroup $C$ containing $\pi_k \circ \dots \circ \pi_1(C_i)$. Then, if the image of $g_{k+1}$ by a morphism has finite order, the image of $C_i$ is finite. Define $R = \max_{x \in \langle \bar{g}_1\rangle \cup \dots \cup \langle\bar{g}_k\rangle}l(x)$ and $\delta_k$ the hyperbolicity constant of $G_k$.  Take an integer $N$ larger than $ \max_{i \leq k +1}2\rho_i( l(\bar{g}_i))$, $k \delta_k$ and $2R$. \\

We consider $M$ the ball of radius $N$ in $G_k$. We apply the previous proposition ; we find $\pi_{k+1} : G_k \to G_{k+1}$ a hyperbolic quotient of $G_k$ injective on $M$ such that every finite order element has odd order, for all $g \in G_{k+1} \setminus\{1\}$, $C_{G_{k+1}}(g)$ is cyclic, and the image of $g_{k+1}$ has finite order and has a unique square root $\sqrt{g_{k+1}}$ of length larger than $\rho_{k+1}( l(\bar{g}_{k+1}))$. Furthermore, since $\pi_{k+1}$ is injective on $M$ which contains all the powers of $\bar{g}_n$ for $n \leq k$,  $\bar{g}_n$ is still finite order and still has square root $\sqrt{\bar{g}_n}$ with $l(\sqrt{\bar{g}_n}) \geq \rho_n( l(\bar{g}_n))$ for $n \leq k$. The square root remains unique by Lemma \ref{unisquare}. \\

We iterate and at the limit we have a sequence $G = G_0 \to_{\pi_1} G_1 \to_{\pi_2} \dots \to_{\pi_n} G_n \to_{\pi_{n+1}} \dots$ satisfying all the conditions of the proposition. In particular, every $g \in G$ has a conjugate in some $C_i$ hence it becomes an element of finite order from step $i$ onwards.
\end{proof}

This construction gives us a sequence $G_0 \to_{\pi_1} G_1 \to_{\pi_2} \dots \to_{\pi_n} G_n \to_{\pi_{n+1}} \dots$ ; we look at the inductive limit $G_\infty$. 

\begin{proposition}
   $G_\infty$ is a torsion lacunary hyperbolic group where every element has odd order and it contains a sequence of elements $\tilde{g}_n$ such that $\tilde{g}_n$ has a unique square root $\sqrt{\tilde{g}_n}$ of length $ l(\sqrt{\tilde{g}_n}) \geq \rho_n( l(\tilde{g}_n))$. There exists an infinite number $\hat{\lambda}$ such that for every nonprincipal ultrafilter $\mathcal{U}$, $G_{\infty}$ is not elementarily equivalent to $B(G_\infty, O_\mathcal{F}^\mathcal{U}(\hat{\lambda}))$.
\end{proposition}

\begin{proof}
According to the previous proposition, every $g \in G$ is eventually sent to a finite order element hence $G_\infty$ is a torsion group, and every $G_k$ has only odd torsion hence every element of $G_\infty$ has odd order.  We take $\tilde{g}_n$ the image in $G_\infty$ of the sequence of elements given by the previous proposition ; their unique square root has length larger than $\rho_n(l(\tilde{g}_n))$. This also implies that there is no bounded subsequence of $\tilde{g}_n$ (otherwise there would be a bounded subsequence of their square roots by uniqueness), hence $ l(\tilde{g}_n)$ tends to $+ \infty$. Finally, $G_\infty$ is the direct limit of a sequence of $\delta_n$-hyperbolic groups with an injectivity radius $r_n$ such that $\delta_n = o(r_n)$, so by a characterization of Ol'shanskii-Osin-Sapir (from \cite[Theorem 3.3]{OlshanskiiOsinSapir2009} ) , it is lacunary hyperbolic.

Look at the sentence $\varphi = (\forall X \exists Y \space X= Y^2)$. Every element $g \in G_\infty$ has odd order $m$ so $(g^{(m+1)/2})^2 = g$ hence $G_\infty \models \varphi$. Now take $\hat \lambda = (l(\tilde{g}_n))$, which is infinite ; then $(\tilde{g}_n)_{n \in \mathbb{N}} \in B(G_\infty, O_\mathcal{F}^\mathcal{U}(\hat{\lambda}))$, but $(l(\tilde{g}_n))_{n \in \mathbb{N}} = o_\mathcal{F}^\mathcal{U}((l(\sqrt{\tilde{g}_n}))_{n \in \mathbb{N}})$ hence $(\sqrt{\tilde{g}_n})_{n \in \mathbb{N}} \notin B(G_\infty, O_{\mathcal{F}}^\mathcal{U}(\hat{\lambda}))$. Since $\sqrt{\tilde{g}_n}$ is the only square root of $\tilde{g}_n$ for a given $n$,  $(\tilde{g}_n)_{n \in \mathbb{N}}$ does not have a square root in $B(G_\infty, O_\mathcal{F}^\mathcal{U}(\hat{\lambda}))$ and $B(G_\infty, O_\mathcal{F}^\mathcal{U}(\hat{\lambda})) \not\models \varphi$.
\end{proof}

Note that this is a positive sentence, so in this case the principal hulls and the group do not share the same positive theory.

\begin{remark}
    We do not control the length of $g_{n+1}$ while constructing $G_n$, hence we cannot ensure that $\tilde{g}_n^{(m_n+1)/2}$ will be larger than $\tilde{g}_{n+1}$, so this does not a priori constitute a regular counterexample.
\end{remark}

\begin{proof}[Proof of \Cref{acylindrical}]
    We do not add roots to elements by taking a free product with $\mathbb{Z}$ ; so if we look at $\varphi'(x) = \exists y,  x = y^2$, for $G_\infty * \mathbb{Z}$,  then $(G_\infty * \mathbb{Z})^\mathcal{U} \models \varphi'((\tilde{g}_n)_{n \in \mathbb{N}})$ yet $B(G_\infty * \mathbb{Z}, O_\mathcal{F}^\mathcal{U}(\hat{\lambda})) \not\models\varphi'((\tilde{g}_n)_{n \in \mathbb{N}})$.
\end{proof}
\end{section}
\begin{section}{Limit groups and the relative shortening argument}

We fix a torsion-free non-elementary hyperbolic group $G$ and a nonprincipal ultrafilter $\mathcal{U}$. To prove the positive elementary boundedness of hyperbolic groups, we will obtain solutions that live in a group $L$, which will contain a subgroup $P$ representing the parameters, and we will send them to $G$ through a sequence of morphisms $h_n$. We will then need a tool to shorten this sequence of morphisms and obtain short solutions in the group $G$. We will furthermore ask this sequence to be discriminating :

\begin{definition}
Let $\Gamma$ be a finitely generated group, and $h_n : \Gamma \to G$ a sequence of morphisms. The \emph{stable kernel} of $h_n$ is the set :    $$\ker_\mathcal{U} (h_n) = \{ x \in \Gamma \mid \forall^\mathcal{U} n \in \mathbb{N}, h_n(x)=e\} $$ This is a normal subgroup of $\Gamma$. A sequence $h_n$ is \emph{discriminating} if its stable kernel is trivial.
\end{definition}

The following corollary will allow us to obtain a discriminating sequence of short morphisms after passing to a quotient :

\begin{corollary}
    \label{shorteningcorollary2}
    Let $L$ be a finitely generated group and $h_n : L \to G$ be a sequence of morphisms. Fix a finitely generated subgroup $P \subseteq L$ with finite generating set $S_P$, and $S$ a finite generating set of $L$ containing $S_P$. Then, there exists a limit quotient $\pi : L \to Q$ and a discriminating sequence $h'_n : Q \to G$ such that $h'_n \circ \pi (g) = h_n(g)$ for $\mathcal{U}$-almost all $n$ and all $g \in P$. Furthermore, $Q$ is freely indecomposable relative to $\pi(P)$,  and there exists $C \in \mathbb{N}$ such that $l^\mathcal{U}(h'_n(\pi(S))) \leq C \max(l^\mathcal{U}(h'_n(\pi(S_P))), 1)$.
\end{corollary}

This corollary is the main result of this section. It is a consequence of the relative shortening argument on torsion-free hyperbolic groups. The usual framework for this kind of argument is that of $G$-limit groups :

\begin{definition}Let $L$ be a finitely generated group. We say that $L$ is a \emph{$G$-limit group} if there exists a finitely generated group $\Gamma$ and a sequence of morphisms $h_n : \Gamma \to G$ such that $L$ is isomorphic to $\Gamma/\ker_\mathcal{U}(h_n)$.
\end{definition}

To prove \cref{shorteningcorollary2}, we can always quotient by the stable kernel of the sequence $h_n$ first, hence we can assume that $L$ is $G$-limit ; the sequence $h_n$ induces a sequence of morphisms on the quotient by equational noetherianity. Then, to prove the corollary, it is enough to shorten the length of the images of a generating set of a $G$-limit group $L$ relative to those of a generating set of the parameter subgroup $P$. 

\subsection{Limit groups and strictly discriminating morphisms}

We now develop the framework of $G$-limit groups, the main groups with which we will work in the next two sections. We refer to \cite{OuldHoucine2007LimitGroups} or \cite{GrovesWilton2018} for general references on limit groups over equationally noetherian groups. The following proposition is for instance proved in \cite[Theorem 2.1]{OuldHoucine2007LimitGroups}.

\begin{proposition}\label{limgpdef}
        Given a torsion-free hyperbolic group $G$ and a finitely generated group $L$, the following three assertions are equivalent :
        \begin{enumerate}
        \item $L$ is a $G$-limit group ;
            \item There exists a discriminating sequence $h_n : L \to G$ ;
            \item $L$ is fully residually $G$, which means that for every finite set $A \subseteq L \setminus \{1\}$, there is a morphism $ f: L \to G$ such that $f(a) \neq 1$ for all $a \in A$.

        \end{enumerate}
        If $h_n : \Gamma \to G$ is a sequence of morphisms such that $L$ is isomorphic to $\Gamma/\ker_\mathcal{U}(h_n)$, we say that the sequence $(h_n)$ realizes $L$ as a $G$-limit group.\end{proposition}

Equational noetherianity is needed at several points to show this equivalence, as well as the following proposition :

\begin{proposition}
   \label{limgpultrapower}
    Let $L$ be a $G$-limit group realized by a discriminating sequence $h_n : L \to G$. Then $h : L \to G^\mathcal{U}$ which sends $g \in L$ to $(h_n(g))_{n \in \mathbb{N}} \in G^\mathcal{U}$ is an injective morphism. Conversely, if $L$ is a finitely generated group such that there exists an injective morphism $h : L \to G^\mathcal{U}$, then there exists a discriminating sequence $h_n : L \to G$ such that for all $g \in L$, $h(g) = (h_n(g))_{n \in  \mathbb{N}}$ - in particular, $L$ is a limit group.
\end{proposition}
\begin{proof}
    The direct implication is straightforward : $h$ is injective because $h_n$ is discriminating. For the converse implication, we need to use the equational noetherianity of $G$. If we take a presentation of $L = \langle S \mid (\omega_i(S))_{i \in \mathbb{N}} \rangle$ where $\Sigma(\mathbf{X}) = \bigwedge_{i\in \mathbb{N}} \omega_i(S)$ is an infinite system of equations, there exists $\Sigma'$ a finite subsystem of $\Sigma$ which is equivalent to $\Sigma$ in $G$. Then, $h(S) = \{ \hat{s}_1, \dots, \hat{s}_k \}$ satisfies $\Sigma'$ hence $s_{1,n}, \dots, s_{k,n}$ must satisfy $\Sigma'$ for $\mathcal{U}$-almost all $n$, which implies that they satisfy $\Sigma$ by equational noetherianity. We can therefore define morphisms $h_n : L \to G$ which send $s_i$ to $s_{i,n}$ for $\mathcal{U}$-almost all $n$, and extend this sequence arbitrarily on the remaining $n$. The fact that $h$ is injective implies that this is a discriminating sequence.
\end{proof}
This proposition implies in particular that if $G$ is torsion-free hyperbolic, limit groups of $G$ are torsion-free CSA, using \Cref{remarkCSA}.

\begin{remark}
    \Cref{limgpultrapower} implies that all limit groups can be embedded into a principal hull : if $S = (s_1, \dots, s_n)$ generates $L$ it is enough to take $\hat{\lambda}$ such that $l^\mathcal{U}(h_n(s_i)) \in o^\mathcal{U}(\hat{\lambda})$ and we will have $h(L) \subseteq B(G, o^\mathcal{U}(\hat{\lambda}))$.
\end{remark}

\begin{definition}
    Let $G$ be a torsion-free hyperbolic group, $L$ be a $G$-limit group and $h_n : L \to G$ a sequence of morphisms. We say that $h_n$ is strictly discriminating if for every sequence $\tau_n \in Aut(L)$, $h_n \circ \tau_n$ is discriminating. \\
    
    If we let $P$ be a subgroup of $L$, we define $Aut_P(L)$ to be the set of automorphisms of $L$ whose restriction to $P$ is the identity. Then, we say that $h_n$ is strictly discriminating relative to $P$ if for all sequence $\tau_n \in Aut_P(L)$, $h_n \circ \tau_n$ is discriminating.
\end{definition}
In the next subsection, we will shorten morphisms by composing them with a sequence of automorphisms of $L$ ; then, the existence of strictly discriminating sequences is what allows us to do so while keeping a discriminating sequence. We need the following theorem - see \cite[Theorem 1.12]{SelaVII} - to show the existence of strictly discriminating morphisms. 
\begin{theorem}[Descending chain condition] \label{DCC}
        Let $L$ be a $G$-limit group, and $$L = L_0 \to L_1 \to \dots \to L_i \to \dots$$
        be an infinite sequence of epimorphisms between $G$-limit groups. Then for $i$ large enough, they are isomorphisms.
    \end{theorem}
\begin{corollary}
  \label{strictlydiscexists}
    
    Let $L$ be a $G$-limit group, $P$ a finitely generated subgroup of $L$, and $h_n : L \to G$ a discriminating sequence. Then there exists $\pi : L \to Q$ a limit quotient of $L$ such that $\pi_{|P}$ is injective, $Q$ is freely indecomposable relative to $\pi(P)$ and $\tilde{h}_n : Q \to G$ is a strictly discriminating sequence relative to $\pi(P)$ such that for $g \in P$, for $\mathcal{U}$-almost all $n$, $h_n(g) = \tilde{h}_n \circ \pi(g)$. 
\end{corollary}

\begin{proof}
If we assume that $h_n$ is not strictly discriminating relative to $P$, we can find automorphisms $\tau_n \in Aut_P(L)$ such that $h_n \circ \tau_n$ isn't discriminating ; we then quotient by $\ker_\mathcal{U}(h_n \circ \tau_n)$ and we obtain a proper limit quotient $\pi_1 : L \to L_1$. Note that for any $g \in P\setminus\{1\}$, $h_n \circ \tau_n(g) = h_n(g) \neq 1$ for $\mathcal{U}$-almost all $n$ since $h_n$ is discriminating, hence $g \notin \ker_\mathcal{U}(h_n \circ \tau_n)$ and the quotient is injective on $P$. \\

Then, $h_n \circ \tau_n$ factors through $\pi_1$ for $\mathcal{U}$-almost all $n$. Indeed, according to \Cref{eqnoethquot}, there exists a finite system of equations $\Sigma(S) := (\bigwedge_{i =1}^m w_i(S)=1)$ with $w_i \in \ker(\pi_1)$ such that a morphism $f$ defined on $L$ induces a morphism on the quotient if and only if $w_1(S), \dots, w_m(S) \in \ker(f)$ ; this property holds on $h_n \circ \tau_n$ for $\mathcal{U}$-almost all $n$ by definition of $\ker_\mathcal{U}(h_n \circ \tau_n)$. This induces a discriminating sequence $h_{n,1} : L_1 \to G$ such that $h_{n,1}(\pi_1(g)) = h_n(g)$ for $g \in P$. \\

If $(h_{n,1})$ is not strictly discriminating relative to $\pi_1(P)$, we find $\tau_{n,1}$ such that $\ker_{\mathcal{U}}(h_{n,1} \circ \tau_{n,1})$ is nontrivial and we can reiterate this process. We obtain a discriminating sequence $h_{n,k} : L_k \to G$ after the step $k$ ; then, we can iterate this process as long as the sequence $(h_{n,k})$ is not strictly discriminating. The descending chain condition implies that we can't iterate an infinite number of times, since every quotient is proper ; hence we eventually find a quotient $\pi : L \to Q$ and a strictly discriminating sequence $\tilde{h}_n : Q \to G$ relative to $\pi(P)$ with $\tilde{h}_n(\pi(g)) = h_n(g)$ for all $g \in P$. \\

If the group $Q$ is not freely indecomposable relative to $\pi(P)$, by taking the relative Grushko decomposition of $Q$ and grouping the factors which do not contain $\pi(P)$, we obtain $Q = Q_1 * Q_2$ such that $\pi(P) \subseteq Q_1$ and $Q_1$ is freely indecomposable relative to $\pi(P)$. This gives us a quotient map $\pi' : Q \to Q_1$ injective on $\pi(P)$ such that $\tilde{h}_n$ is defined on $Q_1$ (and realizes $Q_1$ as a $G$-limit group). Then $\tilde{h}_n$ remains strictly discriminating on $Q_1$ - because any automorphism of $Q_1$ fixing $\pi(P)$ can be extended to $Q$ by extending it as the identity of $Q_2$.
\end{proof}

\subsection{The relative shortening argument}

In this subsection, we develop the relative shortening argument on $G$-limit groups. We recall the notations defined in the preliminary section : given a group $G$, we denote its asymptotic cones by $(Con_G^\mathcal{U}(\hat{o}, \hat{\lambda}),d)$ ; if a group $L$ with a generating set $S$ has a sequence of actions on a metric space $ \alpha_n :L \curvearrowright (X,d)$, we denote its minimal displacement for this action by $\left\lVert L \right\rVert^\mathcal{U}_{X}$ ; for an element $g \in L$, we denote its minimal displacement by $\left\lVert g \right\rVert^\mathcal{U}_{X}$. \\

Let $G$ be a torsion-free non-elementary hyperbolic group, and $L$ be a $G$-limit group realized by some discriminating sequence $h_n : L \to G$. It acts naturally on $G^\mathcal{U}$, so we define $\hat{o} \in G^\mathcal{U}$ a minimally displaced point for the action of $L$. Then for any infinite number $\hat{\lambda} \in \mathbb{N}^\mathcal{U}$ such that $\left\lVert L \right\rVert^\mathcal{U}_X \in O^\mathcal{U}(\hat{\lambda})$, $L$ acts on the asymptotic cone $Con^\mathcal{U}_G(\hat{o}, \hat{\lambda})$. Furthermore, if $\left\lVert L \right\rVert^\mathcal{U}_X$  is infinite, then $L$ acts on $Con^\mathcal{U}_G(\hat{o}, \left\lVert L \right\rVert^\mathcal{U}_X)$ without global fixed point. We define what it means for this action to be short.

\begin{definition}
       \label{defshort}
        Suppose that a group $L$ with a generating set $S_L$ acts on a metric space $(X, d)$. Let $P$ be a finitely generated subgroup of $L$. We say that the action is short if $\inf_{o\in X}\max_{s \in S_L} d(o, s.o) \leq \inf_{o\in X}\max_{s \in S_L} d(o, \tau(s).o)$ for every automorphism $\tau$ of $L$. We say it is short relative to $P$ if this holds for all automorphisms $\tau \in Aut_P(L)$ .
        \end{definition}
Note that if $(X, d)$ is such that $d$ takes values in $\mathbb{N}$, the infima in \Cref{defshort} are in fact minima.
    
The following proposition is standard (see \cite[Lemma 4.2, 4.5, 4.7, 4.19]{Perin2008}).

\begin{proposition}\label{limacttree}
        Let $G$ be a torsion-free hyperbolic group. Let $L$ be a $G$-limit group with a finite generating set $S$ and $h_n$ a discriminating sequence realizing $L$ as a $G$-limit group. Let $\hat{o} \in X^\mathcal{U}$. Let $\hat{\lambda} \in \mathbb{N}^\mathcal{U}$ be an infinite element such that $\max_{s \in S} d^\mathcal{U}(\hat{o}, s\hat{o}) \in O^\mathcal{U}(\hat{\lambda})$. Then, the action of $L$ on $Con^\mathcal{U}_G(\hat{o}, \hat{\lambda})$  is  superstable, the arc stabilizers are abelian and the tripod stabilizers are trivial. \end{proposition}

    When $\hat{\lambda} = \left\lVert L \right\rVert^\mathcal{U}_X$, and $\hat{o}$ is a minimally displaced point for the action of $L$, this statement is what allows us to use the Rips machine and decompose the action of $L$ on $(Con_G^\mathcal{U}(\hat{o}, \hat{\lambda}),d)$, which is essential for the shortening argument. We will only use the relative version of the action-shortening argument, adapted from \cite[Theorem 4.28]{Perin2008} :

\begin{theorem} \label{Ripsshort}
    Let $L$ be a non-cyclic torsion-free finitely generated group whose finitely generated solvable subgroups are free abelian, and $P$ a finitely generated subgroup of $L$ such that $L$ is freely indecomposable relative to $P$. Suppose that there exists a sequence of actions $\alpha_n$ of $L$ on the Cayley graph $(X,d)$ of a hyperbolic group $G$, and that the induced action on $(X^\mathcal{U}, d^\mathcal{U})$ is such that $\left\lVert L \right\rVert^\mathcal{U}_X$ is an infinite element of $\mathbb{N}^\mathcal{U}$, and take $(o_n)$ a sequence of minimally displaced points for $\alpha_n$. Then $L$ acts non-trivially on an asymptotic cone $Con^\mathcal{U}(\hat{o}, \left\lVert L \right\rVert^\mathcal{U}_X)$, which is a real tree with basepoint $\hat{o}$.
    
    Assume furthermore that this action of $L$ on $T$ is superstable, with trivial tripod stabilizers, abelian arc stabilizers, that $P$ fixes a point of $T$ and that any nontrivial arc stabilizer contains an element $g \in L$ such that for $\mathcal{U}$-almost all $n$, $\alpha_n(g)$ acts hyperbolically on $X$ with translation length at least $12\delta$. Then $\alpha_n$ is not short relative to $P$ for $\mathcal{U}$-almost all $n$.
\end{theorem}
    We will use it to prove the following formulation of the relative morphism-shortening argument.
    \begin{theorem} \label{relshort}
        Let $L$ be a non-cyclic $G$-limit group realized by a discriminating sequence $(h_n)$, and $(X,d)$ the Cayley graph of $G$ on which $L$ acts via $(h_n)$. Suppose that there exists a finitely generated subgroup $P \subseteq L$ with generating set $S_P$ such that $L$ is freely indecomposable relative to $P$. Let $\left\lVert P \right\rVert^\mathcal{U}_{X}$ be the minimal displacement of $P$ (relative to $S_P$). Suppose furthermore that $\left\lVert P \right\rVert^\mathcal{U}_{X}  \in o^\mathcal{U}(\left\lVert L \right\rVert^\mathcal{U}_{X})$, and that $\left\lVert L \right\rVert^\mathcal{U}_{X}$ is infinite. Then the action of $L$ on $(X, d)$ given by $h_n$ is not short relative to $P$ for $\mathcal{U}$-almost all $n$.
    \end{theorem}
This is stronger than Perin's formulation, essentially because we only ask that $\left\lVert P \right\rVert^\mathcal{U}_{X} \in o(\left\lVert L \right\rVert^\mathcal{U}_{X})$, and we prove that it implies that $P$ fixes a point in the asymptotic cone.
    \begin{proof}
        We need to apply Theorem \ref{Ripsshort} on the action of $L$ on $(X^\mathcal{U}, d^\mathcal{U})$ with basepoint $\hat{o}$. Apply Proposition \ref{powertrlength} with $R = 12\delta$. If we take $g \in Fix(I) \setminus  \{1\}$ where $I$ is an arc in the asymptotic cone, then $h_n(g)^{M_{12\delta}}$ has translation length at least $12\delta$ for $\mathcal{U}$-almost all $n$. Virtually solvable subgroups of $G$-limit groups are free abelian, according to \Cref{solvsubCSA}. We are going to prove that $P$ fixes a point in $Con^\mathcal{U}_G(\hat{o}, \left\lVert L \right\rVert^\mathcal{U}_X)$; all the other assumptions are satisfied according to \Cref{limacttree}. \\
        
        Suppose by contradiction that $P$ does not fix any point in the asymptotic cone. Since $P$ is finitely generated, there exists $g \in P$ loxodromic for this action. Let $x_n$ be a point minimally displaced by $P$ for its action on $X$ given by $h_n$. Denote by $l_P(g)$ the word length of $g$ for the generating system $S_P$, and let $h_n(g) = g_n$. \\
        
       Let $m_n\in X$ be a point minimally displaced by $g_n$. First, we know that  $(d(m_n, g_nm_n ))_{n \in \mathbb{N}} \leq (d(x_n, g_nx_n))_{n \in \mathbb{N}} \leq  l_P(g)\left\lVert P \right\rVert^\mathcal{U}_{X,S_P}$ hence $(d(m_n, g_nm_n)) \in o^\mathcal{U}(\left\lVert L \right\rVert^\mathcal{U}_X )$. We then show that $\left\lVert L \right\rVert^\mathcal{U}_X \in o^\mathcal{U}(d(o_n, m_n)).$  If it is not true, then $d(o_n, m_n) \in O^\mathcal{U}(\left\lVert L \right\rVert^\mathcal{U}_X)$, and $m_n$ defines a point in the asymptotic cone $Con^\mathcal{U}_G(\hat{o}, \left\lVert L \right\rVert^\mathcal{U}_X)$ . However, by minimality, $d(m_n, g_nm_n) \leq d(x_n, g_nx_n) \in o^\mathcal{U}(\left\lVert L \right\rVert^\mathcal{U}_X)$, so $g$ would fix $\hat{m}$, which is impossible. We conclude that $(d(m_n, g_nm_n)) \in o^\mathcal{U}(d(o_n, m_n))$. \\
        
        Now we note $m'_n = g_nm_n$ and $o'_n = g_no_n$. Choose four geodesic paths $[m_n, o_n], [m_n, m'_n], [o_n, o'_n], [m'_n, o'_n]$  (such that $g_n[m_n, o_n]=[m'_n, o'_n]$) and let  $Z_n = [m_n, o_n] \cup [m_n, m'_n]\cup [o_n, o'_n]\cup [m'_n, o'_n]$ be the quadrilateral of $X$ whose sides are those four paths. We show that we can approximate $Z_n$ by a tree. First choose another geodesic path $[o_n, m'_n]$ and look at the triangles $\Delta_1 =[m_n, o_n] \cup [m_n, m'_n]\cup[o_n, m'_n]$ and $\Delta_2 =[o_n, m'_n]\cup [o_n, o'_n]\cup [m'_n, o'_n]$. Then, there exist two tripods $T_1, T_2$ and comparison maps $p_i$ from $\Delta_i$ to $T_i$ whose restriction to every side is an isometry, and such that $d(z, z') \leq d(p_i(z), p_i(z')) + 4 \delta$ (\cite[Chapter 1, Section 3]{CoornaertDelzantPapadopoulos1990}). We identify $p_1([o_n, m'_n])$ and $p_2([o_n, m'_n])$ and we obtain a tree $T(Z_n) = T_1 \cup T_2$. Hence we obtain two maps $p_1 : \Delta_1 \to T(Z_n)$ and $p_2 : \Delta_2 \to T(Z_n)$ whose restriction to each side of their respective $\Delta_i$ is an isometry. This implies in particular that they agree on $[o_n, m'_n]$.  For $i, j \in \{1,2\}$ and $(z, z') \in \Delta_i \times \Delta_j$, we have $d(z, z') \leq d(p_i(z), p_j(z')) + 8 \delta$ : this is true if $i = j$ and otherwise we find a point $p_1(z'') = p_2(z'')$ in $[p_i(z), p_j(z')]$ such that $z'' \in [o_n, m'_n]$ and we apply a triangle inequality. \\
        
        Since $d(m_n, m'_n) \in o^\mathcal{U}(d(o_n, m_n))$ and $d(o_n, o'_n) \in O^\mathcal{U}(\left\lVert L \right\rVert^\mathcal{U}_X)$ the segments $p_1([m_n, o_n])$ and $p_2([m'_n,o'_n])$ are much longer than $p_1([m_n, m'_n])$ and $p_2([o_n, o'_n])$ for $\mathcal{U}$-almost all $n$ ; we fix such an integer $n$. Then $p_1([m_n, o_n])$ and $p_2([m'_n,o'_n])$ must share a long segment in $T(Z_n)$ ; call it $[u_n, v_n]$, taken maximally such that $u_n \in p_1([m_n, m'_n])$ and $v_n \in p_2([o_n, o'_n])$. \\

Let $z_n$ be a preimage of $v_n$ in $[m_n, o_n]$ under $p_1$. Let $z'_n = g_nz_n$. Notice that $d(v_n, p_2(o_n)) \leq d(p_2(o_n), p_2(o'_n))$ since $v_n$ lies on $p_2([o_n, o'_n])$ so $d(z_n, o_n) \leq d(o_n, o'_n) \in O^\mathcal{U}(\left\lVert L \right\rVert^\mathcal{U}_X)$ since $p_1$ and $p_2$ coincide on $o_n$ and are isometries on the corresponding sides ; and that is true for $\mathcal{U}$-almost all $n$, hence $(z_n)$ represents a point $\hat{z}$ in the asymptotic cone $Con^\mathcal{U}_G(\hat{o}, \left\lVert L \right\rVert^\mathcal{U}_X)$. Furthermore $d(z_n, o_n) \leq d(o_n, o'_n)$ implies $d(z'_n, o'_n) \leq d(o_n, o'_n)$, hence $d(p_2(z'_n), p_2(o'_n)) \leq d(p_2(o_n), p_2(o'_n)) < d(u_n, p_2(o'_n))$ - hence $p_2(z'_n)$ cannot be on $[u_n, p_2(m'_n)]$ for $\mathcal{U}$-almost all $n$, otherwise its distance to $p_2(o'_n)$ would be at least $d(u_n, p_2(o'_n))$.  \\
        
We compute an upper bound on the displacement of $z_n$ by $g_n$ to show that $g$ fixes $\hat{z}$ in the asymptotic cone. Since $g_n$ is an isometry, $d(m_n, z_n) = d(m'_n, z'_n)$. It implies $d(p_1(m_n), v_n) = d(p_2(m'_n), p_2(z'_n))$ ; therefore we have :
$$
\begin{aligned}
& |d(u_n,v_n)-d(u_n,p_2(z'_n))| \\
&\qquad = |[d(u_n,v_n)-d(p_1(m_n),v_n)]
 -[d(u_n,p_2(z'_n))-d(p_2(m'_n),p_2(z'_n))]| \\
&\qquad = |d(p_2(m'_n),u_n)-d(u_n,p_1(m_n))| \\
&\qquad \leq d(m'_n,m_n)
\end{aligned}
$$
However $|d(u_n, v_n) - d(u_n, p_2(z'_n))|=d(v_n, p_2(z'_n))$ since $T(Z_n)$ is a tree. Hence $z_n$ and $z'_n$ are at a distance at most $d(m'_n, m_n)+8\delta$ in $X$, for $\mathcal{U}$-almost all $n$. This proves that $g$ fixes $\hat{z}$ in the asymptotic cone, which is a contradiction.  \\
        
\end{proof}

We will prove the main theorem of this section by using the following corollary of the shortening argument.

\begin{corollary}
\label{shorteningcorollary} Let $L$ be a $G$-limit group realized by a discriminating sequence $(h_n)$. Fix a finitely generated subgroup $P \subseteq L$. Then there exists a quotient $\pi : L \to Q$ injective on $P$ and a discriminating sequence $\tilde{h}_n : Q \to G$ such that $\tilde{h}_n \circ \pi (g) = h_n(g)$ for all $g \in P$ and $\mathcal{U}$-almost all $n$, and there exists $C \in \mathbb{R}$ such that $\left\lVert Q \right\rVert^\mathcal{U}_{X} \leq C \max(\left\lVert P\right\rVert^\mathcal{U}_{X}, 1)$. Furthermore, $Q$ is freely indecomposable relative to $\pi(P)$.
\end{corollary}
\begin{proof}
    First note that we can assume $P$ to be nontrivial, otherwise it is enough to take $ Q = \{1\}$. Then, according to Corollary \ref{strictlydiscexists}, there exists a quotient $\pi : L \to Q$ injective on $P$ and such that $Q$ is freely indecomposable relative to $\pi(P)$, and a strictly discriminating sequence $h'_n : Q \to G$ relative to $\pi(P)$ such that $h'_n \circ \pi (g) = h_n(g)$ for all $g \in P$. We then take $\tau_n \in Aut_{\pi(P)}(Q)$ such that $\tilde{h}_n = h'_n \circ \tau_n$ is short. It remains discriminating since $h'_n$ is strictly discriminating relative to $\pi(P)$. \\
    
    We first treat the case where $Q$ is infinite cyclic ; then, we take $g \in Q$ generating $Q$ and $P$ is nontrivial hence it is generated by $g^k$ for a $k \in \mathbb{N}$. Then $\triplenorm{h'_n(g^k)} = k \triplenorm{h'_n(g)}$ for all $n$, and $\left\lVert P \right\rVert^\mathcal{U}_{X} \geq k\triplenorm{g} \geq k (tl(g) - 16 \delta) \geq k(\left\lVert Q \right\rVert^\mathcal{U}_{X}- 16 \delta)$ (assuming that we take $(g)$ and $(g^k)$ as generating systems of $Q$ and $P$ respectively). If $Q$ is not cyclic, either $\left\lVert Q \right\rVert^\mathcal{U}_{X}$ is bounded, and the statement is immediate ; or Theorem \ref{relshort} implies that $\left\lVert\pi(P) \right\rVert^\mathcal{U}_{X} \notin o^\mathcal{U}(\left\lVert Q \right\rVert^\mathcal{U}_{X})$ for the actions of $Q$ and $\pi(P)$ induced by $\tilde{h}_n$. Hence there exists $C > 0$ such that $\left\lVert Q \right\rVert^\mathcal{U}_{X} \leq C \max(\left\lVert P\right\rVert^\mathcal{U}_{X}, 1)$, which proves the corollary.
\end{proof}

    \subsection{Modifying the minimally displaced point}
    
    There is a complication in using the shortening argument to prove elementary boundedness : the shortening argument allows us to consider only limit groups with short minimal displacement, but elementary boundedness requires short word length. In this subsection, we give a technical argument which we will use to bring any minimally displaced point of a limit group or its parameter subgroup closer to the identity, allowing us to relate the minimal displacement and the word length by conjugating by this minimally displaced point. We will use the following result as a black box (see \cite[Lemma 5.25]{Perin2008}) : 
    \begin{proposition}\label{axistl}
       Let $G$ be a torsion-free hyperbolic group. Let $\hat{a}=(a_n)_{n \in \mathbb{N}} \in G^\mathcal{U}$ a nontrivial element acting on some asymptotic cone $Con^\mathcal{U}_G(\hat{o}, \hat{\lambda})$ such that $tl(a_n) \geq 12\delta$ for $\mathcal{U}$-almost all $n$. Suppose that there is a segment $I = [\hat{x}_1, \hat{x}_2]$ in the asymptotic cone such that $\hat{a} \in Fix(I)$. Then for any $\varepsilon > 0$, for $\mathcal{U}$-almost every $n$, there exists an integer $k_n$ such that :$$d(x_{1,n}, a_n^{k_n}x_{2,n}) \leq \varepsilon \lambda_n$$\end{proposition}

\begin{corollary}\label{shortconj}
    Let $G$ be a torsion-free hyperbolic group and $X$ its Cayley graph. Let $\hat{\mathbf{w}} = (\hat{w}_1, \dots, \hat{w}_m) \in G^\mathcal{U}$ and $\hat{x}_1, \hat{x}_2 \in G^\mathcal{U} \subseteq X^\mathcal{U}$ such that $d^\mathcal{U}(\hat{x}_i, \hat{w_j} \hat{x}_i) \in o^\mathcal{U}(d^\mathcal{U}(\hat{x}_1, \hat{x}_2))$ for $1 \leq j \leq m$ and $i \in \{1, 2\}$. Then there exists $\hat{z}\in G^\mathcal{U}$ such that $\hat{z}$ commutes with every $\hat{w}_j$ and $d^\mathcal{U}(\hat{x}_1, \hat{z}\hat{x}_2) \in O^\mathcal{U}(\max_{1 \leq j \leq m}d^\mathcal{U}(\hat{x}_i, \hat{w_j}\hat{x}_i))$ for $i=1$ or $i=2$. 
\end{corollary}
    \begin{proof}
       First note that if $\hat{\mathbf{w}}$ is trivial, the statement is immediate : it is enough to take $z_n$ which sends $x_{2,n}$ to $x_{1,n}$. We now assume that the $\hat{w}_i$ are not trivial. We will use the following lemma which shows that the $\hat{w}_i$ commute : \begin{lemma}
            \label{paramètrescommutent}
              Let $G$ be a torsion-free hyperbolic group and $X$ its Cayley graph. Let $\hat{\mathbf{w}} = (\hat{w}_1, \dots, \hat{w}_m) \in G^\mathcal{U} \setminus \{1\}$. Assume that there exists $\hat{x}_1, \hat{x}_2 \in X^\mathcal{U}$ such that $d^\mathcal{U}(\hat{x}_i, \hat{w_j} \hat{x}_i) \in o^\mathcal{U}(d^\mathcal{U}(\hat{x}_1, \hat{x}_2))$ for $1 \leq j \leq m$ and $i \in \{1, 2\}$. Then for all $1 \leq j,j' \leq m$, $[\hat{w}_{j}, \hat{w}_{j'}] = 1$.
        \end{lemma}\begin{proof}
            We look at the cone $C =Con^\mathcal{U}_G(\hat{x}_1, d^\mathcal{U}(\hat{x}_1, \hat{x}_2))$. Each element $\hat{w_j}$ acts on this cone, and they fix $\hat{x}_1$ and $\hat{x}_2$, so they fix pointwise $[\hat{x}_1, \hat{x}_2]$. Let $L =\langle  \hat{w}_1, \dots, \hat{w}_m \rangle \subseteq G^\mathcal{U}$ ; it is a finitely generated subgroup of the ultrapower of $G$ hence it is $G$-limit. There is a discriminating sequence $h_n : L \to G$ realizing $L$ as a limit group, and such that $h_n(\hat{w}_j) = w_{j,n}$ for $1 \leq j \leq m$ and $\mathcal{U}$-almost all $n$, according to Proposition \ref{limgpultrapower}. Then for the action of $L$ on the Cayley graph $X$ of $G$, we have  $\left\lVert L \right\rVert^\mathcal{U}_{X,S} \in O^\mathcal{U}(d^\mathcal{U}(\hat{x}_1, \hat{x}_2))$. Therefore $L$ acts on $C$, and we can apply Proposition \ref{limacttree} which tells us that the stabilizers of segments in $C$ are abelian. Hence for all $1 \leq i,j \leq m$, we have $[\hat{w}_i, \hat{w}_j] = 1$ so $[w_{i,n}, w_{j,n}] = 1$ for $\mathcal{U}$-almost all $n$.\end{proof}

This lemma implies that the subgroup generated by the $w_{i,n}$ is abelian for $\mathcal{U}$-almost all $n$, therefore it is cyclic generated by some $a_n$. We prove that, since each $w_{i,n}$ is a power of $a_n$ for $\mathcal{U}$-almost all $n$, and $G$ is torsion-free hyperbolic, the displacement of $\hat{a}$ is controlled by the displacement of $\hat{w}_i$. According to \Cref{stablenormtranslationlength}, $tl(g) \leq \triplenorm{g} + 16 \delta$ and $\triplenorm{g} \leq tl(g)$. Hence if $w_n = a_n^{k_n}$, this implies $tl(w_n) \geq |k_n| \triplenorm{a_n} \geq |k_n|(tl(a_n) - 16\delta)$, or equivalently $tl(a_n) \leq (tl(w_n)/|k_n| + 16 \delta)$. Now, if we apply Proposition \ref{powertrlength} with $R = 12\delta$, there exists $M \in \mathbb{N}$ such that $tl(w_{i,n}^M) \geq 12 \delta$ and $tl(a_n^M) \geq 12\delta$ for all $i$ and $\mathcal{U}$-almost all $n$. Given any element $g \in G$ such that $g \neq e$, we define its axis $Ax(g)$ as the union of all bi-infinite geodesics $\gamma$ of $X$ which are at finite Hausdorff distance from $\{g^nx | n \in \mathbb{Z}\}$ for all $x \in X$. Fix any $1 \leq i \leq m$ ; since $w_{i,n}^M$ is a power of $a_n^M$, they have the same axis, hence for any $x \in X$, we have $d(x, a_n^Mx) \leq 2 d(x, Ax(a_n^M)) + tl(a_n^M) + 28 \delta \leq 2d(x, Ax(w_{i,n}^M)) + tl(w_{i,n}^M) + 44 \delta$ by \cite[Proposition 3.11]{Perin2008}. Finally we apply \cite[Proposition 3.13]{Perin2008}: it gives us $d(x, Ax(w_{i,n}^M)) \leq  d(x, w_{i,n}^Mx)/2 + 4\delta$. Hence $d(x, a_n^Mx) \leq 2 d(x, w_{i,n}^Mx) + 52 \delta \leq 2Md(x, w_{i,n}x) + 52 \delta$. In particular, the fact that the $\hat{w}_i$ act on $C$ implies that $\hat{a}^M$ acts on $C$. \\
 
Now take $z_n$ the power of $a_n^M$ which minimizes $d(x_{1,n}, z_nx_{2,n})$, and $\hat{z} = (z_n)_{n \in \mathbb{N}} \in G^\mathcal{U}$. Then $\hat{z}$ commutes with each $\hat{w}_j$. Suppose by contradiction that $\max_{1 \leq j \leq m} d^\mathcal{U}(\hat{x}_i, \hat{w_j} \hat{x}_i) \in o^\mathcal{U}(d^\mathcal{U}(\hat{x}_1, \hat{z}\hat{x}_2))$ for $i \in \{1,2\}$. We have shown that this implies $d^\mathcal{U}(\hat{x}_i, \hat{a}^M \hat{x}_i) \in o^\mathcal{U}(d^\mathcal{U}(\hat{x}_1, \hat{z}\hat{x}_2))$, hence $\hat{a}^M$ fixes the segment $[\hat{x}_1, \hat{z}\hat{x}_2]$ in the asymptotic cone.  Hence we can apply \Cref{axistl}, which gives us a sequence $k_n$ such that $d(x_{1,n}, a_n^{Mk_n}z_nx_{2,n}) \leq \varepsilon d(x_{1,n}, z_nx_{2,n})$ which is a contradiction for any $\varepsilon < 1$. Hence we have $d^\mathcal{U}(\hat{x}_1, \hat{z}\hat{x}_2) \in O^\mathcal{U}(\max_{1 \leq j \leq m}d^\mathcal{U}(\hat{x}_i, \hat{w_j}\hat{x}_i))$ for $i=1$ or $i=2$.
\end{proof}
 We will apply Corollary \ref{shortconj} both to bring the minimally displaced point of a limit group $L$ closer to the identity, and in the following context : \begin{corollary}\label{shortminpt}
      Let $G$ be a torsion-free hyperbolic group, $\hat{\mathbf{w}} = \{ w_1, \dots, w_m \} \in G^\mathcal{U}$, $(X,d)$ the Cayley graph of $G$. Then there exists a minimally displaced point $\hat{o} \in X^\mathcal{U}$ for $\hat{\mathbf{w}}$ such that $l^\mathcal{U}(\hat{o}) \in O^\mathcal{U}(l^\mathcal{U}(\hat{\mathbf{w}}))$ if $l^\mathcal{U}(\hat{\mathbf{w}})$ is infinite, or $l^\mathcal{U}(\hat{o}) $ is finite if $l^\mathcal{U}(\hat{\mathbf{w}})$ is finite.\end{corollary}
   \begin{proof}
   Let $\hat{x}$ be a minimally displaced point for $\hat{\mathbf{w}}$. If $l^\mathcal{U}(\hat{x}) \in O^\mathcal{U}(l^\mathcal{U}(\hat{\mathbf{w}}))$, we take $\hat{o} = \hat{x}$. Otherwise, $l^\mathcal{U}(\hat{\mathbf{w}}) \in o^\mathcal{U}(l^\mathcal{U}(\hat{x}))$ ; since $\hat{x}$ is minimally displaced, $\max_{1 \leq i \leq m}d^\mathcal{U}(\hat{w}_i\hat{x}, \hat{x}) \leq l^\mathcal{U}(\hat{\mathbf{w}})$. We apply \Cref{shortconj} with $\hat{x}_1 = 1$ and $\hat{x}_2 = \hat{x}$ so we have $\hat{z}$ which commutes with $\hat{\mathbf{w}}$ and such that $l^\mathcal{U}(\hat{z}\hat{x}) \in O^\mathcal{U}(l^\mathcal{U}(\hat{\mathbf{w}}))$. Finally since $\hat{z}$ commutes with $\hat{\mathbf{w}}$, $\hat{z}\hat{x}$ is a minimally displaced point for $\hat{\mathbf{w}}$, so we can take $\hat{o} = \hat{z}\hat{x}$.\end{proof}
   
 We now prove the main result of this section.

\begin{proof}[Proof of \Cref{shorteningcorollary2}]
  First, if the $h_n$ are not discriminating, we quotient $L$ by $\ker_\mathcal{U}(h_n)$ ; then the $h_n$ factor through that quotient by applying \Cref{eqnoethquot}, and induce a discriminating sequence of morphisms. We then replace $L$ by this quotient and the $h_n$ by the induced sequence. Hence we can assume that $L$ is a limit group and $h_n$ is a discriminating sequence. Let $S$ be a finite generating set of $L$ containing $(S_P)$. We apply \Cref{shorteningcorollary}.  This gives us a limit quotient $\pi : L \to Q$ and a discriminating sequence $\tilde{h}_n : Q \to G$ such that $\tilde{h}_n(\pi(g)) = h_n(g)$ for $g \in P$ and $\mathcal{U}$-almost all $n$. Furthermore, \Cref{shorteningcorollary} also states that there exists $C \in \mathbb{R}$ such that $\left\lVert Q \right\rVert^\mathcal{U}_{X} \leq C \max(\left\lVert\pi(P)\right\rVert^\mathcal{U}_{X}, 1)$. \\
  
  For $n \in \mathbb{N}$, we take $x_n$ a minimally displaced point by $\tilde{h}_n(Q)$. We claim that we can take $x_n$ such that $l(x_n) \leq C' \max(l(\tilde{h}_n(\pi(S_P))), 1)$ for some $C' \in \mathbb{N}$ and $\mathcal{U}$-almost all $n$. For this purpose, we can assume that $l^\mathcal{U}(\tilde{h}_n(\pi(S_P))) \in o^\mathcal{U}(l^\mathcal{U}(x_n))$. We have $\max_{s \in S_P}d^\mathcal{U}(\tilde{h}_n(\pi(s)) x_n, x_n) \leq \left\lVert Q \right\rVert^\mathcal{U}_{X}$ since $S_P \subseteq S$, and $\left\lVert Q \right\rVert^\mathcal{U}_{X} \leq C \max(\left\lVert \pi(P)\right\rVert^\mathcal{U}_{X}, 1) \leq C\max(l^\mathcal{U}(\tilde{h}_n(\pi(S_P))),1)$. Since $l^\mathcal{U}(\tilde{h}_n(\pi(S_P))) \in o^\mathcal{U}(l^\mathcal{U}(x_n))$, this implies that $\max_{s \in S_P}d^\mathcal{U}(\tilde{h}_n(\pi(s))x_n, x_n) \in o^\mathcal{U}(l^\mathcal{U}(x_n))$. \\

Write $S_P = \{s_1, \dots, s_m\}$. We now apply Corollary \ref{shortconj} for the pair $e, x_n$. It gives us some element $z_n \in G$ and some $C' \in \mathbb{N}$ such that $l(z_nx_n) \leq C' \max(l(\tilde{h}_n(\pi(S_P))), 1)$ and $[z_n, \tilde{h}_n(\pi(s_i))] = 1$ for $\mathcal{U}$-almost all $n$. We define $h'_n =\mathrm{ad}_{z_n} \circ \tilde{h}_n$ (with $\mathrm{ad}_g(x) = gxg^{-1}$). Note that $\ker h'_n = \ker \tilde{h}_n$ for all $n$, hence $h'_n$ remains discriminating. Since $x_n$ is minimally displaced by $\tilde{h}_n(Q)$, $z_n x_n$ is minimally displaced by $h'_n(Q)$ ; and we still have $h'_n(\pi(g)) = h_n(g)$ for $g \in P$ and $\mathcal{U}$-almost all $n$. Thus, possibly after replacing $\tilde{h}_n$ by $h'_n$ and $x_n$ by $z_nx_n$, we can assume that there exists a $C' \in \mathbb{N}$ such that $l(x_n) \leq C'\max(l(h'_n(\pi(S_P))),1)$. This proves the claim. \\

We can now show that there exists $C'' \in \mathbb{R}$ such that $l(h'_n(\pi(S))) \leq C'' \max(l(h'_n(\pi(S_P))), 1)$ for $\mathcal{U}$-almost all $n$. Indeed, for $s \in S$, $l(h'_n(\pi(s))) = d(e, h'_n(\pi(s))e) \leq d(e, x_n) + d(x_n, h'_n(\pi(s)) x_n) + d(h'_n(\pi(s))x_n, h'_n(\pi(s))e)$ hence: $$l(h'_n(\pi(s))) \leq 2 l(x_n) + \max_{s \in S} d(x_n, h'_n(\pi(s))x_n) \leq (2C' + C) \max(l(h'_n(\pi(S_P))), 1).$$ \end{proof}

\end{section}

   \begin{section}{Formal solutions and Merzlyakov's theorem}
Let $\varphi(\mathbf{W}) = \forall \mathbf{X} \exists \mathbf{Y} \Sigma(\mathbf{X}, \mathbf{Y}, \mathbf{W})$ be a first-order formula where $\Sigma$ is quantifier-free. We want to find uniformly bounded solutions for $\varphi$. To do this, we will show that we can always take solutions to be words in $\mathbf{X}, \mathbf{W}$ and some additional tuple $\mathbf{V}$ given by \emph{diophantine formulas} $\theta(\mathbf{V}, \mathbf{W})$. We call such solutions logical formal solutions :

\begin{definition}
Let $G$ be a torsion-free hyperbolic group, and $\varphi(\mathbf{W}) = \forall \mathbf{X} \exists \mathbf{Y} \Sigma(\mathbf{X}, \mathbf{Y}, \mathbf{W})$ where $\Sigma$ is positive and quantifier-free. A \emph{logical formal solution} for $\varphi$ over $G$ is the data $(\theta,\mathcal{Y}) $ where $\theta(\mathbf{V}, \mathbf{W})$ is a system of equations and $\mathcal{Y}(\mathbf{X}, \mathbf{V}, \mathbf{W}) $ is a tuple of words in the free group $ \langle \mathbf{X}, \mathbf{V}, \mathbf{W} \rangle$, such that $G \models \forall \mathbf{V}, \mathbf{W}, \mathbf{X} \space (\theta(\mathbf{V}, \mathbf{W}) \implies \Sigma(\mathbf{X}, \mathcal{Y}(\mathbf{X}, \mathbf{V}, \mathbf{W}), \mathbf{W}))$. \\

Let $\mathbf{w} \in G$ and $(\theta, \mathcal{Y})$ be a logical formal solution for $\varphi$. We say that $(\theta, \mathcal{Y})$ applies to $\mathbf{w}$ if there exists $\mathbf{v} \in G$ such that $G \models \theta(\mathbf{v}, \mathbf{w})$. We say that it applies $N$-linearly if we have $l(\mathbf{v}) \leq N \max(l(\mathbf{w}), 1)$. 
\end{definition}

\begin{example}
    Take the formula $\varphi(W) = \forall X \exists Y XY^2X^{-1} = W$, and any group $G$. Then for $w \in G$, $G \models \varphi(w)$ if and only if $w$ has a square root in $G$, that is, $G \models \exists V \space V^2=w$ ; indeed, if this holds, it is enough to take $Y = X^{-1}VX$. Define $\theta(V, W) = (V^2 = W)$ and $\mathcal{Y}(X, V) = X^{-1}VX$ ; then $(\theta, \mathcal{Y})$ is a logical formal solution for $\varphi$ over any group $G$.
\end{example}

\begin{remark}
  Let $(\mathbf{w}_n) \in G$ and $(\theta, \mathcal{Y})$ be a logical formal solution for $\varphi$ such that $(\theta, \mathcal{Y})$ applies to $\mathbf{w}_n$ for $\mathcal{U}$-almost all $n$. Then, $G \models \forall \mathbf{X} \exists \mathbf{Y} \Sigma(\mathbf{X}, \mathbf{Y}, \mathbf{w}_n)$ for $\mathcal{U}$-almost all $n$ : indeed, it is enough to take $\mathbf{Y} = \mathcal{Y}(\mathbf{X}, \mathbf{v}_n, \mathbf{w}_n)$ given by the logical formal solution.
\end{remark}
Let $\hat{\lambda}$ be an infinite number. The main result of this section is the following proposition, which proves that there exists a finite family of logical formal solutions such that, whenever $G^\mathcal{U} \models \varphi(\hat{\mathbf{w}})$ or $B(G, o^\mathcal{U}(\hat{\lambda})) \models \varphi(\hat{\mathbf{w}})$, one of those logical formal solutions linearly applies to $\mathcal{U}$-almost all $\mathbf{w}_n$.

\begin{proposition}
    \label{uniformdioph}
    Let $\varphi(\mathbf{W}) = \forall \mathbf{X} \exists \mathbf{Y} \Sigma(\mathbf{X}, \mathbf{Y}, \mathbf{W})$ where $\Sigma$ is a first-order positive quantifier-free formula and let $G$ be a torsion-free non-elementary hyperbolic group. Then there exists some $N \in \mathbb{N}$ and a finite family of logical formal solutions $(\theta_i, \mathcal{Y}_i)_{0 \leq i \leq m}$ such that, for all $\hat{\mathbf{w}} \in G^\mathcal{U}$ satisfying $G^\mathcal{U} \models \varphi(\hat{\mathbf{w}})$ or $\hat{\mathbf{w}} \in B(G, o^\mathcal{U}(\hat{\lambda}))$ and $B(G, o^\mathcal{U}(\hat{\lambda})) \models \varphi(\hat{\mathbf{w}})$ for some infinite $\hat{\lambda} \in \mathbb{N}^\mathcal{U}$, there exists an index $0 \leq i \leq m$ such that $(\theta_i, \mathcal{Y}_i)$ $N$-linearly applies to $\mathbf{w}_n$ for $\mathcal{U}$-almost all $n$.
\end{proposition}

To obtain logical formal solutions which apply linearly, we will need to apply the shortening results of the previous section. To do so, we will develop another notion of formal solutions, which live in a $G$-limit group, and we show they imply the existence of logical formal solutions.

   \subsection{Algebraic formal solutions}
   
   Given a system of equations, $\Sigma=\bigwedge_{i=1}^m (\omega_i(\mathbf{X}, \mathbf{Y}, \mathbf{W}) = 1)$, we define the group $\Gamma_\Sigma$ by the presentation $\Gamma_\Sigma = \langle \mathbf{X}, \mathbf{Y}, \mathbf{W} \mid (\omega_i{(\mathbf{X, \mathbf{Y}, \mathbf{W}}))_{i=1}^m} \rangle$.
   
\begin{definition} An \emph{algebraic formal solution} $(L, \sigma)$ for $\Sigma$ is the data of a $G$-limit group $L$ and a morphism $\sigma : \Gamma_\Sigma \to L * \langle \mathbf{X}\rangle$ sending $\mathbf{X}$ to $\mathbf{X}$, $\mathbf{Y}$ in $L * \langle \mathbf{X}\rangle$ and $\mathbf{W}$ in $L$. \\
Let $\mathbf{w}' \in G$ and $(L, \sigma)$ an \emph{algebraic formal solution}. We say that the algebraic formal solution $(L, \sigma)$ applies to $\mathbf{w}'$ if there exists $h : L \to G$ such that $h \circ \sigma (\mathbf{W}) = \mathbf{w}'$.  \end{definition}

An algebraic formal solution which applies to $\mathbf{w}' \in G$ gives solutions to $\Sigma$ for $\mathbf{w}'$ and all $\mathbf{x}' \in G$ : since $\Gamma_\Sigma \models \Sigma(\mathbf{X}, \mathbf{Y}, \mathbf{W})$, if we define $h'$ by extending $h$ by sending $\mathbf{X}$ to $\mathbf{x}'$, then $G \models \Sigma(\mathbf{x}', h' \circ \sigma(\mathbf{Y}), \mathbf{w}')$.  Then, using the shortening argument, we show that, if we have algebraic formal solutions, not only we have logical formal solutions, but we can shorten them relative to the parameter group.

\begin{proposition}
   \label{formalimpliesdioph}
    Let $G$ be a torsion-free hyperbolic group and $\varphi(\mathbf{W}) = \forall \mathbf{X} \exists \mathbf{Y} \bigvee_{j=1}^m \Sigma_j(\mathbf{X}, \mathbf{Y}, \mathbf{W})$ where the $\Sigma_j$ are systems of equations. Let $\mathbf{w}_n \in G$. If there exists an algebraic formal solution $(L, \sigma)$ of one of the $ \Sigma_j$ which applies to $\mathbf{w}_n$ for $\mathcal{U}$-almost all $n$, there exists a constant $N\in \mathbb{N}$ and a logical formal solution $(\theta, \mathcal{Y})$ which applies $N$-linearly to $\mathbf{w}_n$ for $\mathcal{U}$-almost all $n$.
\end{proposition}

\begin{proof}
    Let $(L, \sigma)$ be an algebraic formal solution for one of the $\Sigma_j(\mathbf{X}, \mathbf{Y}, \mathbf{W})$ ; then, there exists an index $j$ such that it is an algebraic formal solution for $\Sigma_j$. Since $(L, \sigma)$ applies to $\mathbf{w}_n$ for $\mathcal{U}$-almost all $n$, there exists a sequence of morphisms $h_n : L \to G$ such that $h_n(\mathbf{w}) = \mathbf{w}_n$ for $\mathcal{U}$-almost all $n$. Let $S$ be a finite generating set of $L$ containing $\mathbf{w}$. \\
    
    Then, we apply \Cref{shorteningcorollary2}, taking $P = \langle \mathbf{w} \rangle$.  This gives us a limit quotient $\pi : L \to Q$ and a discriminating sequence $h'_n : Q \to G$ such that $h'_n(\pi(\mathbf{w})) = \mathbf{w}_n$. Furthermore, \Cref{shorteningcorollary2} also states that there exists $C \in \mathbb{R}$ such that  $l^\mathcal{U}(h'_n(\pi(S))) \leq C \max(l^\mathcal{U}(\hat{\mathbf{w}}), 1)$. We let $\sigma' = (\pi * id_{\langle\mathbf{X}\rangle}) \circ \sigma$ ; then, $(Q, \sigma')$ remains an algebraic formal solution for $\Sigma_j$.
    
    We now build, from $Q$, a logical formal solution. We take $(\mathbf{V}, \mathbf{W})$ a finite generating set of $Q$ and we let $Q = \langle \mathbf{V}, \mathbf{W} \mid \tilde{\theta}(\mathbf{V}, \mathbf{W})\rangle$ be a possibly infinite presentation of $Q$. Since $G$ is equationally noetherian, $\tilde\theta$ is equivalent to a finite subsystem $\theta(\mathbf{V}, \mathbf{W})$. Furthermore $\sigma'(\mathbf{Y}) \in Q * \langle \mathbf{X} \rangle$ hence we can write $\sigma'(\mathbf{Y}) = \mathcal{Y}( \mathbf{X},\mathbf{V}, \mathbf{W})$.\\
    
    Then, $(\theta, \mathcal{Y})$ is a logical formal solution for $\varphi$. Indeed, if we let $\mathbf{v}', \mathbf{w}' \in G$ which satisfy $\theta(\mathbf{v}', \mathbf{w}')$, then there exists a morphism $f : Q \to G$ such that $f(\mathbf{V}) =  \mathbf{v}'$ and $f(\mathbf{W}) = \mathbf{w}'$. Therefore, since $Q * \langle \mathbf{X} \rangle \models \Sigma_j(\mathbf{X}, \sigma'(\mathbf{Y}), \mathbf{W})$ and $\sigma'(\mathbf{Y}) = \mathcal{Y}( \mathbf{X},\mathbf{V}, \mathbf{W})$, for any fixed value $\mathbf{x}' \in G$ we can extend $f$ to $Q * \langle \mathbf{X} \rangle$ by $f(\mathbf{X}) = \mathbf{x}'$. This implies in particular that $G \models \Sigma_j(\mathbf{x}', \mathcal{Y}( \mathbf{x}',\mathbf{v}', \mathbf{w}'), \mathbf{w}')$ hence $G \models \forall \mathbf{X} \bigvee_{j=1}^m \Sigma_j(\mathbf{X}, \mathcal{Y}( \mathbf{X},\mathbf{v}', \mathbf{w}'), \mathbf{w}')$. \\

    Finally, since $h'_n(\mathbf{W}) = \mathbf{w}_n$, by definition of $\theta$, $G \models \theta(h'_n(\mathbf{V}), \mathbf{w}_n)$ for $\mathcal{U}$-almost all $n$ ; and since there exists $C' \in \mathbb{R}$ such that $l(h'_n(S)) \leq C' \max(l(h'_n(\mathbf{W})), 1)$ for $\mathcal{U}$-almost all $n$, we can find $N \in \mathbb{N}$ such that $l(h'_n(\mathbf{V})) \leq N \max(l(\mathbf{w}_n),1) $ for $\mathcal{U}$-almost all $n$. We have proved that $(\theta, \mathcal{Y})$ applies $N$-linearly to $\mathbf{w}_n$.
\end{proof}

The rest of this section is dedicated to building algebraic formal solutions for positive two-quantifier formulas.

\subsection{Test sequences}

In this subsection, we build test sequences for any system of equations $\Sigma$. They are generic sequences of points which satisfy suitable condition of small cancellation. What we show is that if a torsion-free hyperbolic group $G$ satisfies a positive formula $\forall \mathbf{X} \exists \mathbf{Y} \Sigma(\mathbf{X}, \mathbf{Y}, \mathbf{w})$ for some $\mathbf{w}$, then there exists a test sequence $\mathbf{x}_n$ for $\Sigma$ in $G$ ; this process is what allows us to extract a geometrical object from a model-theoretic formulation.

\begin{definition}
    Let $G$ be a torsion-free hyperbolic group, $\delta$ its hyperbolicity constant and $X$ its Cayley graph. Let $(\mathbf{g}, \mathbf{h})$ be two tuples of elements in $G$ with $\mathbf{g}=(g_{1}, \dots, g_{m})$. For any subset $Y \subseteq X$ and $\alpha \in \mathbb{R}$, we denote by $Y^{\alpha}$ its $\alpha$-neighborhood. We say that $\mathbf{g}$ is a $(C,\varepsilon)$-small cancellation tuple over $\mathbf{h}$ if there exists a point $a$ that realizes the minimal displacement of $\mathbf{h}$ for the action on $X$, and some geodesic path $\gamma_{i}$ connecting $a$ to $g_{i}a$ in $X$ for $1 \leq i \leq m$ satisfying the following assertions for all $i, j \leq m$  :
    \begin{enumerate}
    \item For $c \in G$, $\text{diam}(\gamma_{i}^{3\delta} \cap c\gamma_{j}^{3\delta}) > \varepsilon l(\gamma_{i})$ implies $c = 1$ and $i = j$;
    \item $\varepsilon \left\lVert \mathbf{g} \right\rVert_{X} \geq \max(\left\lVert \mathbf{h} \right\rVert_{X}, 1)$ ;
    \item $l(\gamma_i) \leq Cl(\gamma_j)$ . \end{enumerate}

    Then, we say that $a$ is a point realizing the small cancellation of $\mathbf{g}$ over $\mathbf{h}$.
\end{definition}

A point realizing the small cancellation property of $\mathbf{g}$ over $\mathbf{h}$ is always a minimally displaced point for $\mathbf{h}$, but the small cancellation property forces the displacement of $\mathbf{g}$ at this point to be small too :
\begin{proposition}
    \label{pointrealizingsmallcancellation}
    
    Let $G$ be a torsion-free hyperbolic group, $\delta$ its hyperbolicity constant and $X$ its Cayley graph. Let $(\mathbf{g}, \mathbf{h})$ be two tuples of elements in $G$ such that $\mathbf{g}$ is a $(C,\varepsilon)$-small cancellation tuple over $\mathbf{h}$ for some $\varepsilon < 1/2$. We write $\mathbf{g} = (g_1, \dots, g_m)$. Let $a$ be a point realizing the small cancellation of $\mathbf{g}$ over $\mathbf{h}$. Then :

$$(1-2 \varepsilon) \max_{1 \leq i \leq m} d(a, g_ia) \leq \max_{1 \leq i \leq m} tl(g_i)+ 18 \delta$$
\end{proposition}

\begin{proof}
    Let $1 \leq i \leq m$, let $g = g_i$ and $\gamma = [a, ga]$ be the geodesic path given by the small cancellation property. Then $g^{-1} \gamma = [g^{-1}a, a]$, hence $E = [g^{-1}a, a]^{3 \delta} \cap [a, ga]^{3 \delta}$ has diameter at most $\varepsilon d(a, ga)$. By the triangle inequality, since $d(a, ga) = d(a, g^{-1}a)$, we have $d(a, [ga, g^{-1}a]) + d(g^{-1}a, ga)/2 \geq d(a, ga) $. This implies that, using the $\delta$-slimness of the triangle $(a, ga, g^{-1}a)$, every point $u \in [a, ga]$ such that $d(u, a) < d(a, ga) - d(g^{-1}a, ga)/2 - \delta$ is at distance at most $\delta$ of a point in $[a, g^{-1}a]$ ; hence it is in $E$. This implies that $d(a, ga) - d(g^{-1}a, ga)/2 - \delta \leq \varepsilon d(a, ga)$ hence $2(1 - \varepsilon) d(a, ga) - 2\delta \leq d(a, g^2a)$ (since $d(g^{-1}a, ga) = d(a, g^2a)$ ). We conclude using the following inequality, which is a consequence of the proof of \cite[Chapter 9, lemma 2.2]{CoornaertDelzantPapadopoulos1990} : $d(a, g^2a) \leq d(a, ga) + \triplenorm{g} + 8 \delta \leq d(a, ga) + tl(g) + 16 \delta$. By combining both inequalities, we obtain $(1 - 2 \varepsilon) d(a, ga) \leq tl(g) + 18 \delta$. 

\end{proof}

\begin{definition}
    Let $G$ be a finitely generated torsion-free hyperbolic group, and $(\mathbf{w}_k)_{k \in \mathbb{N}} \in G$. \\
    A test sequence over $\mathbf{w}_k$ is a sequence $\mathbf{x}_k \in G$ such that there exists $C \in \mathbb{N}$ and $\hat{\varepsilon} =(\varepsilon_k)_{k \in \mathbb{N}} \in \mathbb{R}^\mathcal{U}$ with $st(\hat{\varepsilon}) = 0$ which verify that, for $\mathcal{U}$-almost all $k \in \mathbb{N}$, $\mathbf{x}_k$ is a $(C,\varepsilon_k)$-small cancellation tuple over $\mathbf{w}_k$.
\end{definition}
\begin{remark}
The small cancellation condition implies that $\varepsilon_k \left\lVert \mathbf{x}_k \right\rVert_{X} \geq \left\lVert \mathbf{w}_k \right\rVert_{X}$. Since $st(\hat{\varepsilon}) = 0$, it means that $\left\lVert \mathbf{x}_k\right\rVert_{X} \in \mathbb{N}^\mathcal{U}$ is infinite.
\end{remark}

We can now prove the existence of test sequences.

\begin{proposition}\label{testseqex}
Let $G$ be a torsion-free non-elementary hyperbolic group. Let $\hat{\mathbf{w}} \in G^\mathcal{U}$ and $\hat{\lambda} \in \mathbb{N}^\mathcal{U}$ infinite. Then there exists a test sequence $\mathbf{x}_k$ over $\mathbf{w}_k$. Furthermore, if $\hat{\mathbf{w}} \in B(G, o^\mathcal{U}(\hat{\lambda}))$, we can take $\mathbf{x}_k$ such that $\hat{\mathbf{x}} \in  B(G, o^\mathcal{U}(\hat\lambda))$. 
\end{proposition}

\begin{proof}
    We say that a subgroup $P$ of $G$ is quasi-convex if there exists $\omega \geq 0$ such that every geodesic of the Cayley graph of $G$ connecting two points in $P$ is in the $\omega$-neighborhood of $P$. It is well known that inside a non-elementary torsion-free hyperbolic group $G$, we can always find some free subgroup $\langle a,b\rangle \subseteq G$ which is malnormal and quasi-convex in $G$.  This is a direct consequence of \cite[Theorem C]{Kapovich1999}. \\
    
    Let $\mathbf{w}_n$ be a sequence of elements of $G$. We will build tuples $\mathbf{v}_n$ from words in $\langle a, b \rangle$ such that $\mathbf{v}_n$ is a $(C,\varepsilon_n)$-small cancellation tuple in $\langle a, b \rangle$ with $\varepsilon_n$ going to zero, and prove that they remain $(C, \varepsilon_n)$-small cancellation in $G$. If $\hat{\mathbf{w}} \in B(G, o^\mathcal{U}(\hat{\lambda}))$, we fix $\mu_n = \lfloor \sqrt{(l(\mathbf{w}_n)+1)\lambda_n} \rfloor$ - hence $l^\mathcal{U}(\hat{\mathbf{w}}) \in o^\mathcal{U}(\hat{\mu})$ and $\hat{\mu}\in o^\mathcal{U}(\hat{\lambda})$. Otherwise we take $\mu_n = n(l(\mathbf{w}_n)+1)$.\\

    First, we build tuples $\mathbf{u}_n = (u_{n,1}, \dots, u_{n,k} ) \in \langle a, b\rangle$ such that the length of $\hat{\mathbf{u}} $ in $\langle a, b \rangle^\mathcal{U}$ is approximately $\hat{\mu}$. Define $l_n = \lfloor \sqrt{2 (\mu_n)/7} \rfloor$ and $u_{n,i} = z_{n,i} a^{l_n} z_{n,i} a^{l_n+1} z_{n,i} \dots z_{n,i} a^{2l_n-1}  $ with $z_{n,i} = b^{l_n-i}a^{2i}b^{l_n-i}$. Then $l_{\langle a,b \rangle}(u_{n,i}) = 7 l_n^2/2 - l_n/2$, hence $l_{\langle a,b \rangle}(u_{n,i}) \sim \mu_n$. Any common cyclic subword of some $u_{n,i}^{\varepsilon}$ and $u_{n,i'}^{\varepsilon'}$, with $1 \leq i, i' \leq k$ and $\varepsilon, \varepsilon' \in \{-1, 1\}$, has length at most $6 l_n$, unless $i = i'$, $\varepsilon = \varepsilon '$ and two occurrences of the subword are at the same position. \\

    We can assume that the finite generating set $S$ of $G$ contains $a, b$, hence the Cayley graph $X'$ of $\langle a , b \rangle$ is a subgraph of the Cayley graph $X$ of $G$. Since $\langle a, b \rangle$ is quasiconvex in $G$, this inclusion is a quasi-isometric embedding. This implies in particular that there exists a constant $M$ such that for $x, y$ two points in $X'$, if $\gamma_1$ is a geodesic path from $x$ to $y$ in $X$, the unique geodesic path $\gamma_2$ from $x$ to $y$ in $X'$ is in the $M$-neighborhood of $\gamma_1$ and vice versa.
        
    Let $o_n \in G$ be a minimally displaced point for $\mathbf{w}_n$. According to Corollary \ref{shortminpt} we can take $o_n$ such that $l^\mathcal{U}(\hat{o}) \leq C \max(l^\mathcal{U}(\hat{\mathbf{w}}) , 1)$, hence if $l^\mathcal{U}(\hat{\mathbf{w}}) \in o^\mathcal{U}(\hat\lambda)$ then $l^\mathcal{U}(\hat{o}) \in o^\mathcal{U}(\hat{\lambda})$ too. Then we define $v_{n,i} = o_n u_{n,i} o_n^{-1}$ ; we will show that it defines a test sequence over $\mathbf{w}_n$. First note that we have $v_{n,i}.o_n = o_n u_{n,i} o_n^{-1}.o_n = o_nu_{n,i}$. Then we consider a geodesic path $\gamma_{n,i}$ between $o_n$ and $o_nu_{n,i}$ in $X$.\\

    By assumption $\langle a, b \rangle$ is quasi-isometrically embedded in $G$, so there exists $C$ such that $l(\gamma_{n,i}) \leq C l(\gamma_{n,j})$ for $n$ large enough, since the $u_{n,i}$ all have the same length. Furthermore, $\left\lVert \mathbf{v_{n}} \right\rVert_{X} / \max(\left\lVert \mathbf{w}_{n} \right\rVert_{X}, 1) $ goes to infinity by construction : we know that $\max(\left\lVert \mathbf{w}_{n} \right\rVert_{X}, 1) \leq \max(l^\mathcal{U}(\hat{\mathbf{w}}), 1) \in o^\mathcal{U}(l^\mathcal{U}_{\langle a,b \rangle}(\hat{\mathbf{u}}))$, but the stable norm $\triplenorm{u_{n,i}}$ in $G$ is larger than $l_{\langle a,b \rangle}(u_{n,i})$ up to a multiplicative factor according to \Cref{embedstablenorm}, and $\left\lVert \mathbf{v_{n}} \right\rVert_{X} = \left\lVert \mathbf{u_{n}} \right\rVert_{X} \geq \max_i tl(u_{n,i}) \geq \max_i \triplenorm{u_{n,i}}$. \\
        
    It remains to prove that for any sequence $c_n \in G$ such that $c_n \neq 1$ or $i \neq j$, diam$(\gamma_{n,i}^{3\delta} \cap c_n\gamma_{n,j}^{3\delta})/l(\gamma_{n,i})$ tends to $0$. We define $\alpha_{n,i}$ the geodesic path going from $e$ to $u_{n,i}$ in $X'$, and $\beta_{n,i}$ the geodesic path going from $e$ to $u_{n,i}$ in $X$ given by $o_n^{-1}\gamma_{n,i}$. Let $d_n = o_n^{-1} c_n o_n$ ; then diam$(\gamma_{n,i}^{3\delta} \cap c_n\gamma_{n,j}^{3\delta})/l(\gamma_{n,i}) = \mathrm{diam}(\beta_{n,i}^{3\delta} \cap d_n\beta_{n,j}^{3\delta})/l(\beta_{n,i})$. \\
        
    First we consider the case where $d_n \in \langle a, b \rangle$. Assume by contradiction that $\mathrm{diam}(\beta_{n,i}^{3\delta} \cap d_n\beta_{n,j}^{3\delta})/l(\beta_{n,i})$ does not converge to $0$, with either $i \neq j$ or $c_n \neq 1$ ; then, since $\alpha_{n,i}$ is in the $M$-neighborhood of $\beta_{n,i}$, diam$(\alpha_{n,i}^{3\delta+M} \cap d_n\alpha_{n,j}^{3\delta+M})/l(\alpha_{n,i})$ does not tend to $0$ either. Since $X'$ is quasi-isometrically embedded in $X$, there exists $R$ such that if two points of $X'$ are at the distance $\leq 2(3\delta+M)$ in $X$, they are at distance $\leq R$ in $X'$. This implies that there is a segment $I_n \subseteq \alpha_{n,i}^{R} \cap d_n\alpha_{n,j}^{R}$ - where $\alpha_{n,i}^R$ and $\alpha_{n,j}^R$ are the $R$-neighborhood of $\alpha_{n,i}$ and $\alpha_{n,j}$ taken in $X'$ - such that $l(I_n)/l(\alpha_{n,i})$ does not tend to $0$ ; but for $n$ large enough, $R$ is very small compared to $l(\alpha_{n,i}) = l(u_{n,i})$, and $X'$ is a tree, so there is an overlap between $\alpha_{n,i}$ and $d_n\alpha_{n, j}$ of length at least $l(I_n) -2R$. This implies that there is a common subword of $u_{n,i}^{\pm 1}$ and $u_{n,j}^{\pm 1}$ of length $l(I_n) - 2R$ ; but by construction, since $i \neq j$ or $c_n \neq 1$, any such word has a length in $O^\mathcal{U}(\sqrt{l(u_{n,k})})$ , which implies that $l(I_n)/l(u_{n,i})$ tends to $0$, which is a contradiction. \\

    Hence we can assume $d_n \notin \langle a , b \rangle$ for $\mathcal{U}$-almost all $n$. We define $\langle a, b \rangle ^M$ to be the set of points of distance at most $M$ of $\langle a, b\rangle$ in the Cayley graph of $G$ ; then we have $\beta_{n,i} \subseteq \langle a, b \rangle^M$. For any $R$, there exists some $D_R \geq 0$ such that for any $c \notin \langle a, b \rangle$, diam($\langle a , b \rangle^{R} \cap c\langle a, b \rangle ^{R}) \leq D_R$  (\cite[Corollary 2.6]{Mj2008RelativeRigidity}). Hence for $R = 3\delta+M$, we obtain diam$(\beta_{n,i}^{3\delta} \cap d_n\beta_{n,j}^{3\delta}) \leq D_{3\delta+M}$ , which is eventually small compared to $l(u_{n,j})$. This implies that diam$(\gamma_{n,i}^{3\delta} \cap c_n\gamma_{n,j}^{3\delta})/l(\gamma_{n,i})$ tends to $0$ too. \\

    We have proven that for some $\hat\varepsilon$ with $st(\hat\varepsilon) = 0$, $\mathbf{v}_n$ is a $(C, \varepsilon_n)$-small cancellation tuple over $\mathbf{w}_n$ for $\mathcal{U}$-almost all $n$. Hence $\mathbf{v}_n$ is a test sequence over $\mathbf{w}_n$. \\
    
    Furthermore, if we started with $\hat{\mathbf{w}} \in B(G, o^\mathcal{U}(\hat{\lambda}))$, since $l_{\langle a,b \rangle}(u_{n,i}) \sim \mu_n \in o^\mathcal{U}(\hat{\lambda})$ and $\langle a, b \rangle$ is quasi-isometrically embedded in $G$, we have $l^\mathcal{U}(\hat{\mathbf{u}}) \in o^\mathcal{U}(\hat{\lambda})$, and we took $o_n$ such that $l^\mathcal{U}(\hat{o}) \in o^\mathcal{U}(\hat{\lambda})$. Hence $v_{n,i} = o_n u_{n,i} o_n^{-1}$ gives us $l^\mathcal{U}(\hat{\mathbf{v}}) \in o^\mathcal{U}(\hat{\lambda})$. Since $\hat{\mathbf{w}}$ is in $B(G, o^\mathcal{U}(\hat{\lambda}))$, we have $\hat{\mathbf{v}} \in  B(G, o^\mathcal{U}(\hat{\lambda}))$ too.
\end{proof}

\subsection{Merzlyakov's Theorem}

Now that we have defined algebraic formal solutions and test sequences, we can formulate Merzlyakov's theorem. This theorem was first formulated in \cite{Merzlyakov1966} without parameters. This version is closer in idea to \cite{CasalsRuizGarretaDeLaNuez2021} and it is a consequence of Sela's work in \cite{Sela2003DiophantingGO}. We give a full proof of the version that we use here.

\begin{theorem}\label{Merzlyakov}
    Let $G$ be a torsion-free hyperbolic group. Let $\Sigma(\mathbf{X}, \mathbf{Y}, \mathbf{W})$ be a finite system of equations and let $(\mathbf{w}_k)$ be a sequence of tuples of elements of $G$. Assume that there exists a test sequence $ \mathbf{x}_k $ over $\mathbf{w}_k$ such that $G \models \exists \mathbf{Y} \space \Sigma(\mathbf{x_k}, \mathbf{Y}, \mathbf{w}_k)$ for $\mathcal{U}$-almost all $k$. Then, there exists an algebraic formal solution $(P, \sigma)$ of $\Sigma$ which applies to $\mathbf{w}_k$ for $\mathcal{U}$-almost all $k$. 
\end{theorem}

To prove this theorem, we will take the shortening quotient of $\Gamma_\Sigma$ given by \Cref{shorteningcorollary2}, and use the small cancellation condition on $\mathbf{x}_k$ to find the Bass-Serre tree of a free product as a subtree of the asymptotic cone of $G$ given by the $h_n$. This in turn will imply that the shortening quotient has the structure of a free product $P * \langle \mathbf{X} \rangle$.

\begin{proof}
     Since $\mathbf{x}_k$ is a test sequence over $\mathbf{w}_k$, there exists $\mathbf{y}_k \in G$ such that $G \models \Sigma(\mathbf{x}_k, \mathbf{y}_k, \mathbf{w}_k)$, hence we can define $H_k : \Gamma_\Sigma \to G$  by sending $\mathbf{X}$ to $\mathbf{x}_k$, $\mathbf{Y}$ to $\mathbf{y}_k$ and $\mathbf{W}$ to $\mathbf{w}_k$. Define $\mathbf{X} = (X_1, \dots, X_m)$ and $E_\Sigma = \langle \mathbf{W},X_1, \dots, X_m\rangle \subseteq \Gamma_\Sigma$. We shorten $\Gamma_\Sigma$ relative to $E_\Sigma$ by applying \Cref{shorteningcorollary2}. It gives us a quotient $\pi : \Gamma_\Sigma \to L$ and a discriminating sequence $H'_k : L \to G$ such that $(H'_k \circ \pi)_{|E_\Sigma} = H_{k|E_\Sigma}$ Furthermore, if we define $S = (\pi(\mathbf{X}), \pi(\mathbf{Y}), \pi(\mathbf{W}))$ and $S_E = (\pi(\mathbf{X}), \pi(\mathbf{W}))$, there exists $C \in \mathbb{N}$ satisfying $l^\mathcal{U}(H'_k(S)) \leq C \max(l^\mathcal{U}(H'_k(S_E)), 1)$. This implies in particular that $H'_k(\mathbf{X})$ remains a test sequence. We define $E = \pi(E_\Sigma)$. \\

     We will later use two properties of $L$ : first, \Cref{shorteningcorollary2} allows us to assume that $L$ is freely indecomposable relative to $E$ ; second, the existence of a quotient map $\pi$ from $\Gamma_\Sigma$ to $L$. \\
     
     We look at the minimal displacement of $H'_k(L)$, denoted by $\left\lVert L \right\rVert^\mathcal{U}_{X, S}$, on the Cayley graph $(X, d)$ of $G$. It cannot be bounded because the $H'_k(\mathbf{X})$ are a test sequence, hence $T =Con^\mathcal{U}_G(\hat{o}, \left\lVert L \right\rVert^\mathcal{U}_{X})$ is a real tree (where $\hat{o}$ is the point minimally displaced by $(H'_k(L))$). We take $Y$ the $L$-invariant minimal subtree of $T$.\\ 

     We take $a_k$ the minimally displaced point for $ H'_k(\mathbf{W})$ realizing the small cancellation of $H'_k(\mathbf{X})$ over $H'_k(\mathbf{W})$ ; according to \Cref{pointrealizingsmallcancellation}, $\max_{1 \leq i \leq m}d(a_k, H'_k(X_i)a_k) (1-2 \varepsilon_k) \leq \max_{1 \leq i \leq m}tl(H'_k(X_i)) + 18 \delta$ with $\varepsilon_k$ tending to $0$, hence in the ultrapower $X^\mathcal{U}$, we obtain $d(\hat{a}, X_i\hat{a}) \in O^\mathcal{U}(\left\lVert L \right\rVert^\mathcal{U}_{X})$ for all $i$. If the sequence $a_k$ does not define a point $a$ in the asymptotic cone, $\left\lVert L \right\rVert^\mathcal{U}_{X} \in o^\mathcal{U}( d(o_k, a_k))$, hence the displacement of $H'_k(\mathbf{W})$ and $H'_k(\mathbf{X})$ at both $o_k$ and $a_k$ is in $o^\mathcal{U}( d(o_k, a_k))$ and we can apply \Cref{shortconj} to $H'_k(\mathbf{W})$ and $H'_k(\mathbf{X})$. This gives us a sequence $(z_k)$ such that $d^\mathcal{U}(\hat{o}, \hat{z}\hat{a}) \in O^\mathcal{U}(\left\lVert L \right\rVert^\mathcal{U}_{X})$ and $z_k$ commutes with all the $w_{i,k}$ and $x_{i,k}$ for $\mathcal{U}$-almost all $k$. This implies that $[x_{i,k}z_ka_k, z_ka_k] = z_k[x_{i,k}a_k, a_k]$ hence $z_k a_k$ also realizes the small cancellation of $\mathbf{x}_k$ over $\mathbf{w}_k$. In this case, we replace $a_k$ by $z_ka_k$ and it also defines a point $a$ in $T$. \\ 
     
     We choose $\gamma_{i,k}$ the geodesic path from $a_k$ to $H'_k(X_i)a_k$ given by the small cancellation condition on $\mathbf{x}_k$. Let $l_{i,k} = l(\gamma_{i,k})$, and $l'_i = \lim_{\mathcal{U}} (l_{i,k})_{k \in \mathbb{N}}$. We now define $l_i = \text{st}(l'_i / \left\lVert L \right\rVert^\mathcal{U}_{X})$. Note that if the $l_i$ are all $0$, then the $X_i$ all fix $a$, and since $H'_k(\mathbf{X})$ is test we have $\varepsilon_k \left\lVert H'_k(\mathbf{X}) \right\rVert_{X} \geq \left\lVert H'_k(\mathbf{W}) \right\rVert_{X}$ hence this implies that $\mathbf{W}$ is elliptic too and $E$ is elliptic, which is a contradiction. However, since there is a $C$ such that $l_{i,k} \leq C l_{j,k}$ due to the small cancellation condition, this means that none of the $l_i$ are $0$. Now we define the graph of groups $\Delta_E$ with a single vertex with associated group $\langle \mathbf{W}\rangle$, and $m$ numbered loops $e_1, \dots, e_m$ with trivial edge groups. We define a metric on this graph by letting $l(e_i) = l_i$. We define $Y'_E$ the Bass-Serre tree of this graph of groups. Let $\tilde{E}$ be the fundamental group of $\Delta_E$ ; it acts on $Y'_E$. Note that it acts more generally on $T$ through the natural quotient map $\tilde{E} \to E$. \\

     This first lemma shows that the small cancellation imposed on the test sequence $\mathbf{x}_k$ implies that we find a tree isometric to $Y'_E$ in the asymptotic cone.

\begin{lemma}\label{testtree}
    The minimal $E$-invariant subtree in the asymptotic cone associated to $H'_{k|E}$ is isometric to the Bass-Serre tree $Y'_E$. We name it $Y_E$. Then for any $g \in L\setminus E$ , $gY_E \cap Y_E$ is at most a point.
\end{lemma}
\begin{proof}
  Since $H'_k(\mathbf{X})$ is a test sequence, $H'_k(\mathbf{X})$ is a $(C,\varepsilon_k)$-small cancellation tuple over $H'_k(\mathbf{W})$, hence $\varepsilon_k \left\lVert H'_k(\mathbf{X}) \right\rVert_{X} \geq \left\lVert H'_k(\mathbf{W}) \right\rVert_{X}$, with $\varepsilon_k$ going to $0$. This implies that the minimal displacement of $\mathbf{W}$ is negligible before that of $E$, therefore $\langle \mathbf{W} \rangle$ must be elliptic in the asymptotic cone. \\
  
  The minimal displacement of $H'_k(\mathbf{W})$ is realized by $a_k$, hence $a$ is fixed by $\langle\mathbf{W}\rangle$. We let $b_i$ be the point defined by the sequence $(H'_k(X_i)a_k)_{k \in \mathbb{N}}$ in the asymptotic cone ; it is fixed by the elements $X_i\langle\mathbf{W}\rangle X_i^{-1}$, and since we are in a real tree there is a unique geodesic path $[a,b_i]$ which is defined in the asymptotic cone by the sequence of segments $\gamma_{i,k}$. By mapping the edge $[v_0, X_iv_0]$ of the Bass-Serre tree $Y'_E$ onto $[a,b_i]$, we obtain an $\tilde{E}$-equivariant map $f$ which is isometric on edges. If $f$ folds two edges at the vertex stabilized by $g\langle\mathbf{W}\rangle g^{-1}$, we find an element $c \in g\langle\mathbf{W}\rangle g^{-1}$ such that the intersection $H'_k(c)\gamma_{i,k}^{3\delta}\cap\gamma_{j,k}^{3\delta}$ contains a sequence of segments which define a segment of nontrivial length in $Y$. We know that the $\gamma_{i,k}$ have the small cancellation property since $H'_k(\mathbf{X})$ is a test sequence, so we find $i = j$ and $H'_k(c) = 1$ for $\mathcal{U}$-almost all $n$ hence $c=1$. This proves that $f$ is isometric. \\
  
Since the edge stabilizers of $Y'_E$ are trivial, the action of $\tilde{E}$ is faithful on $Y'_E$ ; since $f$ is injective and $\tilde{E}$-equivariant, the action of $\tilde{E}$ on $f(Y'_E)$ induced by the natural map $\tilde{E} \to E$ is faithful too hence that map is an isomorphism.  Hence $E$ and $\tilde{E}$ are isomorphic, and $Y'_E$ is the Bass-Serre tree of $E$. Since the action of $E$ on $Y'_E$ is minimal, so is its action on $f(Y'_E)$, hence $Y_E = f(Y'_E)$ is a subtree of $Y$. \\
    
Let $g \in L$ such that $gY_E \cap Y_E$ is larger than a point. Then there exist two edges $e, e'$ such that $ge \cap e'$ is larger than a point. We can write $e = h_1 [a,b_i]$ and $e' = h_2 [a,b_j]$ with $h_1, h_2 \in E$, hence $h_2^{-1}gh_1[a,b_i] \cap [a,b_j]$ is larger than a point too. But the $[a,b_i]$ are the images in the limit tree of the successive segments $\gamma_{i,k}$ with small cancellation property, which means that for $c \in L$, and $i,j \leq m$, since $\text{diam}(\gamma_{i,k}^{3\delta} \cap H'_k(c)\gamma_{j,k}^{3\delta}) > \varepsilon_k l(\gamma_{i,k})$, we have $H'_k(c) = 1$ and $i = j$. Since $H'_k$ is discriminating and $\varepsilon_k$ goes to $0$, it means that for $c \in L$, and $i,j \leq m$, $\text{diam}([a,b_i] \cap c[a,b_j]) > 0$ implies $c =1$ and $i=j$. We have $h_2^{-1}gh_1 = 1$ hence $g = h_2 h_1^{-1}$ is in $E$.\end{proof}
    Then, we need the following lemma to show that the translates of $Y_E$ and their complementary subtrees form a transverse covering.
    \begin{lemma}\label{testbranch}
        There exists $\alpha > 0$ such that two distinct branch points $x, x'$ of $Y$ in $Y_E$, $d(x, x') \geq\alpha$. Furthermore, for any arc $I \subseteq Y$, there exists a finite number of distinct translates $gY_E$ such that $I \cap gY_E$ are non degenerate. \end{lemma}
     \begin{proof}
    We look at the branch points of $Y$ in $Y_E$. The action of $L$ on $Y$ is minimal by definition of $Y$ and superstable with abelian arc stabilizers per \Cref{limacttree} , and abelian subgroups of $G$-limit groups are finitely generated (see for instance \cite[Theorem 2.7]{GrovesWilton2018}). According to Theorem \ref{GuiLev} , the action of $L$ on $Y$ has finitely many orbits of (branch points, direction at branch points) pairs. Now look at the basic edges $[a,b_i]$ of $Y_E$ and consider the pairs (branch points, direction towards $b_i$) ; if it is infinite, there are two of them in the same orbit for the action of $L$. Hence we find $g \in L$ nontrivial which sends a subsegment of $[a,b_i]$ on another subsegment of $[a,b_i]$ ; by Lemma \ref{testtree}, we obtain $g \in E$, so $g[a,b_i] \cap [a,b_i]$ is larger than a point. Since $Y_E$ is the Bass-Serre tree of $E$, it implies that $g$ fixes $[a,b_i]$ pointwise. However the edge stabilizers in $Y_E$ are trivial, which is a contradiction. We have shown that there is a finite number of branch points on $[a,b_i]$, and every edge of $Y_E$ is in the orbit of some $[a, b_i]$, hence the set of all distances between two branch points in $Y_E$ is bounded below by some $\alpha > 0$. \\
        
Now take an arc $I \subseteq Y$. Every nontrivial intersection with a translate $I \cap gY_E$ which doesn't include the endpoints of $I$ has two branch points as endpoints so its length must be higher than $\alpha$. Hence there can be at most $\lfloor l(I) / \alpha \rfloor + 2$ nontrivial intersection of the form $I \cap gY_E$.
\end{proof}
Given two points $x$ and $y$ in $Y$, we write $x \sim y$  if for any $g \in L$, $[x,y] \cap gY_E$ is at most a point. We prove that it is an equivalence relation on $Y$. Given three points $x, y, z$, $[x,y] \cup [y,z]$ contains $[x, z]$ since $Y$ is a real tree ; hence if $[x,y] \cap gY_E$ and $[y,z] \cap gY_E$ are both at most a point, $[x,z] \cap gY_E \subseteq ([x,y] \cap gY_E) \cup ([y,z] \cap gY_E)$ is at most two points. If it has two distinct points, it contains the geodesic segment connecting them which is unique since $Y$ is a real tree. By uniqueness, since $gY_E$ is connected, this segment is in $gY_E$ therefore $[x,z] \cap gY_E $ contains a whole segment which is a contradiction. The equivalence classes for this relation which are not reduced to a point are closed subtrees of $Y$; we name them complementary subtrees. The other equivalence classes, which are reduced to a point, all belong to some translate $gY_E$.\\

We now prove that the complementary subtrees and the translates of $Y_E$ give us a transverse covering. First, note that they are all closed. Then, $Y$ is the union of the complementary subtrees and the translates of $Y_E$. By lemma \ref{testtree}, the intersection of two distinct translates of $Y_E$ is at most a point. Any two complementary subtrees have empty intersection. Two distinct points $u$ and $v$ of a $gY_E$ are never equivalent (since $[u,v] \cap gY_E = [u, v]$) so they can't be contained in the same complementary subtree ; hence the intersection of a translate of $Y_E$ and a complementary subtree is at most a point. By \Cref{testbranch}, for any arc $I$, there exists only a finite number of translates $gY_E$ such that $I \cap gY_E$ are non degenerate ; if we name $I_1, \dots, I_k$ those intersections, then every connected component of $I \setminus \cup I_i$ is in a complementary subtree, hence the union of complementary subtrees and translates of $Y_E$ is a transverse covering. We now apply \Cref{transverseimpliesskeleton} and find that $L$ acts on the skeleton of the transverse covering $T$. There is a corresponding graph of groups $\Delta_T$ by Bass-Serre theory. \\

Look at $v_E$ the vertex corresponding to $Y_E$ in $\Delta_T$ ; any edge incident to $v_E$ corresponds to a point of intersection $\tilde{a}$ of $Y_E$ with another piece of the covering $Y_0$, and its stabilizer corresponds to the intersection of the stabilizers of $\tilde{a}$ and $Y_E$. However $E = Stab(Y_E)$ ; since $L$ is one ended relatively to $E$, the edge group cannot be trivial. This implies that the stabilizer of $\tilde{a}$ can't be trivial, hence $\tilde{a}$ can only be a vertex of $Y_E$ stabilized by some conjugate of $\langle\mathbf{W}\rangle$. We can now refine $\Delta_T$ at $v_E$ by $\Delta_E$, and every edge incident to $v_E$ can be attached to the unique vertex of $\Delta_E$. Then, we erase the $m$ trivial edge loops coming from $\Delta_E$. We obtain another graph of groups $\Delta'_T$ ; if we denote by $P$ the fundamental group of $\Delta'_T$, given that $L$ is the fundamental group of $\Delta_T$, we have by construction $L = P* \langle X_1, \dots, X_m\rangle$, and by construction there is a morphism $\sigma$ from $\Gamma_\Sigma$ to $P* \langle X_1, \dots, X_m \rangle$. Since $L$ is limit and $P$ is a free factor of $L$, any discriminating sequence $h_n$ on $L$ restricts to $P$ and $P$ is limit. Furthermore, $\sigma(X_i) = X_i$ by definition of $\Delta_E$ and $\sigma(\mathbf{W}) \in P$ since it stabilizes a vertex of $\Delta_T'$, therefore $(P, \sigma)$ is an algebraic formal solution. Finally, the $H'_k$ are defined on $L$ so this algebraic formal solution applies to $H'_k(\mathbf{W})$ for $\mathcal{U}$-almost all $k$.
\end{proof}

\subsection{Existence of logical formal solutions}

In this subsection, we prove the existence of a finite family of logical formal solutions such that for all relevant sequences of parameters $\mathbf{w}_k$, one of them linearly applies. For this, we first need to extend the result of Merzlyakov's theorem in two directions : first, we need to deal with disjunctions ; and secondly, we prove through a diagonal argument that we can take a finite number of logical formal solutions which will work for every sequence.

\begin{corollary}
   \label{merzldisj}
    Let $G$ be a non-elementary torsion-free hyperbolic group. Let $\varphi(\mathbf{W}) =  \forall \mathbf{X} \exists \mathbf{Y} \bigvee_{i =1}^m  \Sigma_i(\mathbf{X},\mathbf{Y},\mathbf{W})$ where $\Sigma_i$ are finite systems of equations, and $(\mathbf{w}_k)_{k \in \mathbb{N}} \in G$ such that $G^\mathcal{U} \models \varphi(\hat{\mathbf{w}})$ or $\hat{\mathbf{w}} \in B(G, o^\mathcal{U}(\hat{\lambda}))$ and $B(G, o^\mathcal{U}(\hat{\lambda})) \models \varphi(\hat{\mathbf{w}})$ for some infinite $\hat{\lambda} \in \mathbb{N}^\mathcal{U}$. Then, there exists an algebraic formal solution $(P, \sigma)$ for one of the $\Sigma_i$ which applies to $\mathbf{w}_k$ for $\mathcal{U}$-almost all $k$.
\end{corollary}
\begin{proof}
According to \Cref{testseqex}, there exists a test sequence $\mathbf{x}_k$ over $\mathbf{w}_k$ in $G$, and if $\hat{\mathbf{w}} \in B(G, o^\mathcal{U}(\hat{\lambda}))$ we can assume that $\hat{\mathbf{x}}$ is in $B(G, o^\mathcal{U}(\hat{\lambda}))$ too. Since either $G^\mathcal{U} \models \varphi(\hat{\mathbf{w}})$ or $\hat{\mathbf{w}} \in B(G, o^\mathcal{U}(\hat{\lambda}))$ and $B(G, o^\mathcal{U}(\hat{\lambda})) \models \varphi(\hat{\mathbf{w}})$, we have $G \models \exists \mathbf{Y} \bigvee_{i =1}^m \Sigma_i(\mathbf{x_k},\mathbf{Y},\mathbf{w_k})$ for $\mathcal{U}$-almost all $k$ by Łoś's theorem. This implies that there exists $1 \leq i \leq m$ such that $G \models \exists \mathbf{Y} \Sigma_i(\mathbf{x_k},\mathbf{Y},\mathbf{w_k})$ for $\mathcal{U}$-almost all $k$. We apply Merzlyakov's theorem which states that there exists an algebraic formal solution $(P, \sigma)$ for $\Sigma_i$ which applies to $\mathbf{w}_k$ for $\mathcal{U}$-almost all $k$.
\end{proof}

\begin{proof}[Proof of \Cref{uniformdioph}]
    Let $\Sigma = \bigvee_{i =1}^m  \Sigma_i(\mathbf{X},\mathbf{Y},\mathbf{W})$. According to \Cref{merzldisj}, if $\hat{\mathbf{w}}$ is such that $G^\mathcal{U} \models \varphi(\hat{\mathbf{w}})$ or $\hat{\mathbf{w}} \in B(G, o^\mathcal{U}(\hat{\lambda}))$ and $B(G, o^\mathcal{U}(\hat{\lambda})) \models \varphi(\hat{\mathbf{w}})$ for some infinite $\hat{\lambda} \in \mathbb{N}^\mathcal{U}$, there exists an algebraic formal solution $(P, \sigma)$ for some $\Sigma_i$ which applies to $\mathbf{w}_k$ for $\mathcal{U}$-almost all $k$. Then, according to \Cref{formalimpliesdioph}, there is a logical formal solution $(\theta, \mathcal{Y})$ and a constant $N$ such that $(\theta, \mathcal{Y})$ applies $N$-linearly to $\mathbf{w}_k$ for $\mathcal{U}$-almost all $k$. \\

     Assume by contradiction that there is no finite family of logical formal solutions and constants $((\theta_i, \mathcal{Y}_i), N_i)_{0 \leq i \leq m}$ such that for all $\mathbf{w} \in G$ satisfying $\varphi(\mathbf{w})$, there exists $0 \leq i \leq m$ such that $(\theta_i, \mathcal{Y}_i)$ applies $N_i$-linearly to $\mathbf{w}$. There are only countably many logical formal solutions, hence we can take $((\theta_i, \mathcal{Y}_i), N_i)_{i\in \mathbb{N}}$ an enumeration of all pairs of logical formal solutions with linear constants in $\mathbb{N}$. Then we find $\mathbf{w}_i \in G$ such that no $(\theta_j, \mathcal{Y}_j)$ applies $N_j$-linearly to $\mathbf{w}_i$ for $0 \leq j \leq i$. But $\mathbf{w}_i$ satisfies $\varphi(\mathbf{w}_i)$ hence $G \models \forall \mathbf{X} \exists \mathbf{Y} \Sigma(\mathbf{X}, \mathbf{Y}, \mathbf{w}_i)$ for all $i$, and $G^\mathcal{U} \models \varphi(\hat{\mathbf{w}})$. The previous paragraph implies that there is a logical formal solution $(\theta, \mathcal{Y})$ for $\Sigma$ and a constant $N$ such that $(\theta, \mathcal{Y})$ applies $N$-linearly to $\mathbf{w}_k$ for $\mathcal{U}$-almost all $k$, which is a contradiction. \\

    Hence there exists a finite family $((\theta_i, \mathcal{Y}_i), N_i)_{0 \leq i \leq m}$ such that for all $\mathbf{w}$ satisfying $\varphi(\mathbf{w})$, there exists $0 \leq i \leq m$ such that $(\theta_i, \mathcal{Y}_i)$ applies $N_i$-linearly to $\mathbf{w}$. Let $N = \max_{0 \leq i \leq m} N_i$. Now, take $\hat{\mathbf{w}} \in G^\mathcal{U}$ such that $G^\mathcal{U} \models \varphi(\hat{\mathbf{w}})$ or $\hat{\mathbf{w}} \in B(G, o^\mathcal{U}(\hat{\lambda}))$ and $B(G, o^\mathcal{U}(\hat{\lambda})) \models \varphi(\hat{\mathbf{w}})$ for some infinite $\hat{\lambda} \in \mathbb{N}^\mathcal{U}$ ; then there is a logical formal solution $(\theta, \mathcal{Y})$ and a constant $N'$ such that $(\theta, \mathcal{Y})$ applies $N'$-linearly to $\mathbf{w}_k$ for $\mathcal{U}$-almost all $k$, hence $\mathbf{w}_k$ satisfies $\varphi(\mathbf{w}_k)$ for $\mathcal{U}$-almost all $k$. This implies that for $\mathcal{U}$-almost all $k$, there exists $0 \leq j \leq m$ such that $(\theta_j, \mathcal{Y}_j)$ applies $N$-linearly to $\mathbf{w}_k$. Using the ultrafilter, we conclude that there exists a single index $0 \leq i \leq m$ such that $(\theta_i, \mathcal{Y}_i)$ $N$-linearly applies to $\mathbf{w}_k$ for $\mathcal{U}$-almost all $n$.\end{proof}
    
\end{section}

\begin{section}{Torsion-free hyperbolic groups are positively elementarily bounded}

Having reduced the problem to a finite family of logical formal solutions, we can now eliminate quantifiers : indeed, we start with a two-quantifier formula $\varphi(\mathbf{W}) = \forall \mathbf{X} \exists \mathbf{Y} \Sigma(\mathbf{X}, \mathbf{Y}, \mathbf{W})$ and we end up with an existential formula $\exists \mathbf{V} \theta(\mathbf{V}, \mathbf{W})$. This is how we will prove the positive elementary boundedness of torsion-free hyperbolic groups $G$. We use \Cref{uniformdioph} to prove the main theorem. 

\begin{theorem}
        Let $G$ be a torsion-free hyperbolic group. Then $G$ is positively elementarily bounded.\end{theorem}
    \begin{proof}
       If $G$ is trivial, the result is clear. We have already proved the case $G = \mathbb{Z}$ separately in \Cref{Zelembounded}, hence we may assume that $G$ is non-elementary. \\
        
        Let $\varphi(\mathbf{W}) = \forall \mathbf{X}_1 \exists \mathbf{Y}_1 \dots \forall \mathbf{X}_n \exists \mathbf{Y}_n \Sigma(\mathbf{X}_1, \mathbf{Y}_1, \dots, \mathbf{X}_n, \mathbf{Y}_n, \mathbf{W})$ where $\Sigma$ is positive and quantifier-free. Let $\hat\lambda \in \mathbb{N}^\mathcal{U}$ be an infinite number, and consider $\hat{\mathbf{w}} \in B(G, o^\mathcal{U}(\hat\lambda))$. We show by induction on $n$ that $B(G, o^\mathcal{U}(\hat\lambda)) \models \varphi(\hat{\mathbf{w}})$ if and only if $G^\mathcal{U} \models \varphi(\hat{\mathbf{w}})$. \\

        We will prove the case $n=1$ first. We assume that $G^\mathcal{U} \models \varphi(\hat{\mathbf{w}})$. Applying \Cref{uniformdioph} gives a finite family of logical formal solutions $\theta_j$ and a constant $N$ such that one of the $\theta_j$ $N$-linearly applies to $\mathbf{w}_k$ for $\mathcal{U}$-almost all $k$. This implies that there exists $\hat{\mathbf{v}} \in G^\mathcal{U}$ satisfying $\theta_j(\hat{\mathbf{v}}, \hat{\mathbf{w}})$ and such that $l^\mathcal{U}(\hat{\mathbf{v}}) \leq N \max(l^\mathcal{U}(\hat{\mathbf{w}}), 1)$, hence $\hat{\mathbf{v}} \in B(G, o^\mathcal{U}(\hat\lambda))$. Let $\hat{\mathbf{x}} \in B(G, o^\mathcal{U}(\hat\lambda))$. By definition of the logical formal solutions, there exists a word $\mathcal{Y}(\mathbf{X}, \mathbf{V}, \mathbf{W})$ such that $G \models \Sigma(\mathbf{x}_k, $ $\mathcal{Y}(\mathbf{x}_k, \mathbf{v}_k, \mathbf{w}_k), \mathbf{w}_k)$ for $\mathcal{U}$-almost all $k$. Then, $B(G, o^\mathcal{U}(\hat\lambda)) \models \Sigma(\hat{\mathbf{x}}, \mathcal{Y}(\hat{\mathbf{x}}, \hat{\mathbf{v}}, \hat{\mathbf{w}}), \hat{\mathbf{w}})$. This implies that $B(G, o^\mathcal{U}(\hat\lambda)) \models \varphi(\hat{\mathbf{w}})$. \\

        Conversely, assume that $B(G, o^\mathcal{U}(\hat\lambda)) \models \varphi(\hat{\mathbf{w}})$. Applying \Cref{uniformdioph} gives a finite family of logical formal solutions $\theta_j$ such that one of the $\theta_j$ applies to $\mathbf{w}_k$ for $\mathcal{U}$-almost all $k$. This implies that there exists $\hat{\mathbf{v}} \in B(G, o^\mathcal{U}(\hat{\lambda}))$ such that $G \models \theta_j(\mathbf{v}_k, \mathbf{w}_k)$ for $\mathcal{U}$-almost all $k$. Let $\hat{\mathbf{x}} \in G^\mathcal{U}$. By definition of the logical formal solutions, there exists a word $\mathcal{Y}(\mathbf{X}, \mathbf{V}, \mathbf{W})$ such that $G \models \Sigma(\mathbf{x}_k, $ $\mathcal{Y}(\mathbf{x}_k, \mathbf{v}_k, \mathbf{w}_k), \mathbf{w}_k)$ for $\mathcal{U}$-almost all $k$. Hence $G^\mathcal{U} \models \Sigma(\hat{\mathbf{x}}, \mathcal{Y}(\hat{\mathbf{x}}, \hat{\mathbf{v}}, \hat{\mathbf{w}}), \hat{\mathbf{w}})$. This implies that $G^\mathcal{U} \models \varphi(\hat{\mathbf{w}})$. \\

        Let $n \geq 2$ and assume that the induction hypothesis holds for all positive formulas in prenex form with $2(n-1)$ quantifiers. Recall that $\varphi(\mathbf{W}) = \forall \mathbf{X}_1 \exists \mathbf{Y}_1 \dots \forall \mathbf{X}_n \exists \mathbf{Y}_n \Sigma(\mathbf{X}_1, \mathbf{Y}_1, \dots, \mathbf{X}_n, \mathbf{Y}_n, \mathbf{W})$ where $\Sigma$ is positive and quantifier-free. Let $\mathbf{W}' = (\mathbf{X}_1, \mathbf{Y}_1, \dots, \mathbf{X}_{n-1}, \mathbf{Y}_{n-1}, \mathbf{W})$ and $\psi(\mathbf{W}') = \forall \mathbf{X}_n \exists \mathbf{Y}_n \Sigma(\mathbf{X}_n, \mathbf{Y}_n, \mathbf{W}')$. Applying \Cref{uniformdioph} gives a finite family of logical formal solutions $\theta_i$ and constants $N_i$ such that one of the $\theta_i$ $N_i$-linearly applies to any sequence $\hat{\mathbf{w}}'$ such that $G^\mathcal{U} \models \psi(\hat{\mathbf{w}}')$ or $\hat{\mathbf{w}}' \in B(G, o^\mathcal{U}(\hat\lambda))$ and $B(G, o^\mathcal{U}(\hat\lambda)) \models \psi(\hat{\mathbf{w}}').$ \\
        
        We first assume that $G^\mathcal{U} \models \varphi(\hat{\mathbf{w}})$. Let $\hat{\mathbf{w}}' = (\hat{\mathbf{x}}_1, \hat{\mathbf{y}}_1, \dots, \hat{\mathbf{x}}_{n-1}, \hat{\mathbf{y}}_{n-1}, \hat{\mathbf{w}}) \in G^\mathcal{U}$ such that $G^\mathcal{U} \models \psi(\hat{\mathbf{w}}')$. Then, one of the $\theta_i$ applies to $\mathbf{w}'_k$ for $\mathcal{U}$-almost all $k$. This implies that there exists $\hat{\mathbf{v}} \in G^\mathcal{U}$ such that $G^\mathcal{U} \models \bigvee_{0 \leq j \leq m} \theta_j(\hat{\mathbf{v}}, \hat{\mathbf{w}}')$. This is true for all $\hat{\mathbf{w}}'$ such that $G^\mathcal{U} \models \psi(\hat{\mathbf{w}}')$ ; hence we have $G^\mathcal{U} \models \forall \mathbf{X}_1 \exists \mathbf{Y}_1 \dots \forall \mathbf{X}_{n-1} \exists (\mathbf{Y}_{n-1}, \mathbf{V}) \bigvee_{0 \leq j \leq m} \theta_j(\mathbf{X}_i, \mathbf{Y}_i, \mathbf{V}, \mathbf{w})$. By induction hypothesis, $B(G, o^\mathcal{U}(\hat\lambda)) \models \forall \mathbf{X}_1 \exists \mathbf{Y}_1 \dots \forall \mathbf{X}_{n-1} \exists (\mathbf{Y}_{n-1}, \mathbf{V}) \bigvee_{0 \leq j \leq m} \theta_j(\mathbf{X}_i, \mathbf{Y}_i, \mathbf{V}, \hat{\mathbf{w}})$. Then, for each $\hat{\mathbf{x}}_i \in B(G, o^\mathcal{U}(\hat\lambda))$ we will find $\hat{\mathbf{y}}_i \in B(G, o^\mathcal{U}(\hat\lambda))$ and eventually $\hat{\mathbf{v}} \in B(G, o^\mathcal{U}(\hat\lambda))$ such that there exists an index $j \leq m$ (by properties of the ultrafilter) satisfying $G \models \theta_j(\mathbf{x}_{i,k}, \mathbf{y}_{i,k}, \mathbf{v}_k, \mathbf{w}_k)$ for $\mathcal{U}$-almost all $k$. This implies that there exists a tuple of words $\mathcal{Y}_n( \mathbf{X}_i, \mathbf{Y}_i, \mathbf{X}_n,\mathbf{V}, \mathbf{W})$ such that $G \models \forall \mathbf{X}_n \Sigma(\mathbf{x}_{i,k}, \mathbf{y}_{i,k}, \mathbf{X}_n, \mathcal{Y}_n(\mathbf{x}_{i,k}, \mathbf{y}_{i,k}, \mathbf{X}_n, \mathbf{v}_k, \mathbf{w}_k), \mathbf{w}_k) $ for $\mathcal{U}$-almost all $k$. Then, if we take $\hat{\mathbf{x}}_n \in B(G, o^\mathcal{U}(\hat\lambda))$, we can define $\hat{\mathbf{y}}_n = \mathcal{Y}_n(\hat{\mathbf{x}}_{i}, \hat{\mathbf{y}}_{i}, \hat{\mathbf{x}}_n, \hat{\mathbf{v}}, \hat{\mathbf{w}})  \in B(G, o^\mathcal{U}(\hat\lambda))$ and we have $G \models \Sigma(\mathbf{x}_{1,k}, \mathbf{y}_{1,k}, \dots, \mathbf{x}_{n,k}, \mathbf{y}_{n,k}, \mathbf{w}_k)$ for $\mathcal{U}$-almost all $k$. This implies that $B(G, o^\mathcal{U}(\hat\lambda)) \models \Sigma(\hat{\mathbf{x}}_1, \hat{\mathbf{y}}_1, \dots, \hat{\mathbf{x}}_n, \hat{\mathbf{y}}_n, \hat{\mathbf{w}})$. This proves that $B(G, o^\mathcal{U}(\hat\lambda)) \models \varphi(\hat{\mathbf{w}})$. \\

        Then, assume that $B(G, o^\mathcal{U}(\hat\lambda)) \models \varphi(\hat{\mathbf{w}})$. Let $\hat{\mathbf{w}}' = (\hat{\mathbf{x}}_1, \hat{\mathbf{y}}_1, \dots, \hat{\mathbf{x}}_{n-1}, \hat{\mathbf{y}}_{n-1}, \hat{\mathbf{w}}) \in  B(G, o^\mathcal{U}(\hat\lambda))$ such that $B(G, o^\mathcal{U}(\hat\lambda)) \models \psi(\hat{\mathbf{w}}')$. One of the $\theta_i$ $N$-linearly applies to $\mathbf{w}'_k$ for $\mathcal{U}$-almost all $k$. This implies that there exists $\hat{\mathbf{v}} \in G^\mathcal{U}$ satisfying $\bigvee_{0 \leq j \leq m} \theta_j(\hat{\mathbf{v}}, \hat{\mathbf{w}}')$ and $l^\mathcal{U}(\hat{\mathbf{v}}) \leq N \max(l^\mathcal{U}(\hat{\mathbf{w}}'),1)$ - hence $\hat{\mathbf{v}} \in B(G, o^\mathcal{U}(\hat\lambda))$. This is true for all $\hat{\mathbf{w}}'$such that $B(G, o^\mathcal{U}(\hat\lambda)) \models \psi(\hat{\mathbf{w}}')$ ; this implies that $B(G, o^\mathcal{U}(\hat\lambda)) \models \forall \mathbf{X}_1 \exists \mathbf{Y}_1 \dots \forall \mathbf{X}_{n-1} \exists (\mathbf{Y}_{n-1}, \mathbf{V}) \bigvee_{0 \leq j \leq m} \theta_j(\mathbf{X}_i, \mathbf{Y}_i, \mathbf{V}, \hat{\mathbf{w}})$. By induction hypothesis, $G^\mathcal{U} \models \forall \mathbf{X}_1 \exists \mathbf{Y}_1 \dots \forall \mathbf{X}_{n-1} \exists (\mathbf{Y}_{n-1}, \mathbf{V}) \bigvee_{0 \leq j \leq m} \theta_j(\mathbf{X}_i, \mathbf{Y}_i, \mathbf{V}, \hat{\mathbf{w}})$. Then, by Łoś's theorem, $G \models \forall \mathbf{X}_1 \exists \mathbf{Y}_1 \dots \forall \mathbf{X}_{n-1} \exists (\mathbf{Y}_{n-1}, \mathbf{V}) \bigvee_{0 \leq j \leq m} \theta_j(\mathbf{X}_i, \mathbf{Y}_i, \mathbf{V}, \mathbf{w}_k)$ for $\mathcal{U}$-almost all $k$. By definition of the logical formal solutions, this implies that $G \models \varphi(\mathbf{w}_k)$ for $\mathcal{U}$-almost all $k$. Therefore, by Łoś's theorem, $G^\mathcal{U} \models \varphi(\hat{\mathbf{w}})$.

        We have proved by induction that $B(G, o^\mathcal{U}(\hat\lambda)) \preceq_+ G^\mathcal{U}$, hence $G$ is positively elementarily bounded.\end{proof}

\begin{remark}
    The set of formulas $\varphi$ such that for all $\mathbf{w} \in B(G, o^\mathcal{U}(\hat{\lambda}))$, $ B(G, o^\mathcal{U}(\hat{\lambda})) \models \varphi(\mathbf{w}) \iff G^\mathcal{U} \models \varphi(\mathbf{w})$ is stable under Boolean combinations ; hence we have proved that it contains every Boolean combination of positive formulas.
\end{remark}
We conjecture that this result extends to the general theory.

\begin{conjecture}
    Let $G$ be a torsion-free hyperbolic group. Then $G$ is elementarily bounded.
\end{conjecture}

\bibliographystyle{alpha}
\bibliography{references}

@book{marker2002model,
  title     = {Model Theory: An Introduction},
  author    = {Marker, David},
  series    = {Graduate Texts in Mathematics},
  volume    = {217},
  year      = {2002},
  publisher = {Springer New York},
  isbn      = {978-0-387-98760-6},
  doi       = {10.1007/b98860}
}

@article{Matijasevi1971DIOPHANTINERO,
  title={Diophantine representation of enumerable predicates},
  author={Yu. V. Matijasevich},
  journal={Math. USSR-Izv.},
  year={1971},
  volume={5},
  pages={1-28},
  doi = {10.1070/IM1971v005n01ABEH001004}
}

@incollection{OuldHoucine2007LimitGroups,
  author    = {Ould Houcine, Abderezak},
  title     = {Limit Groups of Equationally Noetherian Groups},
  booktitle = {Geometric Group Theory},
  series    = {Trends in Mathematics},
  publisher = {Birkh{\"a}user},
  address   = {Basel},
  year      = {2007},
  pages     = {103--119},
  doi       = {10.1007/978-3-7643-8412-8_8}
}

@article{Kapovich1999,
  author  = {Kapovich, Ilya},
  title   = {A non-quasiconvexity embedding theorem for hyperbolic groups},
  journal = {Mathematical Proceedings of the Cambridge Philosophical Society},
  volume  = {127},
  number  = {3},
  pages   = {461--486},
  year    = {1999},
  doi     = {10.1017/S0305004199003862}
}

@article{BARDAKOV2007633,
title = {Interpreting the arithmetic in Thompson’s group F},
journal = {Journal of Pure and Applied Algebra},
volume = {211},
number = {3},
pages = {633-637},
year = {2007},
issn = {0022-4049},
doi = {https://doi.org/10.1016/j.jpaa.2007.02.011},
url = {https://www.sciencedirect.com/science/article/pii/S0022404907000722},
author = {Valery Bardakov and Vladimir Tolstykh}
}

@book{Kaye1991-KAYMOP,
	author = {Richard Kaye},
	editor = {},
	publisher = {Clarendon Press},
	title = {Models of Peano Arithmetic},
	year = {1991}
}

@unpublished{OuldHoucineTransCouesnon,
  author = {Ould Houcine, Abderezak},
  title  = {On Elementary Extensions of Free Groups},
  note   = {Talk at the Journ{\'e}es transCouesnon de th{\'e}orie des groupes},
  year   = {2006}
}

@article{Sela2003DiophantingGO,
  title={Diophantine geometry over groups II: Completions, closures and formal solutions},
  author={Zlil Sela},
  journal={Israel Journal of Mathematics},
  year={2003},
  volume={134},
  pages={173-254},
doi     = {10.1007/BF02787407}
}

@article{Sela2006DiophantineVI,
  author  = {Sela, Zlil},
  title   = {Diophantine Geometry over Groups {VI}: The Elementary Theory of a Free Group},
  journal = {Geometric and Functional Analysis},
  volume  = {16},
  number  = {3},
  pages   = {707-730},
  year    = {2006},
  doi     = {10.1007/s00039-006-0565-8}
}

@article{KharlampovichMyasnikov2006,
  author  = {Kharlampovich, Olga and Myasnikov, Alexei},
  title   = {Elementary Theory of Free Non-Abelian Groups},
  journal = {Journal of Algebra},
  volume  = {302},
  number  = {2},
  pages   = {451-552},
  year    = {2006},
  doi     = {10.1016/j.jalgebra.2006.03.033}
}

@phdthesis{Perin2008,
  author = {Perin, Chlo{\'e}},
  title  = {Elementary Embeddings into a Torsion-Free Hyperbolic Group},
  school = {Universit{\'e} de Caen Basse-Normandie},
  year   = {2008}
}

@article{Merzlyakov1966,
  author  = {Merzlyakov, Yu. I.},
  title   = {Positive Formulae on Free Groups},
  journal = {Algebra i Logika},
  volume  = {5},
  number  = {4},
  pages   = {25-42},
  year    = {1966}
}

@article{CasalsRuizGarretaDeLaNuez2021,
  author  = {Casals-Ruiz, Montserrat and Garreta, Albert and de la Nuez Gonz{\'a}lez, Javier},
  title   = {On the Positive Theory of Groups Acting on Trees},
  journal = {International Mathematics Research Notices},
  volume  = {2021},
  number  = {3},
  pages   = {1837-1918},
  year    = {2021},
  doi     = {10.1093/imrn/rnaa164}
}

@article{GrovesWilton2018,
  author  = {Groves, Daniel and Wilton, Henry},
  title   = {The Structure of Limit Groups over Hyperbolic Groups},
  journal = {Israel Journal of Mathematics},
  volume  = {226},
  number  = {1},
  pages   = {119-176},
  year    = {2018},
  doi     = {10.1007/s11856-018-1692-2}
}

@article{AIF_2008__58_1_159_0,
     author = {Guirardel, Vincent},
     title = {Actions of finitely generated groups on $\mathbb{R}$-trees},
     journal = {Annales de l'Institut Fourier},
     pages = {159-211},
     year = {2008},
     publisher = {Association des Annales de l{\textquoteright}institut Fourier},
     volume = {58},
     number = {1},
     doi = {10.5802/aif.2348},
     url = {https://aif.centre-mersenne.org/articles/10.5802/aif.2348/}
}

@book{CoornaertDelzantPapadopoulos1990,
  author    = {Coornaert, Michel and Delzant, Thomas and Papadopoulos, Athanase},
  title     = {G{\'e}om{\'e}trie et th{\'e}orie des groupes:
               Les groupes hyperboliques de Gromov},
  series    = {Lecture Notes in Mathematics},
  volume    = {1441},
  publisher = {Springer-Verlag},
  address   = {Berlin},
  year      = {1990},
  doi       = {10.1007/BFb0084913}
}

@article{Szmielew1955,
  author  = {Szmielew, Wanda},
  title   = {Elementary Properties of Abelian Groups},
  journal = {Fundamenta Mathematicae},
  volume  = {41},
  pages   = {203-271},
  year    = {1955},
  doi     = {10.4064/fm-41-2-203-271}
}

@article{Blachere2003,
  author  = {Blach{\`e}re, S{\'e}bastien},
  title   = {Word Distance on the Discrete Heisenberg Group},
  journal = {Colloquium Mathematicum},
  volume  = {95},
  pages   = {21-36},
  year    = {2003},
  doi     = {10.4064/cm95-1-2}
}

@article{DaniyarovaMyasnikov2026,
  title = {Groups elementarily equivalent to metabelian Baumslag–Solitar groups and regular bi-interpretability},
journal = {Annals of Pure and Applied Logic},
volume = {177},
number = {5},
pages = {103695},
year = {2026},
issn = {0168-0072},
doi = {https://doi.org/10.1016/j.apal.2025.103695},
author = {Evelina Daniyarova and Alexei Myasnikov},
}

@article{AltinelMuranov2009,
  author  = {Altinel, Tuna and Muranov, Alexey},
  title   = {Interprétation de l'arithmétique dans certains groupes
             de permutations affines par morceaux d'un intervalle},
  journal = {Journal of the Institute of Mathematics of Jussieu},
  volume  = {8},
  number  = {4},
  pages   = {623-652},
  year    = {2009},
  doi     = {10.1017/S1474748009000024}
}

@article{OlshanskiiOsinSapir2009,
  author = {Ol’shanskii, Alexander and Osin, Denis and Sapir, Mark},
year = {2009},
month = {04},
pages = {2051-2140},
title = {Lacunary hyperbolic groups},
volume = {13},
journal = {Geometry \& Topology},
doi = {10.2140/gt.2009.13.2051}
}

@article{Mj2008RelativeRigidity,
  author  = {Mj, Mahan},
  title   = {Relative rigidity, quasiconvexity and C-complexes},
  journal = {Algebraic \& Geometric Topology},
  volume  = {8},
  pages   = {1691-1716},
  year    = {2008},
  month = {10},
  doi     = {10.2140/agt.2008.8.1691}
}

@book{Hodges1993,
author    = {Hodges, Wilfrid},
title     = {Model Theory},
publisher = {Cambridge University Press},
year      = {1993},
collection = {Encyclopedia of Mathematics and its Applications}
}

@misc{miasnikov2026nonstandardfreegroups,
      title={Nonstandard free groups}, 
      author={Alexei Miasnikov and Andrey Nikolaev},
      year={2026},
      eprint={2602.02933},
      archivePrefix={arXiv},
      primaryClass={math.GR},
      url={https://arxiv.org/abs/2602.02933}, 
}

@Book{SerreTrees,
publisher={Springer},
author={Jean-Pierre Serre},
title={Trees},
year={1980},
month={January},
doi={10.1007/978-3-642-61856-7},
}

@article{Malcev1965,
  author = {Mal'cev, A.},
year = {1965},
month = {01},
pages = {221-231},
title = {On a correspondence between rings and groups},
isbn = {9780821817452},
doi = {10.1090/trans2/045/14},
  journal = {American Mathematical Society Translations, Series 2},
  volume  = {45},
}

@article{SelaVII,
author = {Sela, Z.},
title = {Diophantine geometry over groups VII: The elementary theory of a hyperbolic group},
journal = {Proceedings of the London Mathematical Society},
volume = {99},
number = {1},
pages = {217-273},
doi = {https://doi.org/10.1112/plms/pdn052},
year = {2009}
}

@article{MyasnikovSohrabi2021,
  title = {Complete first-order theories of some classical matrix groups over algebraic integers},
journal = {Journal of Algebra},
volume = {582},
pages = {206-231},
year = {2021},
issn = {0021-8693},
doi = {https://doi.org/10.1016/j.jalgebra.2021.04.015},
author = {Alexei G. Myasnikov and Mahmood Sohrabi},

}

@book{Miller1971,
  author    = {Miller, Charles F.},
  title     = {On Group-Theoretic Decision Problems and Their Classification},
  series    = {Annals of Mathematics Studies},
  volume    = {68},
  publisher = {Princeton University Press},
  year      = {1971}
}

@article{KharlampovichMyasnikovOsin2026,
 title = {On the first-order genus of wreath products and their central extensions},
journal = {Journal of Algebra},
volume = {707},
pages = {256-292},
year = {2026},
issn = {0021-8693},
doi = {https://doi.org/10.1016/j.jalgebra.2026.06.002},
author = {Olga Kharlampovich and Alexei Miasnikov and Denis Osin},

}

@article{Schmitz,
  author  = {Sylvain Schmitz},
  title   = {Complexity Hierarchies beyond Elementary},
  journal = {ACM Transactions on Computation Theory},
  volume  = {8},
  number  = {1},
  pages   = {3:1--3:36},
  year    = {2016},
  doi     = {10.1145/2858784}
}

@article{SunicVentura2012,
title = {The conjugacy problem in automaton groups is not solvable},
journal = {Journal of Algebra},
volume = {364},
pages = {148-154},
year = {2012},
issn = {0021-8693},
doi = {https://doi.org/10.1016/j.jalgebra.2012.04.014},
author = {Zoran Sunic and Enric Ventura},
}

@article{Olshanskii1993Residualing,
  title={On Residualing Homomorphisms and G-Subgroups of hyperbolic Groups},
  author={A. Yu. Ol'shanskii},
  journal={Int. J. Algebra Comput.},
  year={1993},
  volume={3},
  pages={365-409},
  doi     = {10.1142/S0218196793000251}
}

@article{VANDENDRIES1984349,
title = {Gromov's theorem on groups of polynomial growth and elementary logic},
journal = {Journal of Algebra},
volume = {89},
number = {2},
pages = {349-374},
year = {1984},
issn = {0021-8693},
doi = {https://doi.org/10.1016/0021-8693(84)90223-0},
author = {L {van den Dries} and A.J Wilkie}
}

@book{DrutuKapovich,
author="Druţu, Cornelia and Kapovich, Michael and Nica, Bogdan",
title="Geometric group theory",
publisher="American Mathematical Society",
year="2018",
series="Colloquium publications",
URL="https://cir.nii.ac.jp/crid/1970023484927677383"
}

@incollection{Gromov1987,
  author    = {Gromov, Mikhail},
  title     = {Hyperbolic Groups},
  booktitle = {Essays in Group Theory},
  editor    = {Gersten, S. M.},
  series    = {Mathematical Sciences Research Institute Publications},
  volume    = {8},
  pages     = {75--263},
  publisher = {Springer},
  address   = {New York},
  year      = {1987}
}

@article{MyasnikovRemeslennikov,
  author  = {Myasnikov, A. G. and Remeslennikov, V. N.},
  title   = {Exponential Groups 2: Extensions of Centralizers
             and Tensor Completion of {CSA}-Groups},
  journal = {International Journal of Algebra and Computation},
  volume  = {6},
  number  = {6},
  pages   = {687--711},
  year    = {1996},
  doi     = {10.1142/S0218196796000398}
}
\end{section}

\end{document}